\documentclass[11pt,leqno]{amsart}
\usepackage{amssymb}
\usepackage{graphicx}
\usepackage{makecell}
\numberwithin{equation}{section}
\usepackage{fullpage}
\usepackage{hyperref}
\allowdisplaybreaks[2]
\usepackage{enumitem}
\usepackage{xcolor}
\hypersetup{hidelinks}

\def \i {\mathrm{i\,}}
\def\eps{\varepsilon}

\newcommand\br{\begin{remark}}
\newcommand\er{\end{remark}}
\newcommand\bp{\begin{pmatrix}}
\newcommand\ep{\end{pmatrix}}
\newcommand{\be}{\begin{equation}}
\newcommand{\ee}{\end{equation}}
\newcommand\ba{\begin{equation}\begin{aligned}}
\newcommand\ea{\end{aligned}\end{equation}}
\newcommand{\bpr}{\begin{proposition}}
\newcommand{\epr}{\end{proposition}}
\newcommand{\bl}{\begin{lemma}}
\newcommand{\el}{\end{lemma}}

\newcommand{\calN}{\mathcal N}
\newcommand{\RR}{{\mathbb R}}
\newcommand{\CC}{{\mathbb C}}
\newcommand{\Id}{{\rm Id }}

\newtheorem{theorem}{Theorem}[section]
\newtheorem{proposition}[theorem]{Proposition}
\newtheorem{corollary}[theorem]{Corollary}
\newtheorem{lemma}[theorem]{Lemma}

\theoremstyle{plain}
\newtheorem{hypothesis}{}

\theoremstyle{remark}
\newtheorem{remark}[theorem]{Remark}
\theoremstyle{definition}
\newtheorem{definition}[theorem]{Definition}

\newcommand{\f}{\frac}

\title{Stability of discontinuous shock profiles of general relaxation systems}

\author{Joannis Alexopoulos}
\address{Department of Mathematics, Karlsruhe Institute of Technology, Englerstra\ss e 2, 76131 Karlsruhe, Germany.}
\email{joannis.alexopoulos@kit.edu}
\thanks{Research of J.A. is funded by the Deutsche Forschungsgemeinschaft (DFG, German Research Foundation) -- Project-ID 258734477 - SFB 1173}

\author{Johannes B\"arlin}
\address{Indiana University, Bloomington, IN 47405}
\email{jbarlin@iu.edu}
\thanks{Research of J.B. was partially supported by the Fields Institute for Research in Mathematical Sciences, Toronto, Canada.}

\author{Zhao Yang}
\address{State Key Laboratory of Mathematical Sciences, Academy of Mathematics and Systems Science, Chinese Academy of Sciences, Beijing 100190, China.}
\email{yangzhao@amss.ac.cn}

\author{Kevin Zumbrun}
\address{Indiana University, Bloomington, IN 47405}
\email{kzumbrun@indiana.edu}
\thanks{Research of K.Z. was partially supported under NSF grants no. DMS-1400555 and DMS-1700279}

\begin{document}

\begin{abstract}
Extending work of Mascia--Zumbrun in the continuous case and Yang--Zumbrun in the discontinuous scalar-equilibrium case, we show for general relaxation systems that generalized spectral, or Evans--Lopatinsky, stability of discontinuous relaxation shocks, consisting of smooth left and right profiles separated by a single subshock discontinuity, implies linearized and nonlinear asymptotic orbital stability with respect to sufficiently small $L^1\cap H^2$ perturbations initially supported away from the subshock, with sharp rates of decay in $L^p\cap H^2$, $2\leq p\leq \infty.$ 
For both reduced Lax and reduced undercompressive shocks, we further prove convergence of the shock phase, upgrading the conclusion to phase-asymptotic orbital stability.
\end{abstract}

\date{\today}
\maketitle



\tableofcontents

\section{Introduction}\label{s:intro}
In this paper, extending work of \cite{YZ,MZ2}, we study nonlinear stability of arbitrary-amplitude relaxation shocks $U(x,t)=\bar U(x-ct)$, $\lim_{z\to \pm \infty}\bar U(z)=U_\pm$ of general 1-D relaxation systems
\be\label{rel1}
U_t+F(U)_x=Q(U), \quad U\in \RR^N,
\ee
under standard spectral stability assumptions in terms of the Evans--Lopatinsky determinant.

Recall \cite{Liu87,W} that such profiles correspond to ideal shocks of associated \emph{equilibrium equations} 
\be\label{equ}
u_t+ f^*(u)_x=0, \quad u\in \RR^n
\ee
obtained by formally restricting $U$ to the equilibrium manifold $\mathcal{E}:=\{U:\, Q(U)=0\}$. In this sense they may be thought of as analogs of the viscous profiles of diffusive regularizations 
\be\label{NS}
u_t+ f^*(u)_x=(b(u)u_x)_x
\ee
of \eqref{equ} incorporating neglected higher-derivative transport effects, whereas \eqref{rel1} incorporates nonequilibrium dynamics neglected in \eqref{equ}.

Indeed \cite{Liu87,YoZ,MZ1}, small-amplitude relaxation shocks are continuous profiles, asymptotically approaching profiles of \eqref{NS} with diffusion coefficient $b(u)$ obtained from a first-order Chapman--Enskog expansion of \eqref{rel1}. Moreover, under mild assumptions on the form of \eqref{rel1}, they may be shown to be linearly and nonlinearly stable \cite{Liu87,MZ1,PlZ} from $L^1\cap H^s\to L^p\cap H^s$.

Large-amplitude relaxation profiles, on the other hand, need not be close to the Chapman-Enskog/Navier-Stokes approximation \eqref{NS}, and are not necessarily stable. Spectral stability or instability may be determined for \emph{smooth profiles} by numerical Evans function study, however, with linearized and nonlinear stability following by the ``Lyapunov-type'' results of \cite{MZ2}.

As the amplitude is increased further, profiles may eventually become {\it non-smooth}, developing one or more ``subshock'' discontinuities satisfying the Rankine-Hugoniot equations and Lax admissibility conditions \cite{W,Liu87,YZ,FRYZ}. These may represent physical phenomena, as in the case of roll waves of the Saint Venant equations of inclined shallow-water flow \cite{JNRYZ}. Or, they may represent defects in the modeling, as in the case of extended nonequilibrium thermodynamics models approximating Boltzmann dynamics \cite{We,BR}. In either case, the question of stability remains important, with the approximating model in the latter case taking on a life of its own through numerical applications. 

The appearance of discontinuity brings into the picture the theory of Majda \cite{Ma} on stability of inviscid shocks. However, the type of stability we are interested in is ``dynamic''  or time-asymptotic stability, rather than ``structural'' or Hadamard-type stability consisting of well-posedness/short-time stability as studied by Majda, the latter necessary but not at all sufficient for the former. By necessity, therefore, the time-asymptotic stability analysis of discontinuous relaxation shocks involves the uneasy marriage of classical $C_0$-semigroup techniques as in \cite{MZ1,MZ2} and Sobolev-based Kreiss-Majda-M\'etivier theory \cite{Kr,Ma,Me} of short-time stability/well-posedness.

The successful development of this marriage has been the subject of a rapidly developing subfield advanced by closely linked groups at Bloomington, Chinese Academy of Sciences, Rennes, and Toulouse. See, for example \cite{DR1,DR2,YZ,FRYZ,FR} and references therein. In particular, the scalar case and the case of vector balance laws with full-rank source Jacobian have been treated in \cite{DR1,DR2,FR} and sequels. In the complementary relaxation case ${\rm rank} (dQ/dU)=r:=N-n\geq 1$ considered here, the subcase $n=1$ of scalar equilibrium equations \eqref{equ} has been exhaustively treated in \cite{YZ,SYZ,FRYZ} for the $2\times2$ Saint-Venant system for inclined shallow-water flow. However, the general case of discontinuous profiles for $N\geq 2$, $n=1$, and in particular the {\it nonscalar equilibrium} case $N\geq n+1$, $n\geq 2$ (for which no specific system has been analyzed) have so far not been treated. {\bf To treat these remaining cases is the object of our analysis here.}

Applications with nonscalar equilibrium systems include the Richard--Gavrilyuk model \cite{RG1,RG2}, a refinement of the Saint Venant equations including effects of turbulent vorticity, the aforementioned extended thermodynamics models of M\"uller-Ruggeri and other nonequilibrium models, discrete velocity and moment models for the Boltzmann equation, among many others, giving ample physical motivation for our study.

\medskip

\subsection{Main results}\label{s:main}
We now describe our main results. Changing to co-moving coordinates, we may take without loss of generality $c=0$, focusing on stationary shocks, as we hereafter shall do. The structural hypotheses~\ref{hyp:profile}--\ref{hyp:fast-modes} below include strict hyperbolicity of \eqref{rel1} and \eqref{equ}, a single subshock discontinuity satisfying Lax admissibility and Majda stability, dissipativity of the endstates $U_\pm$, and simple real nonzero fast spatial modes at the endstates. Under these hypotheses and the Evans--Lopatinsky condition of Definition~\ref{def:evans_lopatinsky_stability}, we obtain a result of {\it asymptotic orbital stability} identical to that of \cite{MZ2}.

\begin{theorem}\label{main}
Let $\bar U$ be a discontinuous relaxation shock profile \eqref{prof} of \eqref{generalsystem} with a single subshock discontinuity, satisfying~\ref{hyp:profile}--\ref{hyp:fast-modes} and the Evans--Lopatinsky condition of Definition~\ref{def:evans_lopatinsky_stability}. Fix an integer $s\ge2$. Let $\widetilde U_0$ be supported away from the subshock and have sufficiently small norm $\eps$ in $L^1\cap H^s$. For initial data $U_0=\bar U+\widetilde U_0$, there exists a global solution $U$ of \eqref{generalsystem} with a single shock at $\eta(t)$. Writing $\RR_*=(-\infty,0)\cup(0,\infty)$, we have, for $t\ge0$ and $2\le p\le\infty$,
\ba\label{mainests}
|U(\cdot+\eta(t),t)-\bar U(\cdot)|_{H^s(\RR_*)}&\leq C\eps (1+t)^{-\f14},\\
|U(\cdot+\eta(t),t)-\bar{U}(\cdot)|_{L^p}&\leq C\eps (1+t)^{-\f12+\f{1}{2p}}, \\
|\dot \eta(t)|&\leq C\eps (1+t)^{-\f12},\\
|\eta(t)|&\leq C\eps .\\
\ea
\end{theorem}

As noted in \cite{MZ1,MZ2,YZ}, the rates \eqref{mainests} are sharp. In particular, it is not possible to give a rate of convergence depending only on $|\widetilde U_0|_{L^1\cap H^s}$ of $\eta(t)$ to some limiting state $\eta_\infty$. For, by translating the initial perturbation farther and farther toward infinity, an operation that does not change its norm, we may by finite propagation speed of the underlying hyperbolic model, delay indefinitely the interaction of the perturbation with the component subshock of the traveling wave. 

We classify relaxation profiles according to the type of the associated equilibrium shock, as described in Section~\ref{s:class}. For both reduced Lax and reduced undercompressive shocks we obtain the following result of {\it phase-asymptotic orbital stability}.

\begin{theorem}\label{thm:phaseconv}
Under the hypotheses of Theorem~\ref{main}, for a reduced Lax or reduced undercompressive shock, $\eta(t)$ converges to the limiting phase $\eta_\infty$ given by \eqref{phlimit}. In the reduced Lax case, writing $\widetilde U_0=(\tilde u_0,\tilde v_0)^T$, we further have
\be\label{phaseformula}
\eta_\infty=-\ell_{\rm sh}\int_{-\infty}^\infty\tilde u_0(x)\,dx,
\ee
where $\ell_{\rm sh}\in \RR^{1\times n}$ is as defined in \eqref{lshchar} below. No rate of convergence is asserted.
\end{theorem}

For discontinuous hydraulic shocks, the mass formula \eqref{phaseformula} extends the observation of \cite[Remark~1.3]{YZ} for the linearized problem to the full nonlinear problem (see Remark~\ref{rmk:hydphase} below). Note, in the general scenario described above of an initially small shock bifurcating from a constant solution and growing in amplitude until the formation of a subshock discontinuity, that the associated equilibrium shock is of Lax type for sufficiently small positive amplitude. Provided that the endstates and wave speed vary continuously along the branch and that \ref{hyp:reduced-equilibrium} holds throughout, the associated equilibrium shock remains of Lax type, since the characteristic count can change only when the equilibrium shock becomes characteristic. Hence, this situation is somewhat typical also for nonscalar equilibrium dynamics, and the mass formula applies.

\subsection{Discussion and open problems}\label{s:disc}
Theorems~\ref{main}-\ref{thm:phaseconv} complete and extend the program set out in \cite{MZ2,YZ}, allowing the treatment of discontinuous profiles for systems with nonscalar equilibrium equations. Notably, our structural hypotheses~\ref{hyp:profile}--\ref{hyp:fast-modes} {\it do not} include Kawashima symmetrizability as required in \cite{MZ2,YZ}. For nonlinear damping \`a la Kawashima, we instead use the essentially minimal conditions identified in \cite{Ba,Z3} of strict hyperbolicity plus dissipativity of the endstates $U_\pm$, thus greatly increasing the range of applications even for the scalar equilibrium equation case.

The present analysis not only extends but further illuminates even the scalar equilibrium case, by the necessary substitution of general structure/principles for explicit computations of \cite{YZ,FRYZ} made possible by the friendly structure of the Saint Venant equations. We have taken this opportunity also to present an alternative, ``exact steepest-descent'' argument of independent interest for the pointwise Green's kernel bounds obtained through the main inverse Laplace transform estimates at low frequencies. The argument differs from the parabolic approximations in \cite{ZH} and from the vertical and horizontal contour approximations in \cite{MZ1,MZ2,YZ}. This recovers the sharp bounds of \cite{MZ1,MZ2,YZ} while clarifying relations to the classical steepest descent method.

Theorem~\ref{main} establishes nonlinear asymptotic orbital stability for reduced Lax and reduced undercompressive shocks\footnote{For a profile of reduced overcompressive type, zero is a root of multiplicity at least two of the Evans--Lopatinsky determinant. Indeed, by \eqref{lineareqgoodLP_at_lambda_0} and the count \eqref{typerel}, the first column of $M(0)$ in \eqref{concise_notations} and at least $r+1$ fast-mode columns lie in $\{0\}^n\times\CC^r$. Thus the Evans--Lopatinsky condition fails, since it requires a simple zero at the translational eigenvalue $\lambda=0$.}. The solution approaches the manifold of translates of the unperturbed profile with $\eta(t)$ uniformly small. In Section~\ref{Sec:nonlinear}, we follow \cite{YZ} and apply the Strichartz-type estimates of Lemma~\ref{Glemaux} to bound $\sup_{x\in\RR_*}\int_0^t(1+s)^{-1/2}|\widetilde U(x,s)|\,ds$ uniformly in $t$. For spatially localized quadratic terms, we use the $(1+s)^{-1/2}$ decay of one factor and this vertical estimate for the other. This avoids a logarithmic loss in the $L^p$ decay bounds and closes the bootstrap \eqref{key}.

In Section~\ref{sec:phaseconv} we prove convergence to a single translate (Theorem~\ref{thm:phaseconv}) by showing that the shock phase $\eta(t)$ in \eqref{phaseDuhamel} tends to the limiting value $\eta_\infty$ given by \eqref{phlimit}. To identify $\eta_\infty$, we first study the phase kernel. In Lemma~\ref{lem:phres} we show that $G^\eta(t;y)\to\psi(y)$ as $t\to\infty$ for each fixed $y\ne0$ and identify $\psi(y)$ as the residue of the Laplace transform $G^\eta_\lambda(y)$ at $\lambda=0$. Together with the uniform bound on the phase kernel, this pointwise convergence suffices to pass to the limit in the initial-data term of \eqref{phaseDuhamel}. The main difficulty lies in showing that the incoming Gaussian contributions to $\eta(t)-\eta_\infty$ tend to zero. A direct application of the decay estimates of Theorem~\ref{main} yields only a uniform bound of order $\mathcal O(\eps^2)$. To overcome this difficulty, we establish in Appendix~\ref{app:outloc} a new outgoing characteristic localization estimate \eqref{outloc}. For reduced Lax shocks, we further show that $\psi\equiv(-\ell_{\rm sh},0)$, yielding the relative $u$-mass formula \eqref{phaseformula} in the spirit of \cite{L2} and \cite[Remark~1.3]{YZ}. The existence and uniqueness of $\ell_{\rm sh}$ in \eqref{lshchar} follow from Majda's reduced Lopatinsky condition \cite{Ma}, itself a consequence of the Evans--Lopatinsky condition by \eqref{ELderiv}. For reduced undercompressive shocks, the outgoing reduced eigenvectors may span $\RR^n$, in which case no row vector $\ell_{\rm sh}$ satisfies \eqref{lshchar}. We therefore retain the nonlinear correction in \eqref{phlimit}.

We expect the outgoing characteristic localization estimate \eqref{outloc} to extend to smooth shock profiles of the general relaxation system \eqref{generalsystem}--\eqref{e:FQ-block} studied by Mascia and Zumbrun \cite{MZ1,MZ2}. An analogous estimate may also hold for Lax and undercompressive viscous shocks of hyperbolic--parabolic systems (see, e.g., \cite{MN,MZ4,MZ5,ZNS,HRZ,RaZ,LZ,YZ3}). In both settings, such an estimate should allow us to adapt the argument of Section~\ref{sec:phaseconv} to prove phase convergence for small $L^1\cap H^s$ perturbations. Another interesting problem would be to carry out the omitted overcompressive case similarly as in \cite{HoZ,HRZ,RaZ}, showing asymptotic convergence to the manifold of nearby standing wave solutions, containing not only translations but modifications in shape.

Other interesting directions for further study would be the numerical Evans function studies determining Evans-Lopatinsky stability of (continuous and discontinuous) profiles for interesting models, in particular the Richard--Gavrilyuk  model and models of extended thermodynamics. Of particular interest would be rigorous computer-assisted proof (CAP) as carried out in \cite{BBHY,BZ}. See Remark~\ref{numrmk}. An interesting analytical problem is to treat nonlinear stability in the case occurring for certain profiles of the Richard--Gavrilyuk  model that dissipativity of endstates fails neutrally, due to existence of purely convective modes. See \cite{RYZ} for an analysis in this direction.

Of interest on the spectral side is the question whether the Evans function (appropriately renormalized) transitions continuously to the Evans--Lopatinsky condition as traveling waves transition from smooth to discontinuous profiles with increasing amplitude; see \cite{BHZ} for related studies of type-changing shocks in MHD. Finally, we mention the intriguing question of profiles with {\it multiple subshocks}, discussed in \cite{Z3}. Do they arise in interesting scenarios for interesting physical systems? And, if so, how does this change the estimates and stability conclusions of the present paper?

{\bf Acknowledgement.}  Thanks to Bj\"orn de Rijk, L. Miguel Rodrigues, Gregory Faye, and Heinrich Freist\"uhler for their interest in the project, and ongoing discussions of these and related issues. J.A. thanks Björn de Rijk for facilitating a one-month research stay in Bloomington, partially funded by the Deutsche Forschungsgemeinschaft (DFG, German Research Foundation) -- Project-ID 491897824. J.A. is also grateful to Indiana University for their warm hospitality during the visit. We acknowledge assistance from OpenAI’s Codex in developing and refining the phase-convergence argument, especially the outgoing characteristic localization estimate in Appendix~\ref{app:outloc}. The authors take full responsibility for the mathematical arguments and conclusions.
\section{Preliminaries}\label{s:prelims}
\subsection{Setup}\label{s:setup}
Let $N=n+r$. We consider the general hyperbolic relaxation system
\be\label{generalsystem}
U_t+F(U)_x=Q(U),\quad U(x,t)\in \Omega\subset \RR^N,
\ee
where the flux and source are smooth on an open neighborhood of the closed profile range. The full state $U$, the flux $F(U)$, and the source $Q(U)$ have the block form
\be\label{e:FQ-block}
U=\bp u\\ v\ep,\quad F(U)=\bp f(u,v)\\ g(u,v)\ep,\quad Q(U)=\bp 0\\ q(u,v)\ep,\quad u,f\in\RR^n,\quad v,g,q\in\RR^r.\ee
Assume that there is a smooth equilibrium map $v^*=v^*(u)$ such that
\be\label{equilibrium}
q(u,v^*(u))\equiv0,
\ee
and the following structural stability condition holds
\be\label{relaxation}
\sigma\big(q_v(u,v^*(u))\big)\subset \{\lambda\in\CC: \Re\lambda<0\}.
\ee
Throughout the paper we impose the following hypotheses.
\begin{hypothesis}[Stationary relaxation shock with one subshock]\label{hyp:profile}
For a wave of speed $c$, we use the coordinate $x-ct$ and again denote the shifted flux $F(U)-cU$ by $F(U)$. In this frame, the system \eqref{generalsystem} admits a stationary piecewise smooth profile
\be\label{prof}
\bar U(x)=(\bar u(x),\bar v(x)),\qquad x\in \RR_*:=(-\infty,0)\cup(0,\infty),
\ee
with one ``subshock'' discontinuity at $x=0$. On each side of the subshock, the profile solves
\be\label{profileODEs}
F(\bar U)_x=Q(\bar U),\qquad x\gtrless0.
\ee
The Rankine-Hugoniot condition at the subshock is
\be\label{RH_profile}
[F(\bar U)]_0=0,
\ee
where $[h]_0:=h(0^+)-h(0^-)$. The profile converges exponentially to equilibrium endstates $U_\pm=(u_\pm,v_\pm)$, $v_\pm=v^*(u_\pm)$, in the sense that, for $j\ge0$
\be\label{asymptotic_constant}
|\partial_x^j(\bar U(x)-U_\pm)|\lesssim e^{-\theta|x|},\qquad x\gtrless 0.
\ee
\end{hypothesis}
\begin{remark}
The exponential convergence in \eqref{asymptotic_constant} can be derived from the structural assumptions in standard relaxation settings; see \cite[Lemma~1.2]{MZ1}. We keep it as an explicit profile hypothesis because it is used directly in the kernel construction.
\end{remark}
Define the linearized coefficient matrices along the profile by
\be\label{e:AE-def}
A(x):=d_UF(\bar U(x)),\qquad E(x):=d_UQ(\bar U(x)).
\ee
By the block structure of $Q$ \eqref{e:FQ-block}, one has
\be\label{e:E-block}
E(x)=\bp 0_{n\times n}&0_{n\times r}\\ q_u(\bar u(x),\bar v(x))& q_v(\bar u(x),\bar v(x))\ep.
\ee

\begin{hypothesis}[Hyperbolicity, noncharacteristicity, and Lopatinsky stability of the Lax subshock]\label{hyp:hyperbolic-subshock}
For each $x\in\RR_*$, the matrix $A(x)$ \eqref{e:AE-def} has real, simple, nonzero eigenvalues
\be\label{e:char-speeds}
\gamma_1(x)<\gamma_2(x)<\cdots<\gamma_N(x).
\ee
The limiting speeds at $x=0^\pm$ and as $x\to\pm\infty$ are also nonzero and satisfy the same strict ordering. The jump at $x=0$ is a Lax $p$-subshock.  Equivalently, with the labeling in \eqref{e:char-speeds},
\be\label{e:lax-subshock}
\gamma_{p-1}(0^-)<0<\gamma_p(0^-),\qquad\gamma_p(0^+)<0<\gamma_{p+1}(0^+),
\ee
with the evident modifications when $p=1$ or $p=N$. Let $r_j^\pm$ denote right eigenvectors of $A(0^\pm)$ associated with $\gamma_j(0^\pm)$. Moreover, the subshock satisfies the subshock Lopatinsky condition in the sense of Majda \cite{Ma}
\be\label{e:subshock-lopatinsky}
\delta_{\rm sub}:=\det\big([\bar U]_0,r_1^-,\ldots,r_{p-1}^-,r_{p+1}^+,\ldots,r_N^+\big)\neq0,
\ee
where an empty block of eigenvectors is omitted when $p=1$ or $p=N$.
\end{hypothesis}

\begin{hypothesis}[Dissipativity at the limiting states]\label{hyp:diffusive-spectrum}
Set
\be\label{e:AE-limits}
A_\pm:=\lim_{x\to\pm\infty}A(x),\qquad E_\pm:=\lim_{x\to\pm\infty}E(x).
\ee There is a constant $\theta>0$ such that, for all $\xi\in\RR$,
\be\label{dissipativity}
\Re\sigma(E_\pm-\i\xi A_\pm)\le -\theta\f{\xi^2}{1+\xi^2}.
\ee
\end{hypothesis}

\begin{hypothesis}[Reduced hyperbolicity]\label{hyp:reduced-equilibrium}
The reduced equilibrium system
\be\label{equilibrium_system}
u_t+f^*(u)_x=0, \quad f^*(u):=f(u,v^*(u))
\ee
is strictly hyperbolic and noncharacteristic at the endstates $u_\pm$. That is, the matrices $f^*_u(u_\pm)$ have real, distinct, nonzero eigenvalues $a_1^{*\pm},\ldots,a_n^{*\pm}$.
\end{hypothesis}
Consider the $r\times r$ matrix
\be\label{e:fast-mode-matrix}
\begin{pmatrix}0_{r\times n}&I_r\end{pmatrix}E_\pm A_\pm^{-1}\begin{pmatrix}0_{n\times r}\\ I_r\end{pmatrix}.
\ee
By \eqref{relaxation} and~\ref{hyp:hyperbolic-subshock}--\ref{hyp:reduced-equilibrium}, the eigenvalues of \eqref{e:fast-mode-matrix} have nonzero real parts. Indeed, a nonzero purely imaginary eigenvalue would make $E_\pm-\i\xi A_\pm$ singular for some real $\xi\neq0$, contradicting \eqref{dissipativity}, while a zero eigenvalue would contradict the invertibility of $f_u^*(u_\pm)$.

\begin{hypothesis}[Simple real fast modes]\label{hyp:fast-modes}
For notational convenience, we further assume that the eigenvalues of \eqref{e:fast-mode-matrix} are real and distinct.
\end{hypothesis}

\subsection{The perturbation system}
Following \cite[\S 3]{YZ}, we derive an evolution system for the perturbation in Majda coordinates, where the shock location is fixed at the origin. Let $U$ be a solution of \eqref{generalsystem} with initial data $U(0)=U_0$ satisfying
\be\label{support_of_perturbed_data}
{\rm supp}\big(U_0-\bar U\big)\subset (-\infty,-x_0)\cup(x_0,\infty)\quad\text{for some }x_0>0,
\ee
and let $x=\eta(t)$ denote the shock location. The Rankine-Hugoniot condition for $U$ is
\be\label{RH_comparison_solution}
\eta_t[U]_{\eta(t)}=[F(U)]_{\eta(t)}.
\ee
For such data the initial shock location is $\eta(0)=0$.

The Majda perturbation is
\be\label{definition_perturbed_variable}
\widetilde U(x,t):=U(x+\eta(t),t)-\bar U(x).
\ee
This choice aligns the physical discontinuity of $U$ and the reference discontinuity of $\bar U$ at the fixed interface $x=0$.

Define the nonlinear flux and source remainders
\be\label{def:NFQ}
N_F(\widetilde U):=F(\bar U+\widetilde U)-F(\bar U)-A\widetilde U,\quad N_Q(\widetilde U):=Q(\bar U+\widetilde U)-Q(\bar U)-E\widetilde U.
\ee
Thus $N_F(\widetilde U),N_Q(\widetilde U)=\mathcal O(|\widetilde U|^2)$ for $|\widetilde U|_{L^\infty}$ small enough. Using \eqref{profileODEs}, the perturbation satisfies
\be\label{perturbedinterior}
\widetilde U_t-\eta_t\bar U_x+(A\widetilde U)_x-E\widetilde U=\eta_t\widetilde U_x-\partial_xN_F(\widetilde U)+N_Q(\widetilde U),\quad x\gtrless 0.
\ee
Combining \eqref{RH_profile} and \eqref{RH_comparison_solution}, the Rankine-Hugoniot condition for \eqref{perturbedinterior} is
\be\label{perturbedexterior}
-\eta_t[\bar U]_0+[A\widetilde U]_0=\eta_t[\widetilde U]_0-[N_F(\widetilde U)]_0.
\ee

\subsection{Coordinate change: the good unknown}\label{s:lop}
The starting point for our analysis is to derive a generalized spectral stability condition following \cite{Kr,Ma,Me,Er1,Er2,JLW,Z1,Z2} in the form of an Evans-Lopatinsky determinant, afterward carrying out resolvent bounds, linearized estimates, and ultimately a nonlinear iteration yielding our final results. 

To isolate the linearized dynamics, we recast the exact nonlinear perturbation equations as a linear fixed-interface transmission problem with nonlinear interior and boundary sources:
\be\label{lineareq}
\left\{\begin{aligned}
\widetilde U_t-\eta_t\bar U_x+(A\widetilde U)_x-E\widetilde U&=\calN_{\rm int},\\
-\eta_t[\bar U]_0+[A\widetilde U]_0&=\calN_{\rm bd},
\end{aligned}\right.\qquad\left\{\begin{aligned}
\widetilde U(x,0)&=\widetilde U_0(x),\\
\eta(0)&=0.
\end{aligned}\right.
\ee
Here, the nonlinear interior and boundary source terms are
\be\label{defsource}
\calN_{\rm int}:=\eta_t\widetilde U_x-\partial_xN_F(\widetilde U)+N_Q(\widetilde U),\qquad\calN_{\rm bd}:=\eta_t[\widetilde U]_0-[N_F(\widetilde U)]_0.
\ee
For the Evans--Lopatinsky construction it is convenient to introduce the good unknown
\be\label{def:good-unknown}
W:=\widetilde U-\eta\bar U_x.
\ee
Then \eqref{lineareq} becomes, using \eqref{profileODEs},
\be\label{lineareqgood}
\left\{\begin{aligned}W_t+(AW)_x-EW&=\calN_{\rm int},\\
-\eta_t[\bar U]_0+\eta[Q(\bar U)]_0+[AW]_0&=\calN_{\rm bd},\end{aligned}\right.\qquad\left\{\begin{aligned}
W(x,0)&=\widetilde U_0(x),\\
\eta(0)&=0,\end{aligned}\right.
\ee
where we note, since $\eta(0)=0$, the initial data for the good unknown is $W_0=\widetilde U_0=U_0-\bar U$.

We derive the Evans--Lopatinsky condition from the resolvent of \eqref{lineareqgood} and use it for the long-time estimates. The short-time transmission problem is controlled by the subshock Lopatinsky condition \eqref{e:subshock-lopatinsky}. To this end, we reexpress \eqref{lineareqgood} formally using the Laplace transform. Denoting Laplace transforms by $\check{\cdot}$, we obtain
\ba\label{lineareqgoodLP}
\check W_x- \mathcal A(\cdot,\lambda)\check W &=A^{-1}\check{\calN}_{\rm int}(\lambda)+A^{-1}W_0,\\
\check\eta(\lambda)[Q(\bar U)-\lambda\bar U]_0+[A\check W]_0&=\check{\calN}_{\rm bd}(\lambda),
\ea
where
\be\label{def:mathcalA}
\mathcal A(\cdot,\lambda):=A^{-1}(E-\lambda I_N-A_x),
\ee
and $I_N$ is the $N\times N$ identity matrix. From this framework we may determine solvability following Kreiss-Majda \cite{Kr,Ma} by linear algebraic computations together with Parseval's identity.

\br
\label{remark_good_unknowns_eigenfunction}
The effect of introducing the good unknown $W$ is twofold. First, the inhomogeneity $-\eta_t\bar U_x$ in \eqref{lineareq} is removed from the interior linearized equation. Second, on the homogeneous linearized level, the $W$-equation is independent of $\eta$, while the boundary equation determines the coupling with the shock location.

By translation invariance, one expects a zero eigenfunction involving the derivative of the profile. Indeed, at $\lambda=0$, the homogeneous version of \eqref{lineareqgoodLP} is
\be\label{lineareqgoodLP_at_lambda_0}
(A\check W)_x-E\check W=0,\qquad \check\eta(0)[Q(\bar U)]_0+[A\check W]_0=0.
\ee
Using \eqref{profileODEs}, one finds that $(\check W,\check\eta(0))=(\bar U_x,-1)$ is an eigenfunction at $\lambda=0$.
\er

\br
\label{original_unknowns_pole}
Returning to the original Majda variable $\widetilde U$, the eigenfunction $(\bar U_x,-1)$ found in Remark~\ref{remark_good_unknowns_eigenfunction} corresponds to $\check{\widetilde U}=\check W+\check\eta(0)\bar U_x=\bar U_x-\bar U_x=0$. Thus, in the original variable $\widetilde U$, the pole at $\lambda=0$ enters only through the shock-location variable $\eta$. This cancellation is responsible for analyticity of the $\widetilde U$-propagator kernels near $\lambda=0$; see Lemma~\ref{GKanalytic}.
\er

\subsection{Linear dispersion relations and the domain of consistent splitting}
Freezing the coefficients in \eqref{lineareqgood} at the endstates $U_\pm$ yields the constant-coefficient linearized equations
\[
W_t+A_\pm W_x=E_\pm W .
\]
Substituting the normal mode $W=e^{\lambda t+i\xi x}W_{\rm cst}$ gives the dispersion relation
\begin{equation}\label{e:dispersion-relation}
\Delta_\pm(\lambda,\xi):=\det\big(\lambda I_N-E_\pm+i\xi A_\pm\big)=0,\qquad \xi\in\RR .
\end{equation}
Equivalently, for each fixed $\xi\in\RR$, the temporal dispersion roots are the eigenvalues of $E_\pm-i\xi A_\pm$ and we define the dispersion curves by
\begin{equation}\label{e:dispersion-curves}
\mathcal D_\pm:=\big\{\lambda\in\CC:\Delta_\pm(\lambda,\xi)=0\text{ for some }\xi\in\RR\big\}.
\end{equation}
Thus, if $\lambda_j^\pm(\xi)$, $1\le j\le N$, denotes a continuous enumeration of the eigenvalues of $E_\pm-i\xi A_\pm$, then $\mathcal D_\pm=\bigcup_{j=1}^N\big\{\lambda_j^\pm(\xi):\xi\in\RR\big\}$. Recall \eqref{def:mathcalA} and set
\begin{equation}\label{limiting_matrices}
\mathcal A_\pm(\lambda):=\mathcal A(\pm\infty,\lambda)=A_\pm^{-1}(E_\pm-\lambda I_N).
\end{equation}
Since $\det\big(\mathcal A_\pm(\lambda)-i\xi I_N\big) = \det(A_\pm^{-1}) \det\big(E_\pm-\lambda I_N-i\xi A_\pm\big)$, it follows that
\[
\mathcal A_\pm(\lambda)\text{ has a center manifold}\quad\Longleftrightarrow\quad\lambda\in\mathcal D_\pm .
\]
We define the domain of consistent splitting to be the connected component
\begin{equation}\label{domain_consistent_splitting}
\Lambda:=\text{the connected component of }\CC\setminus(\mathcal D_-\cup\mathcal D_+)\text{ containing } \{\Re\lambda>0\}.
\end{equation}
This definition is meaningful because~\ref{hyp:diffusive-spectrum} implies that $\Re\lambda_j^\pm(\xi)\leq-\theta \xi^2(1+\xi^2)^{-1}\leq 0$, so that the open right half-plane does not intersect $\mathcal D_-\cup\mathcal D_+$. We next record the low-frequency structure of the dispersion curves near the origin. By~\ref{hyp:diffusive-spectrum}, for each fixed $\xi_0>0$ there is $c_{\xi_0}>0$ such that
\be\label{largexi}
\Re\sigma(E_\pm-i\xi A_\pm)\le -c_{\xi_0},\qquad |\xi|\ge \xi_0 .
\ee
Thus, to analyze the dispersion curves in the low-frequency spectral regime $\lambda\in B(0,\delta)$ with $\delta>0$ sufficiently small, it suffices to consider $|\xi|<\xi_0$, since $\Re\lambda_j(\xi)$ is uniformly negative for $|\xi|\geq\xi_0$.
\begin{lemma}\label{low_dispersion}
    Assume~\ref{hyp:diffusive-spectrum} and~\ref{hyp:reduced-equilibrium}. There exists $\xi_0>0$ such that for $|\xi|<\xi_0$    \begin{align*}
\sigma(E_\pm - i\xi A_\pm)= \{\lambda_1^\pm(\xi),\ldots,\lambda_n^\pm(\xi)\}\cup\{\lambda_{n+1}^\pm(\xi),\ldots,\lambda_N^\pm(\xi)\}
\end{align*}
 where $\lambda_j^\pm(\xi)$, for $j=1,\ldots,n$ are analytic at $\xi=0$ and expandable as
     \begin{align*}
\lambda_j^\pm(\xi) = -i\xi a_j^{*\pm} - \xi^2\beta_j^{*\pm} + O(|\xi|^3),
\end{align*}
     where $a_j^{*\pm}$ are the eigenvalues of $f_u^*(u_\pm)$ as defined in~\ref{hyp:reduced-equilibrium} and $\beta_j^{*\pm} >0$ are given by
     \[
- l_j^{*\pm}A_{12,\pm}E_{22,\pm}^{-1}\left(E_{22,\pm}^{-1}E_{21,\pm}f^*_{u}(u_\pm)+ A_{21,\pm} - A_{22,\pm}E_{22,\pm}^{-1}E_{21,\pm} \right)r_j^{*\pm},
\]
     where $l_j^{*\pm}$ and $r_j^{*\pm}$ are the left and right eigenvectors, respectively, of $f^*_{u}(u_\pm)$ rescaled so that $l_j^{*\pm}r_j^{*\pm}=1$, and $\lambda_j^\pm(\xi)$, for $j=n+1,\ldots,N$, are continuous for $|\xi|<\xi_0$ and satisfy \[\max_{ j=n+1,\ldots,N}\sup_{|\xi|<\xi_0} \Re \lambda_{j}^\pm(\xi)<0.\]
Correspondingly, the eigenvectors associated to $\lambda_j^\pm(\xi)$ for $j=1,\ldots,n$ expand as    \begin{align*}
\bp r_j^{*\pm}\\ -E_{22,\pm} ^{-1}E_{21,\pm}r_j^{*\pm}\ep+\mathcal{O}(\xi),
\end{align*}
where $r_j^{*\pm}$ is the eigenvector of $f^*_{u}(u_\pm)$ associated to $a_j^{*\pm}$.
\end{lemma}

\begin{proof}
  First, we observe that, at $\xi = 0$, $\sigma(E_\pm) = \{0\}\cup \sigma\big(q_{v}(u_\pm,v_\pm)\big)$ where $0$ is an eigenvalue of multiplicity $n$ separated from the remaining eigenvalues $\sigma\big(q_{v}(u_\pm,v_\pm)\big)$ by \eqref{relaxation}. We will apply Kato's perturbation theory to resolve the $0$-group eigenvalues of $E_\pm -i \xi A_\pm$ bifurcating from the $0$ eigenvalue of $E_\pm$ as $\xi$ becomes nonzero. Let $\delta>0$ be small enough such that $\sigma\big(q_{v}(u_\pm,v_\pm)\big)\cap B(0,\delta)=\emptyset$ and set the total projection
 \[
P_\pm(\xi):=\f{1}{2\pi i}\int_{\Gamma}\big(\zeta I_N-(E_\pm - i\xi A_\pm)\big)^{-1}\,d\zeta,
\]
 where $\Gamma=\partial B(0,\delta)$ is positively oriented. This projection is analytic at $\xi=0$ and its power series expansion
 \[
\begin{aligned}
P_\pm(\xi)&=\f{1}{2\pi i}\int_{\Gamma}R_\pm(\zeta)\big(I_N+i\xi A_\pm R_\pm(\zeta)\big)^{-1}\,d\zeta=\f{1}{2\pi i}\int_{\Gamma}R_\pm(\zeta)\sum_{j=0}^\infty\big(-i\xi A_\pm R_\pm(\zeta)\big)^j\,d\zeta\\
&=\sum_{j=0}^\infty\f{1}{2\pi i}\int_{\Gamma}R_\pm(\zeta)\big(-iA_\pm R_\pm(\zeta)\big)^j\,d\zeta \xi^j =: \sum_{j=0}^\infty P_{j,\pm}\xi^j,
\end{aligned}
\]
 where $R_\pm(\zeta)=\big(\zeta I_N-E_\pm \big)^{-1}$, converges provided that $|\xi|\sup_{\zeta\in \Gamma}|A_\pm R_\pm(\zeta)|<1$. Next, set the transformation function $\mathcal C_\pm (\xi)$ to be the solution of the initial value problem
\be\label{transformation_func}
\mathcal C_\pm' (\xi)=[ P_\pm'(\xi), P_\pm(\xi)] \mathcal C_\pm (\xi),\quad \mathcal C_\pm(0)=I_N,
\ee
 which is, by the analyticity of $P_\pm(\xi)$, analytic at $\xi=0$, and satisfies \[ \mathcal C_\pm(\xi)  P_\pm (0) \mathcal C_\pm(\xi)^{-1}=P_\pm (\xi).\]
 We pause to note $[\cdot,\cdot]$ in \eqref{transformation_func} denotes commutator. The latter property implies that $\mathcal C_\pm(\xi)$ is a bijective map from ${\rm ran}(P_\pm(0))$ $\big({\rm ran}(I_N-P_\pm(0))\big)$ to ${\rm ran}(P_\pm(\xi))$ $\big({\rm ran}(I_N-P_\pm(\xi))\big)$. Therefore the operator $\mathcal C_\pm(\xi)^{-1}\left(E_\pm-i\xi A_\pm\right)\mathcal C_\pm(\xi)$ is block-diagonal with respect to the fixed decomposition $\mathbb{C}^N={\rm ran}(P_\pm(0))\oplus {\rm ran}(I_N-P_\pm(0))$. We compute
\[
\begin{aligned}
P_\pm (0)& =P_{0,\pm }=\f{1}{2\pi i}\int_{\Gamma}\bp\zeta I_n&0_{n\times r}\\ -E_{21,\pm}&\zeta I_r-E_{22,\pm} \ep^{-1}d\zeta\\
&=\f{1}{2\pi i}\int_{\Gamma}\bp\zeta^{-1} I_n&0_{n\times r}\\ \zeta^{-1}(\zeta I_r-E_{22,\pm} )^{-1}E_{21,\pm}&(\zeta I_r-E_{22,\pm} )^{-1}\ep d\zeta=\bp I_n&0_{n\times r}\\ -E_{22,\pm} ^{-1}E_{21,\pm}&0_r\ep\\
I_N-P_\pm (0)&=\bp 0_n&0_{n\times r}\\ E_{22,\pm} ^{-1}E_{21,\pm}&I_r\ep
\end{aligned}
\]
to find that ${\rm ran}(P_\pm(0))$ and ${\rm ran}(I_N-P_\pm(0))$ are respectively spanned by the columns of the matrices
\[
\bp I_n\\ -E_{22,\pm} ^{-1}E_{21,\pm}\ep\quad \text{and}\quad\bp 0_{n\times r}\\ I_r\ep.
\]
We then assert that the matrix \[M_\pm(\xi):=S_\pm^{-1}\mathcal C_\pm(\xi)^{-1}\left(E_\pm-i\xi A_\pm\right)\mathcal C_\pm(\xi)S_\pm,\quad\text{where}\quad S_\pm:=\bp I_n&0_{n\times r}\\ -E_{22,\pm} ^{-1}E_{21,\pm}&I_r\ep,\] must take the block diagonal form
\[
M_\pm(\xi)=\bp M_{11,\pm}(\xi)&0_{n\times r}\\0_{r\times n}&M_{22,\pm}(\xi)\ep
\] and be analytic at $\xi=0$. There then holds spectral decomposition \[\sigma(E_\pm-i\xi A_\pm)=\sigma(M_\pm(\xi))=\sigma(M_{11,\pm}(\xi))\cup\sigma(M_{22,\pm}(\xi)).\] We now compute the expansion of $M_\pm(\xi)$. We have {\scriptsize
\[
\begin{aligned}
P_{1,\pm}&=\f{1}{2\pi i}\int_{\Gamma}R_\pm(\zeta)\big(-iA_\pm R_\pm(\zeta)\big)d\zeta\\
&=\left(\begin{array}{cc}iA_{12,\pm}E_{22,\pm}^{-2}E_{21,\pm}\\iE_{22,\pm}^{-1}\left(A_{21,\pm}-(A_{22,\pm}+E_{21,\pm}A_{12,\pm}E_{22,\pm}^{-1})E_{22,\pm}^{-1}E_{21,\pm}\right)+iE_{22,\pm}^{-2}E_{21,\pm}\left(A_{11,\pm}-A_{12,\pm}E_{22,\pm}^{-1}E_{21,\pm}\right)\end{array}\right.\\ &\quad\left.\begin{array}{c}iA_{12,\pm}E_{22,\pm} ^{-1}\\-iE_{22,\pm}^{-1}E_{21,\pm}A_{12,\pm}E_{22,\pm}^{-1}\end{array}\right).
\end{aligned}
\]}
Expanding the solution of \eqref{transformation_func} and its inverse yields
\[
\mathcal C_\pm(\xi)=I_N+\mathcal C_{1,\pm}\xi+\mathcal{O}(\xi^2),\quad\mathcal C_\pm(\xi)^{-1}=I_N-\mathcal C_{1,\pm}\xi+\mathcal{O}(\xi^2),
\]
where
\[
\mathcal C_{1,\pm}=-P_{0,\pm}P_{1,\pm}+P_{1,\pm}P_{0,\pm}.
\]
Therefore the analytic matrix $M_\pm(\xi)$ expands as 
\[
\begin{aligned}
M_\pm(\xi)=&\,S_{\pm}^{-1}E_\pm S_{\pm}+S_{\pm}^{-1}\left(- i A_\pm + E_\pm \mathcal C_{1,\pm}-\mathcal C_{1,\pm}E_\pm\right) S_{\pm}\xi+\mathcal{O}(\xi^2)
\end{aligned}
\]
where
\[
\begin{aligned}
S_{\pm}^{-1}E_\pm S_{\pm}&=\bp 0_{n}&0_{n\times r}\\0_{r\times n}&E_{22,\pm}\ep,\\
S_{\pm}^{-1}\big(- i A_\pm &+ E_\pm \mathcal C_{1,\pm}-\mathcal C_{1,\pm}E_\pm\big) S_{\pm}\\
&=\bp -i(A_{11,\pm}-A_{12,\pm}E_{22,\pm}^{-1}E_{21,\pm} )&0_{n\times r}\\0_{r\times n}&- iE_{22,\pm}^{-1}E_{21,\pm}A_{12,\pm} - iA_{22,\pm}\ep.
\end{aligned}
\]
Differentiating $q(u,v^*(u))\equiv 0$ \eqref{equilibrium} and $f^*(u)=f(u,v^*(u))$ \eqref{equilibrium_system} with respect to $u$ and evaluating at $u_\pm$ yields
 \[E_{21,\pm}+E_{22,\pm}v^*_{u}(u_\pm)=0\quad\text{and}\quad f^*_{u}(u_\pm)=A_{11,\pm}+A_{12,\pm}v^*_{u}(u_\pm), \] whence  $f^*_{u}(u_\pm)=A_{11,\pm}-A_{12,\pm}E_{22,\pm}^{-1}E_{21,\pm}$.  The computations show that the analytic $1-1$ block $M_{11,\pm}(\xi)=-if^*_{u}(u_\pm)\xi+\mathcal{O}(\xi^2)$ and the analytic $2-2$ block $M_{22,\pm}(\xi)=E_{22,\pm}- i(E_{22,\pm}^{-1}E_{21,\pm}A_{12,\pm} +A_{22,\pm})\xi+\mathcal{O}(\xi^2)$.   The eigenvalues of $M_{22,\pm}(\xi)$, denoted as $\lambda_j^\pm(\xi)$ for $j=n+1,\ldots,N$, are continuous, and, by assumption \eqref{relaxation}, satisfy $\Re\lambda_j^\pm<-\gamma$ for $|\xi|<\xi_0$. By~\ref{hyp:reduced-equilibrium}, the eigenvalues of $M_{11,\pm}(\xi)$, denoted as $\lambda_j^\pm(\xi)$ for $j=1,\ldots,n$, are distinct at the leading $\mathcal{O}(\xi)$ order, hence analytic and expandable as $\lambda_j^\pm(\xi)=-i\xi a_j^{*\pm}+\mathcal{O}(\xi^2)$. It remains to compute the $\mathcal{O}(\xi^2)$ term in the expansion of $\lambda_j^\pm(\xi)$. Let $M_{11,\pm}=-if^*_{u}(u_\pm)\xi+ M_{11,\pm,2}\xi^2+\mathcal{O}(\xi^3)$ and $l_j^{*\pm}$ and $r_j^{*\pm}$ be the left and right eigenvectors, respectively, of $f^*_{u}(u_\pm)$ rescaled so that $l_j^{*\pm}r_j^{*\pm}=1$. Then the $\mathcal{O}(\xi^2)$ term is given by the Rayleigh quotient $l_j^{*\pm} M_{11,\pm,2}r_j^{*\pm}\xi^2$. Direct computation shows \[M_{11,\pm,2}=A_{12,\pm}E_{22,\pm}^{-1}\left(E_{22,\pm}^{-1}E_{21,\pm}f^*_{u}(u_\pm)+ A_{21,\pm} - A_{22,\pm}E_{22,\pm}^{-1}E_{21,\pm} \right),\] 
 whence $l_j^{*\pm} M_{11,\pm,2}r_j^{*\pm}\in \mathbb{R}$.~\ref{hyp:diffusive-spectrum} forces $l_j^{*\pm} M_{11,\pm,2}r_j^{*\pm}<0$.
  \end{proof}
  \begin{corollary}[Dissipative curve and domain of consistent splitting]
\label{consistent-splitting}
Assume~\ref{hyp:hyperbolic-subshock},~\ref{hyp:diffusive-spectrum}, and \ref{hyp:reduced-equilibrium}. Then there exists $\theta_d>0$ such that every dispersion branch satisfies
\be\label{e:lambda-plane-dissipativity}
\Re\lambda_j^\pm(\xi)\le-\theta_d\f{\big(\Im\lambda_j^\pm(\xi)\big)^2}{1+\big(\Im\lambda_j^\pm(\xi)\big)^2},\qquad\xi\in\RR,\quad 1\le j\le N .
\ee
Equivalently, the dispersion curves lie to the left of the dissipative curve
\be\label{lambdadiss}
\lambda_{\rm diss}(\tau)=i\tau-\theta_d\f{\tau^2}{1+\tau^2},\qquad \tau\in\RR .
\ee
Consequently, the open region to the right of this curve,
\be\label{e:dissipative-region}
\Omega_{\rm diss}:=\left\{\lambda\in\CC:\Re\lambda>-\theta_d\f{(\Im\lambda)^2}{1+(\Im\lambda)^2}\right\},
\ee
is contained in the domain of consistent splitting $\Lambda$. Moreover, for every $\lambda\in\Lambda$, the eigenvalues $\gamma_j^\pm(\lambda)$ of $\mathcal A_\pm(\lambda)$ may be ordered so that
\ba
\Re \gamma^-_1(\lambda),\ldots,\Re \gamma^-_{p-1}(\lambda)&>0,&\Re \gamma^-_p(\lambda),\ldots,\Re \gamma^-_{N}(\lambda)&<0,\\
\Re \gamma^+_1(\lambda),\ldots,\Re \gamma^+_{p}(\lambda)&>0,&\Re \gamma^+_{p+1}(\lambda),\ldots,\Re \gamma^+_{N}(\lambda)&<0.
\ea
\end{corollary}

\begin{proof}
Let $\theta>0$ be the constant in \eqref{dissipativity} so that $\Re\lambda_j^\pm(\xi)\leq-\theta\xi^2/(1+\xi^2)$, $\xi\in\RR$. Recall Lemma~\ref{low_dispersion} and consider the case $|\xi|<\xi_0$. For $1\leq j\leq n$,  $\lambda_j^\pm(\xi)=-i a_j^{*\pm}\xi-\beta_j^{*\pm}\xi^2+\mathcal O(|\xi|^3)$, with $ a_j^{*\pm}\neq 0$ and $\beta_j^{*\pm}>0$. Hence, there exists $C>1$ such that $C^{-1}|\xi|\leq |\Im\lambda_j^\pm(\xi)|\leq C|\xi|$ uniformly for $|\xi|<\xi_0$ and $1\leq j\leq n$. Therefore,
\[
\Re\lambda_j^\pm(\xi)\leq-\theta\f{\xi^2}{1+\xi^2} \leq -\theta\f{C^{-2}(\Im \lambda_j^\pm(\xi))^2}{1+C^{2}(\Im \lambda_j^\pm(\xi))^2}\leq -\f{\theta}{C^4}\f{(\Im \lambda_j^\pm(\xi))^2}{1+(\Im \lambda_j^\pm(\xi))^2}.
\]
 For $n+1\leq j\leq N$, the lemma shows that there exists $c>0$ such that \[\Re\lambda_j^\pm(\xi)\le -c<-c\f{(\Im \lambda_j^\pm(\xi))^2}{1+(\Im \lambda_j^\pm(\xi))^2}.\]
The estimate \eqref{e:lambda-plane-dissipativity} follows for $|\xi|<\xi_0$, $1\leq j\leq N$ after taking $\theta_d\leq \min \{C^{-4}\theta,c\}$. For $|\xi|\geq \xi_0$,~\ref{hyp:diffusive-spectrum} implies for $1\leq j\leq N$
\[
\Re\lambda_j^\pm(\xi)\le-\theta\f{\xi_0^2}{1+\xi_0^2}\leq -\theta\f{\xi_0^2}{1+\xi_0^2}\f{(\Im \lambda_j^\pm(\xi))^2}{1+(\Im \lambda_j^\pm(\xi))^2},
\]
whence \eqref{e:lambda-plane-dissipativity} follows for $|\xi|\geq \xi_0$, $1\leq j\leq N$ after taking $\theta_d\leq \theta\f{\xi_0^2}{1+\xi_0^2}$. Combining, we prove \eqref{e:lambda-plane-dissipativity} for all branches and all $\xi\in\RR$.

Sending $\lambda\rightarrow +\infty$, we find eigenvalues of $\mathcal{A}_\pm(\lambda) = \lambda A_\pm^{-1}( \f{E_\pm}{\lambda}-I_N)$. Thus, by standard perturbation theory, the sign of the eigenvalues is determined through $-A_\pm^{-1}$. Consulting~\ref{hyp:hyperbolic-subshock}, the dimension of the stable (unstable) subspace of $\mathcal{A}_+(\lambda)$ ($\mathcal{A}_-(\lambda)$) is $N-p$ ($p-1$). \end{proof}

\section{Resolvent construction, Evans--Lopatinsky determinant, and integral kernels}
\label{s:resolvent-kernels}
\label{ss:resolvent-EL}
\label{s:ker}

We construct the integral kernels for the good-unknown linearized problem \eqref{lineareqgood} by solving \eqref{lineareqgoodLP}(i) for $x\gtrless0$ and imposing the linearized Rankine--Hugoniot condition \eqref{lineareqgoodLP}(ii) at $x=0$. The resulting finite-dimensional matching system defines the Evans--Lopatinsky determinant $\Delta(\lambda)$: if $\Delta(\lambda)\ne0$, the inhomogeneous resolvent problem is uniquely solvable, while zeros of $\Delta(\cdot)$ correspond to nontrivial solutions of the associated homogeneous transmission problem that decay as $x\to\pm\infty$. We carry out the construction on the domain of consistent splitting $\Lambda$ \eqref{domain_consistent_splitting}, where the dimensions of the stable subspace of $\mathcal A_+(\lambda)$ and the unstable subspace of $\mathcal A_-(\lambda)$ are constant. Since $\mathcal A(x,\lambda)$ converges exponentially to $\mathcal A_\pm(\lambda)$ as $x\to\pm\infty$, as in \eqref{asymptotic_constant}, we may apply the conjugation lemma of M\'etivier and Zumbrun \cite[Lemma~2.6]{MeZ}.
\begin{lemma}\label{conjugation_lemma}
For each $\lambda_0 \in \CC$ there exist a neighborhood $\Omega \subset \CC$ of $\lambda_0$ and coordinate changes $T_\pm(x,\lambda) \in \textnormal{GL}(N, \CC)$ defined on $ \lbrace x \gtrless 0 \rbrace\times \Omega$, smooth in $x$ and analytic in $\lambda$, such that 
\begin{enumerate}[label=(\roman*), leftmargin=*, widest=iii]
\item $T_\pm^{-1}$ is uniformly bounded. There exists $\theta>0$ such that, for every $j,k\in\mathbb N_0$, there exists $C_{j,k}>0$ satisfying
\[
|\partial_\lambda^j \partial_x^k (T_\pm(x,\lambda) - I_N)| \leq C_{j,k} e^{-\theta |x|},\quad x \gtrless 0, \lambda \in \Omega;
\]
\item $T_\pm$ satisfies
\be
\partial_x T_\pm(x,\lambda) = \mathcal{A}(x,\lambda)T_\pm(x,\lambda) - T_\pm(x,\lambda) \mathcal{A}_\pm(\lambda),\quad x \gtrless 0, \lambda \in \Omega.
\ee
\end{enumerate}
\end{lemma}
Hence,  there exist locally analytic coordinate changes $T_\pm(x,\lambda)$, converging exponentially to $I_N$ as $x\rightarrow\pm\infty$, such that, in the new coordinates $\check{z}_\pm:=T_\pm^{-1}\check{W}$, $g_\pm:=T_\pm^{-1}A^{-1}(W_0+\check{\calN}_{\rm int})$, the resolvent equations \eqref{lineareqgoodLP}(i) reduce to constant-coefficient ones:
\be\label{con-resolvent}
(\check{z}_\pm)_x=A_\pm^{-1}(E_\pm-\lambda I_N)\check{z}_\pm+g_\pm=\mathcal{A}_\pm(\lambda) \check{z}_\pm +g_\pm.
\ee
Let $\lambda \in \Lambda$, and let $P_{\pm,u}(\lambda)$ and $P_{\pm,s}(\lambda)$ be the analytic total projections onto the unstable and stable subspaces of $\mathcal{A}_\pm(\lambda)$, respectively. Assuming boundedness of the source term $W_0+\check{\calN}_{\rm int}(\lambda)$, the bounded solutions of \eqref{lineareqgoodLP}(i) on $x\gtrless 0$ can be written as
\be\label{checkv}
\check{W}(x,\lambda)=\left\{\begin{aligned}
&T_-(x,\lambda)\Big(e^{\mathcal{A}_-(\lambda)x}P_{-,u}(\lambda)T_-^{-1}(0^-,\lambda)\check{W}(0^-,\lambda)\\
&+\int_{0^-}^x e^{\mathcal{A}_-(\lambda)(x-y)}P_{-,u}(\lambda)T_-^{-1}(y,\lambda)A^{-1}(y)\left(W_0(y)+\check{\calN}_{\rm int}(y,\lambda)\right)dy\\&-\int_x^{-\infty}e^{\mathcal{A}_-(\lambda)(x-y)}P_{-,s}(\lambda)T_-^{-1}(y,\lambda)A^{-1}(y)\left(W_0(y)+\check{\calN}_{\rm int}(y,\lambda)\right)dy\Big),&x<0,\\
&T_+(x,\lambda)\Big(e^{\mathcal{A}_+(\lambda)x}P_{+,s}(\lambda)T_+^{-1}(0^+,\lambda)\check{W}(0^+,\lambda)\\
&+\int_{0^+}^x e^{\mathcal{A}_+(\lambda)(x-y)}P_{+,s}(\lambda)T_+^{-1}(y,\lambda)A^{-1}(y)\left(W_0(y)+\check{\calN}_{\rm int}(y,\lambda)\right)\,dy \\
&-\int_x^{+\infty}e^{\mathcal{A}_+(\lambda)(x-y)}P_{+,u}(\lambda)T_+^{-1}(y,\lambda)A^{-1}(y)\left(W_0(y)+\check{\calN}_{\rm int}(y,\lambda)\right)dy\Big),&x>0.\end{aligned}\right.
\ee
Setting $x=0^\pm$ in \eqref{checkv} yields
\ba\label{vpm}
\check{W}(0^+,\lambda)=&T_+(0^+,\lambda)\Big(P_{+,s}(\lambda)T_+^{-1}(0^+,\lambda)\check{W}(0^+,\lambda)\\
&-\int_{0^+}^{\infty}e^{-\mathcal{A}_+(\lambda)y}P_{+,u}(\lambda)T_+^{-1}(y,\lambda)A^{-1}(y)\left(W_0(y)+\check{\calN}_{\rm int}(y,\lambda)\right)dy\Big)\\
\check{W}(0^-,\lambda)=&T_-(0^-,\lambda)\Big(P_{-,u}(\lambda)T_-^{-1}(0^-,\lambda)\check{W}(0^-,\lambda)\\
&-\int_{0^-}^{-\infty}e^{-\mathcal{A}_-(\lambda)y}P_{-,s}(\lambda)T_-^{-1}(y,\lambda)A^{-1}(y)\left(W_0(y)+\check{\calN}_{\rm int}(y,\lambda)\right)dy\Big).
\ea
For $\lambda\in\Lambda$, let
\[
\begin{aligned}
{\rm ran}\,P_{-,u}(\lambda)&={\rm span}\{z_{1,-}(\lambda),\ldots,z_{p-1,-}(\lambda)\},\\
{\rm ran}\,P_{+,s}(\lambda)&={\rm span}\{z_{p+1,+}(\lambda),\ldots,z_{N,+}(\lambda)\}.
\end{aligned}
\]
We make the decomposition
\ba\label{Pus}
P_{-,u}(\lambda)T_-^{-1}(0^-,\lambda)\check{W}(0^-,\lambda) &= \alpha_{1,-}(\lambda)z_{1,-}(\lambda)+\cdots+\alpha_{p-1,-}(\lambda)z_{p-1,-}(\lambda),\\
P_{+,s}(\lambda)T_+^{-1}(0^+,\lambda)\check{W}(0^+,\lambda) &= \alpha_{p+1,+}(\lambda)z_{p+1,+}(\lambda)+\cdots+\alpha_{N,+}(\lambda)z_{N,+}(\lambda).
\ea 
By \eqref{vpm} and \eqref{Pus}, the boundary equations \eqref{lineareqgoodLP}(ii) amount to
\ba\label{matchingcon}
\check{\calN}_{\rm bd}(\lambda)=&\check{\eta}(\lambda)\left[Q(\bar U) - \lambda\bar U\right]_0+A(0^+)\check{W}(0^+,\lambda)-A(0^-)\check{W}(0^-,\lambda)\\
=&\check{\eta}(\lambda)\left[Q(\bar U) - \lambda\bar U\right]_0\\
&+ \sum_{i = p+1}^{N}\alpha_{i,+}(\lambda) A(0^+)T_+(0^+,\lambda) z_{i,+}(\lambda)-\sum_{i = 1}^{p-1}\alpha_{i,-}(\lambda) A(0^-)T_-(0^-,\lambda) z_{i,-}(\lambda) \\
&-A(0^+)T_+(0^+,\lambda)\int_{0^+}^{\infty}e^{-\mathcal{A}_+(\lambda)y}P_{+,u}(\lambda)T_+^{-1}(y,\lambda)A^{-1}(y)\left(W_0(y)+\check{\calN}_{\rm int}(y,\lambda)\right)dy\\
&+A(0^-)T_-(0^-,\lambda)\int_{0^-}^{-\infty}e^{-\mathcal{A}_-(\lambda)y}P_{-,s}(\lambda)T_-^{-1}(y,\lambda)A^{-1}(y)\left(W_0(y)+\check{\calN}_{\rm int}(y,\lambda)\right)dy.
\ea

\subsection{The Evans--Lopatinsky condition}\label{s:ELC}
The equations \eqref{matchingcon} can be concisely put as
\ba\label{solvability_equ}
&M(\lambda)\left(\begin{array}{c}\check{\eta}(\lambda)\\a_-(\lambda)\\a_+(\lambda)\end{array}\right)=F(\lambda),
\ea
where we have denoted
\ba\label{concise_notations}
M(\lambda)&:=\left(\left[Q(\bar U) - \lambda\bar U\right]_0\;\Big|\;S_-(\lambda)\;\Big|\; S_+(\lambda)\right),\\
S_-(\lambda)&:= \Big(A(0^-) T_{-}(0^-,\lambda)z_{1,-}(\lambda)\,\Big |\,\cdots\,\Big|\, A(0^-) T_{-}(0^-,\lambda)z_{p-1,-}(\lambda)\,\Big),\\
S_+(\lambda) &:= \Big(A(0^+) T_{+}(0^+,\lambda)z_{p+1,+}(\lambda)\,\Big|\,\cdots\,\Big|A(0^+) T_{+}(0^+,\lambda)z_{N,+}(\lambda)\Bigr),\\
a_- (\lambda) &:= \bp-\alpha_{1,-}(\lambda)&\cdots&-\alpha_{p-1,-}(\lambda)\ep^T,\quad a_+ (\lambda):=\bp \alpha_{p+1,+}(\lambda)&\ldots&\alpha_{N,+}(\lambda)\ep^T,\\
F(\lambda)&:=\check{\calN}_{\rm bd}(\lambda)+A(0^+)T_+(0^+,\lambda)\int_{0^+}^{\infty}e^{-\mathcal{A}_+(\lambda)y}P_{+,u}(\lambda)T_+^{-1}(y,\lambda)A^{-1}(y)\\
&\quad\quad\quad\quad\quad\quad\quad\quad\quad\quad\quad\quad\quad\quad\quad\times\left(W_0(y)+\check{\calN}_{\rm int}(y,\lambda)\right)dy\\
&\quad\;-A(0^-)T_-(0^-,\lambda)\int_{0^-}^{-\infty}e^{-\mathcal{A}_-(\lambda)y}P_{-,s}(\lambda)T_-^{-1}(y,\lambda)A^{-1}(y)\left(W_0(y)+\check{\calN}_{\rm int}(y,\lambda)\right)dy.
\ea
For convenience, we also define transition projections $\Pi_{\pm,{\rm tr}}(\lambda)$, $\Pi_{\check{\eta}(\lambda)}$ as
\ba\label{transition_projections}
\Pi_{\check{\eta}(\lambda)}&=M(\lambda){\rm diag}\big(1,0_{1\times(N-1)}\big)M(\lambda)^{-1},\\
\Pi_{-,{\rm tr}}(\lambda)&=M(\lambda){\rm diag}\big(0,1_{1\times(p-1)},0_{1\times (N-p)}\big)M(\lambda)^{-1},\\
\Pi_{+,{\rm tr}}(\lambda)&=M(\lambda){\rm diag}\big(0_{1\times p},1_{1\times (N-p)}\big)M(\lambda)^{-1},
\ea 
so that
\begin{align*}
F(\lambda)&=\,\check{\eta}(\lambda)\left[Q(\bar U) - \lambda\bar U\right]_0+S_-(\lambda)a_-(\lambda)+S_+(\lambda)a_+(\lambda)\\
&=\Pi_{\check{\eta}(\lambda)}F(\lambda)+\Pi_{-,{\rm tr}}(\lambda)F(\lambda)+\Pi_{+,{\rm tr}}(\lambda)F(\lambda).\\
\end{align*}
We thereby see the solvability of the resolvent problem \eqref{lineareqgoodLP} amounts to $\det(M)\neq 0$, yielding the following definition.
\begin{definition}
On the domain of consistent splitting $\Lambda$ \eqref{domain_consistent_splitting}, we define the Evans--Lopatinsky determinant $\Delta(\lambda)$ as
\be\label{lopatinsky}
\Delta(\lambda):=\det(M(\lambda)),
\ee
where $M(\lambda)$ is the $N\times N$ matrix defined in \eqref{concise_notations}.
\end{definition}
By construction, the Evans--Lopatinsky function is analytic on $\Lambda$, in particular on $\Omega_{\rm diss}$ \eqref{e:dissipative-region}. Moreover, by Lemma~\ref{low_expansion} and the arrangements \eqref{correspondence}, $z_{j,\pm}(\lambda)$ for $j=1,\ldots, N$ can be chosen analytic at $\lambda=0$, and, by Lemma~\ref{conjugation_lemma}, $T_\pm(\lambda)$ are analytic at $\lambda=0$, allowing us to extend $\Delta$ analytically to a neighborhood of $\{\lambda:\; \Re \lambda \geq 0\}$. For origins of this standard argument, see, e.g., \cite{PW,GZ,ZH}.

\begin{definition}
    \label{def:evans_lopatinsky_stability}
Following \cite{Er1,JLW,Z1,Z2,GZ}, we say that a profile $\bar U$ is \emph{Evans--Lopatinsky stable} if $\Delta(\lambda)$ satisfies the \textit{Evans--Lopatinsky Condition} (ELC):
\begin{quote}
    $\Delta(\lambda)$ has no zeros on $\{\Re \lambda \geq 0\}$ except for a single, multiplicity-one root at $\lambda=0$.
\end{quote}
\end{definition}

Evidently, ELC is a generalized spectral stability condition corresponding with the usual notion of spectral stability on the set of consistent splitting, namely, absence of eigenvalues, but also including information on the embedded eigenvalue $\lambda=0$ lying on the boundary of the domain of consistent splitting. The following lemma, the discontinuous-relaxation analogue of the Zumbrun--Serre lemmas of \cite{GZ,Go,ZS}, equates for profiles of standard reduced Lax type---i.e., with Lax-type equilibrium shock---the zero-frequency limit of ELC to profile transversality plus Lopatinsky stability of the associated equilibrium shock. For reduced undercompressive and overcompressive types, there hold alternative descriptions, analogous to those derived for viscous shock profiles in \cite{ZS}.

\bl[Discontinuous Zumbrun-Serre lemma {\cite[Lemma~2.11]{YZ2}}]\label{zslem}
Let $\bar{U}$ be a discontinuous relaxation shock profile \eqref{prof} of \eqref{generalsystem} of reduced Lax type, satisfying~\ref{hyp:profile},~\ref{hyp:hyperbolic-subshock}, and~\ref{hyp:reduced-equilibrium}.
Then,
\be\label{ELderiv}
\partial_\lambda \Delta(0)= \gamma \delta,
\ee
where $\gamma$ is a Melnikov derivative encoding transversality of the profile connection, and $\delta$ is a Lopatinsky determinant encoding stability in the sense of Majda \cite{Ma} of the associated equilibrium shock: $\gamma\neq 0$ and $\delta\neq 0$ corresponding respectively to transversality and stability. 
\el

\br\label{numrmk}
We see for reduced Lax profiles that the low-frequency part of ELC is equivalent to transversality of the traveling-wave connection together with Lopatinsky stability of the associated shock of the reduced equilibrium system. Likewise, as we shall show in Section~\ref{sec:high}, the high-frequency part of ELC follows from Lopatinsky stability at the subshock discontinuity. Together, these reduce verification of ELC for reduced Lax profiles satisfying these low-frequency conditions to nonvanishing of $\Delta$ on the compact set $\{\Re \lambda \geq 0,\, 1/R\leq |\lambda |\leq R\}$ for $R$ sufficiently large, a problem that can be addressed by numerical winding number computations following the general program of \cite{ZH}, as carried out for the Saint Venant equations in \cite{YZ,YZ2}.

We note that, though nonvanishing of $\Delta$ for the 1-D Saint Venant equations was later shown analytically in \cite{SYZ} by a generalized Sturm--Liouville argument, this argument was heavily dependent on dimension, the $2\times 2$ size allowing conversion to second-order scalar form. As relaxation models with nonscalar equilibrium equations of the type we consider here are always of size $3\times 3$ or greater, a general analytic treatment of this nature seems a possibly unrealistic hope that in the general case might better be replaced by numerical investigation, either rigorous (CAP) or nonrigorous.
\er

\subsection{Spatial resolvent kernels}\label{s:reskernel}
We next rewrite the Laplace-transformed solution in terms of spatial resolvent kernels, afterward defining the corresponding temporal kernels by inverse Laplace transform. Fix $\lambda\in\Lambda$ with $\Delta(\lambda)\neq0$. By \eqref{lopatinsky}, $M(\lambda)$ is invertible, so \eqref{solvability_equ} uniquely determines $\check\eta$ and the modal coefficients $a_\pm$. Substituting them, using \eqref{Pus} and \eqref{transition_projections}, into \eqref{checkv} yields the unique solution of \eqref{lineareqgoodLP}:
\ba\label{inverseresolvent}
&\,\check{W}(x,\lambda)\\
=&\,\left\{\begin{aligned}
&T_-(x,\lambda)\Big(-e^{\mathcal{A}_-(\lambda)x}P_{-,u}(\lambda)T_-(0^-,\lambda)^{-1}A(0^-)^{-1}\Pi_{-,{\rm tr}}(\lambda)F(\lambda)\\
&\quad\quad\quad\quad+\int_{0^-}^x e^{\mathcal{A}_-(\lambda)(x-y)}P_{-,u}(\lambda)T_-^{-1}(y,\lambda)A^{-1}(y)\left(W_0(y)+\check{\calN}_{\rm int}(y,\lambda)\right)dy\\&\quad\quad\quad\quad-\int_x^{-\infty}e^{\mathcal{A}_-(\lambda)(x-y)}P_{-,s}(\lambda)T_-^{-1}(y,\lambda)A^{-1}(y)\left(W_0(y)+\check{\calN}_{\rm int}(y,\lambda)\right)dy\Big),&x<0,\\
&T_+(x,\lambda)\Big(e^{\mathcal{A}_+(\lambda)x}P_{+,s}(\lambda)T_+(0^+,\lambda)^{-1}A(0^+)^{-1}\Pi_{+,{\rm tr}}(\lambda)F(\lambda)\\
&\quad\quad\quad\quad+\int_{0^+}^x e^{\mathcal{A}_+(\lambda)(x-y)}P_{+,s}(\lambda)T_+^{-1}(y,\lambda)A^{-1}(y)\left(W_0(y)+\check{\calN}_{\rm int}(y,\lambda)\right)\,dy \\
&\quad\quad\quad\quad-\int_x^{+\infty}e^{\mathcal{A}_+(\lambda)(x-y)}P_{+,u}(\lambda)T_+^{-1}(y,\lambda)A^{-1}(y)\left(W_0(y)+\check{\calN}_{\rm int}(y,\lambda)\right)dy\Big),&x>0,\end{aligned}\right.\\
&\check{\eta}(\lambda)=\bp 1&0_{1\times (N-1)}\ep M(\lambda)^{-1}F(\lambda).
\ea

Following the standard analysis in \cite{ZH,MZ1}, we now introduce the spatial resolvent kernels. We use superscripts to indicate the output variable of each kernel. Thus $G_\lambda^W$ and $K_\lambda^W$ produce the good unknown $\check W$, $G_\lambda^\eta$ and $K_\lambda^\eta$ produce the shock-location variable $\check\eta$, and $G_\lambda^{\widetilde U}$ and $K_\lambda^{\widetilde U}$ produce the original perturbation $\check{\widetilde U}=\check W+\bar U_x\check\eta$. The auxiliary kernel $\mathcal J_\lambda$ denotes the contribution of an interior source to the Rankine--Hugoniot matching equation.
\begin{definition}[Interior-source resolvent kernels]  \label{def:interior_resolvent_kernels} Let $\lambda \in \Lambda$ with $\Delta(\lambda)\neq 0$, and set $\check{\calN}_{\rm bd}(\lambda)=0$ in \eqref{inverseresolvent}. Gathering terms in different $x$, $y$ locations, the $\check{W}$ interior-source resolvent kernel $G_\lambda^W(x;y)$ is defined as
\be\label{def:tildeG}
G_\lambda^W(x;y):=G_\lambda^{W,1}(x;y)+G_\lambda^{W,2}(x;y),
\ee 
where
\ba\label{def:G1lambda}
G_\lambda^{W,1}(x;y):=&\left\{\begin{aligned}
&-T_-(x,\lambda)e^{\mathcal{A}_-(\lambda)(x-y)}P_{-,u}(\lambda)T_-^{-1}(y,\lambda)A^{-1}(y),&x<y<0,\\
&T_-(x,\lambda)e^{\mathcal{A}_-(\lambda)(x-y)}P_{-,s}(\lambda)T_-^{-1}(y,\lambda)A^{-1}(y),&y<x<0,\\
&T_+(x,\lambda)e^{\mathcal{A}_+(\lambda)(x-y)}P_{+,s}(\lambda)T_+^{-1}(y,\lambda)A^{-1}(y),&0<y<x,\\
&-T_+(x,\lambda)e^{\mathcal{A}_+(\lambda)(x-y)}P_{+,u}(\lambda)T_+^{-1}(y,\lambda)A^{-1}(y),&0<x<y,\\
& 0,& \quad \text{otherwise,}
\end{aligned}\right.
\ea
and
\be\label{def:G2tildelambda}
G_\lambda^{W,2}(x;y):=K_\lambda^W(x)\mathcal J_\lambda(y),
\ee
where $K_\lambda^W(x)$ is defined by
\ba\label{deftildeK}
K_\lambda^W(x):=\,&\left\{\begin{aligned}&-T_-(x,\lambda)e^{\mathcal{A}_-(\lambda)x}P_{-,u}(\lambda)T_-(0^-,\lambda)^{-1}A(0^-)^{-1}\Pi_{-,{\rm tr}}(\lambda),&x<0,\\
&T_+(x,\lambda)e^{\mathcal{A}_{+}(\lambda)x}P_{+,s}(\lambda)T_+(0^+,\lambda)^{-1}A(0^+)^{-1}\Pi_{+,{\rm tr}}(\lambda),&x>0,
\end{aligned}\right.
\ea
and $\mathcal J_\lambda(y)$ is defined by 
\be\label{def:tildeG1lambda}
\mathcal J_\lambda(y):=\left\{\begin{aligned}&A(0^+)T_+(0^+,\lambda)e^{-\mathcal{A}_+(\lambda)y}P_{+,u}(\lambda)T_+^{-1}(y,\lambda)A^{-1}(y),&y>0,\\
&A(0^-)T_-(0^-,\lambda)e^{-\mathcal{A}_-(\lambda)y}P_{-,s}(\lambda)T_-^{-1}(y,\lambda)A^{-1}(y),&y<0,\end{aligned}\right.
\ee
 and the $\check{\eta}$ interior-source resolvent kernel $G_\lambda^\eta$ is defined as
\be\label{G1lambda}
G_\lambda^\eta(y):=K_\lambda^\eta\mathcal J_\lambda(y),
\ee
where $K_\lambda^\eta$ is defined by
\be\label{K1lambda}
K_\lambda^\eta=\bp 1&0_{1\times (N-1)}\ep M(\lambda)^{-1}.
\ee
Set
\be\label{def:G2}
G_\lambda^{\widetilde U,1}(x;y):=G_\lambda^{W,1}(x;y),\quad G_\lambda^{\widetilde U,2}(x;y):=G_\lambda^{W,2}(x;y)+\bar U_xG_\lambda^\eta(y),
\ee
and
\be\label{def:G}
G_\lambda^{\widetilde U}(x;y):=G_\lambda^{\widetilde U,1}(x;y)+G_\lambda^{\widetilde U,2}(x;y).
\ee 
\end{definition}
Note that \eqref{def:G1lambda} can be put in an alternative form
\ba\label{def:G1lambda_alter}
G_\lambda^{W,1}(x;y)=G_\lambda^{\widetilde U,1}(x;y)=&\left\{\begin{aligned}
&-\mathcal{F}_\lambda^{y\to x}\Pi_{\lambda,u}(y)A^{-1}(y),&x<y<0,\\
&\mathcal{F}_\lambda^{y\to x}\Pi_{\lambda,s}(y)A^{-1}(y),&y<x<0,\\
&\mathcal{F}_\lambda^{y\to x}\Pi_{\lambda,s}(y)A^{-1}(y),&0<y<x,\\
&-\mathcal{F}_\lambda^{y\to x}\Pi_{\lambda,u}(y)A^{-1}(y),&0<x<y,\\
& 0,& \quad \text{otherwise,}
\end{aligned}\right.
\ea
where $\mathcal{F}_\lambda^{y\to x}$ is the solution operator from $y$ to $x$ of the eigenvalue system $\check{W}_x=\mathcal{A}(\cdot,\lambda)\check{W}$. The complementary projections $\Pi_{\lambda,u}(y)$ and $\Pi_{\lambda,s}(y)$ project onto the unstable and stable subspaces at $y$ on the corresponding half-line, respectively. At high frequencies we choose the complements as in Proposition~\ref{prop:WKB_full_diag}. In the coordinates $V=L(x,\lambda^{-1})\check W$, the stable complement at $0^-$ is $\{V_1=0\}$, and the unstable complement at $0^+$ is $\{V_2=0\}$.

To put $G_\lambda^{W,2}(x;y)$ \eqref{def:G2tildelambda} in an alternative form, recalling \eqref{solvability_equ}, \eqref{concise_notations}, and \eqref{transition_projections}, we compute for instance on $x<0$, $y>0$
\ba\label{tildeG2lambda_alter}
G_\lambda^{W,2}(x;y)=&\,T_-(x,\lambda)e^{\mathcal{A}_{-}(\lambda)x}T_-(0^-,\lambda)^{-1}A(0^-)^{-1}S_-(\lambda)\bp 0_{(p-1)\times 1}\;\;-I_{p-1}\;\;0_{(p-1)\times(N-p)}\ep\\
&\,\times M^{-1}(\lambda)A(0^+)T_+(0^+,\lambda)e^{-\mathcal{A}_+(\lambda)y}P_{+,u}(\lambda)T_+^{-1}(y,\lambda)A^{-1}(y)\\
=&\,-\mathcal{F}_\lambda^{0\to x}A(0^-)^{-1}\Pi_{-,{\rm tr}}(\lambda)A(0^+)\mathcal{F}_\lambda^{y\to 0}\Pi_{\lambda,u}(y)A^{-1}(y) \\
=&\,-\mathcal{F}_\lambda^{0\to x}\Pi_{\lambda,u}(0^-)A(0^-)^{-1}\Pi_{-,{\rm tr}}(\lambda)A(0^+)\mathcal{F}_\lambda^{y\to 0}\Pi_{\lambda,u}(y)A^{-1}(y)
\ea
where the last equality follows from the fact that the range of  $A(0^-)^{-1}\Pi_{-,{\rm tr}}(\lambda)$ belongs to the unstable manifold on $x<0$, i.e., $A(0^-)^{-1}\Pi_{-,{\rm tr}}(\lambda)=\Pi_{\lambda,u}(0^-)A(0^-)^{-1}\Pi_{-,{\rm tr}}(\lambda)$.

Similarly, for instance considering $y<0$, we find the alternative form
\ba\label{tildeGetalambda_alter}
G_{\lambda}^\eta(y) = \bp 1&0_{1\times (N-1)}\ep M(\lambda)^{-1} A(0^-) \mathcal{F}_\lambda^{y\rightarrow 0} \Pi_{\lambda,s}(y)A^{-1}(y).
\ea

In addition to these interior-source resolvent kernels analogous to those of the smooth profile case \cite{ZH,MZ1}, we define the $\check{W}$ and $\check{\eta}$ boundary-source resolvent kernels $K_\lambda^W$ and $K_\lambda^\eta$ as follows.
\begin{definition}[Boundary-source resolvent kernels] \label{bsourceGkernel}
Setting $\check{\calN}_{\rm int}(y,\lambda)=0$, $W_0(y)=0$ in \eqref{inverseresolvent} and gathering terms in different $x$ locations, the $\check{W}$ boundary-source resolvent kernel $K_\lambda^W(x)$ is defined by \eqref{deftildeK} and the $\check{\eta}$ boundary-source resolvent kernel $K_\lambda^\eta$ is defined by \eqref{K1lambda}. We set
\be\label{def:K}
K_\lambda^{\widetilde U}(x):=K_\lambda^W(x)+\bar U_xK_\lambda^\eta.
\ee
\end{definition}
The decomposition \eqref{def:G} separates direct propagation from interaction with the subshock. The term $G_\lambda^{\widetilde U,1}=G_\lambda^{W,1}$ is the direct-propagation resolvent kernel: in the time domain it corresponds to waves propagating from $y$ to $x$ along characteristic families without meeting the interface $x=0$. By contrast, $G_\lambda^{W,2}=K_\lambda^W\mathcal J_\lambda$ is the $\check W$-component of the interface-mediated response, while $\bar U_xG_\lambda^\eta$ is its phase component. Thus, $G_\lambda^{\widetilde U,2}$ accounts for same-side reflection, cross-interface transmission, and mixing of spatial modes at the subshock.

\subsection{Temporal Green's kernels}\label{s:tempkernel}
We now define temporal kernels using the complex inversion formula for the Laplace transform. As discussed, e.g., in \cite[p.~212]{YZ}, this may be justified using the short-time Sobolev existence/continuous dependence theory of Majda-M\'etivier \cite{Ma,Me} for the linear system \eqref{lineareqgood} to yield a solution of ``exponential type'', i.e., growing no faster than $e^{\alpha t}$, hence existence of the Laplace transform and validity of the complex inversion formula \cite{D}
\be\label{ILT}
W(x,t)=\f{1}{2\pi i}P.V.\int_{a-i\infty}^{a+i\infty}e^{\lambda t}\check W(x,\lambda) \,d\lambda,
\ee
for any $a>\alpha$, where the equality holds in $L^2_{\rm loc}$ in time.

With one more degree of regularity on the data, the inversion formula holds pointwise in time. One further degree justifies integration by parts, so $\check{(\partial_t W)}=\lambda \check W- W(\cdot, 0)$. This identity validates the Laplace formulation \eqref{lineareqgoodLP} and our solution for $\check W$ in terms of resolvent kernels. Together these steps establish a pointwise-in-time $H^s$ representation formula for data in $H^{s+2}$, that is, a representation in {\it distributional sense}. Using the distributional Fubini theorem \cite{Hormander} to exchange the inverse Laplace integral with the spatial and temporal source integrals, we obtain the desired Duhamel representation in terms of the temporal distributional Green's kernels defined below.

\begin{definition}\label{kerdef}
For $t>0$ the corresponding interior-/boundary- source Green's kernels are defined as
\ba\label{Greenkernel}
G^W(x,t;y):=&\f{1}{2\pi i}P.V.\int_{a-i\infty}^{a+i\infty}e^{\lambda t}G_\lambda^W(x;y)\,d\lambda,&G^\eta(t;y):=&\f{1}{2\pi i}P.V.\int_{a-i\infty}^{a+i\infty}e^{\lambda t}G_\lambda^\eta(y)\,d\lambda,\\
G^{\widetilde U}(x,t;y):=&\f{1}{2\pi i}P.V.\int_{a-i\infty}^{a+i\infty}e^{\lambda t}G_\lambda^{\widetilde U}(x;y)\,d\lambda,&G^{\widetilde U,1}(x,t;y):=&\f{1}{2\pi i}P.V.\int_{a-i\infty}^{a+i\infty}e^{\lambda t}G_\lambda^{\widetilde U,1}(x;y)\,d\lambda,\\
G^{\widetilde U,2}(x,t;y):=&\f{1}{2\pi i}P.V.\int_{a-i\infty}^{a+i\infty}e^{\lambda t}G_\lambda^{\widetilde U,2}(x;y)\,d\lambda,&K^W(x,t):=&\f{1}{2\pi i}P.V.\int_{a-i\infty}^{a+i\infty}e^{\lambda t}K_\lambda^W(x)\,d\lambda,\\
K^\eta(t):=&\f{1}{2\pi i}P.V.\int_{a-i\infty}^{a+i\infty}e^{\lambda t}K_\lambda^\eta\,d\lambda,&K^{\widetilde U}(x,t):=&\f{1}{2\pi i}P.V.\int_{a-i\infty}^{a+i\infty}e^{\lambda t}K_\lambda^{\widetilde U}(x)\,d\lambda,
\ea
where $a$ is a sufficiently large number. For $t < 0$ all Green's kernels are equal to $0$. 
\end{definition}

\begin{proposition}
\label{kernelrelation}
The interior-/boundary- source Green's kernels satisfy 
\be
K^W(x,t)+\bar U_xK^\eta(t)=K^{\widetilde U}(x,t),\quad G^W(x,t;y)+\bar U_xG^\eta(t;y)=G^{\widetilde U}(x,t;y).
\ee
\end{proposition}
With these definitions, equations \eqref{inverseresolvent} can be rewritten in the concise form 
\ba\label{resolventsol}
\check{W}(x,\lambda)=&K_\lambda^W(x)\check{\calN}_{\rm bd}(\lambda)+\int_{-\infty}^\infty G_\lambda^W(x;y)\left(W_0(y)+\check{\calN}_{\rm int}(y,\lambda)\right)dy,\\
\check{\eta}(\lambda)=&K_\lambda^\eta\check{\calN}_{\rm bd}(\lambda)+\int_{-\infty}^\infty G_\lambda^\eta(y)\left(W_0(y)+\check{\calN}_{\rm int}(y,\lambda)\right)dy.
\ea 
Exchanging the order of integration in the inverse Laplace transform formula \eqref{ILT}, we finally get a description of the solution to \eqref{lineareqgood} as 
\ba\label{tildesol}
W(x,t)=&\int_0^tK^W(x,t-s)\calN_{\rm bd}(s)ds+\int_{-\infty}^\infty G^W(x,t;y)W_0(y)dy\\
&\,+\int_0^t\int_{-\infty}^\infty G^W(x,t-s;y)\calN_{\rm int}(y,s)dyds,\\
\eta(t)=&\int_0^t K^\eta(t-s)\calN_{\rm bd}(s)ds+\int_{-\infty}^\infty G^\eta(t;y)W_0(y)dy\\
&\,+\int_0^t\int_{-\infty}^\infty G^\eta(t-s;y)\calN_{\rm int}(y,s)dyds.\ea 
To apply the representation formula on a finite interval $[0,T]$, we regard $\calN_{\rm int}$ and $\calN_{\rm bd}$ as prescribed source terms in \eqref{lineareqgood} and extend them by zero for $t>T$. By uniqueness, the resulting linear solution agrees with the original solution on $[0,T]$.

Translating from good unknowns back to original coordinates, we consolidate our results in the following integral representation.

\begin{proposition}\label{p:integral_rep}
For $\widetilde U$ uniformly bounded in $H^2$, the solution of \eqref{lineareq} can be written as
\ba\label{originalsol}
\widetilde U(x,t)=&\int_0^tK^{\widetilde U}(x,t-s)\calN_{\rm bd}(s)ds+\int_{-\infty}^\infty G^{\widetilde U}(x,t;y)\widetilde U_0(y) dy\\
&\,+\int_0^t\int_{-\infty}^\infty G^{\widetilde U}(x,t-s;y)\calN_{\rm int}(y,s)dyds,\\
\eta(t)=&\int_0^t K^\eta(t-s)\calN_{\rm bd}(s)ds+\int_{-\infty}^\infty G^\eta(t;y)\widetilde U_0(y) dy\\
&\,+\int_0^t\int_{-\infty}^\infty G^\eta(t-s;y)\calN_{\rm int}(y,s)dyds,
\ea 
where $K^{\widetilde U}$, $G^{\widetilde U}$, $K^\eta$, and $G^\eta$ defined in \eqref{Greenkernel} are distributions of order at most two, i.e., expressible as the sum of at most second-order derivatives of locally integrable functions\footnote{In fact, as we show in Sections~\ref{sec:low_mid}--\ref{s:linstab}, they are of order at most one.}.
\end{proposition}

\section{Low- and mid-frequency analysis}\label{sec:low_mid}
We study the behavior of the eigenvalues and eigenvectors of the limiting matrix $\mathcal{A}_\pm(\lambda)$ \eqref{limiting_matrices} for $\lambda\in B(0,\delta)$ with $\delta>0$ sufficiently small, a regime where the following \cite[Lemma~5.1]{MZ1} applies.
\begin{lemma}\label{low_expansion}
Assume~\ref{hyp:hyperbolic-subshock}--\ref{hyp:fast-modes}. Denote the eigenvalues of the matrix in \eqref{e:fast-mode-matrix} by $\mu_{j,0}^\pm$, $j=1,\ldots,r$, with associated right eigenvectors $s_j^\pm$ and left eigenvectors $\tilde{s}_j^\pm$, normalized so that $\tilde{s}_j^\pm s_j^\pm=1$. Then, for $\lambda\in B(0,\delta)$ with $\delta>0$ sufficiently small, the limiting matrix $\mathcal{A}_\pm(\lambda)$ \eqref{limiting_matrices} admits eigenvalues $\mu_{j}^\pm(\lambda)$, associated eigenvectors $V_j^\pm(\lambda)$, and associated eigenprojections $P_j^\pm(\lambda)$ that are analytic at $\lambda=0$, consisting of $r$ ``fast'' modes
\ba\label{fast_modes}
\mu_{j}^\pm(\lambda)&=\mu_{j,0}^\pm+\mathcal{O}(\lambda),\quad V_j^\pm(\lambda)=A_\pm^{-1}S_{j}^\pm+\mathcal{O}(\lambda),\quad S_{j}^\pm=\bp 0_{n\times 1}\\s_{j}^\pm\ep,\\
P_j^\pm(\lambda)&=\f{1}{\mu_{j,0}^\pm}A_\pm^{-1}S_j^\pm\tilde{s}_j^\pm\bp E_{21,\pm}&E_{22,\pm}\ep+\mathcal{O}(\lambda),
\ea 
where for $j=1,\ldots,r$, $\mu_{j,0}^\pm$, $s_{j}^\pm$, and $\tilde{s}_{j}^\pm$ are defined as above, and $n$ ``slow'' modes
\ba\label{slow_modes}
\mu_{r+j}^\pm(\lambda)&=\tilde{\mu}_{r+j}^\pm(\lambda)+\mathcal{O}(\lambda^3),\quad\tilde{\mu}_{r+j}^\pm(\lambda):=-\f{1}{a_j^{*\pm}}\lambda+\f{\beta_j^{*\pm}}{(a_j^{*\pm})^3}\lambda^2,\\ V_{r+j}^\pm(\lambda)&=\bp r_j^{*\pm}\\ -E_{22,\pm} ^{-1}E_{21,\pm}r_j^{*\pm}\ep+\mathcal{O}(\lambda),\\
P_{r+j}^\pm(\lambda)&=\f{1}{a_j^{*\pm}}\bp r_j^{*\pm}\\ -E_{22,\pm} ^{-1}E_{21,\pm}r_j^{*\pm}\ep l_j^{*\pm} \bp I_n& 0_{n \times r}\ep A_\pm+\mathcal{O}(\lambda),
\ea 
where for $j=1,\ldots,n$, $a_j^{*\pm}$, $\beta_j^{*\pm}$, $r_{j}^{*\pm}$, and  $l_j^{*\pm}$ are as in Lemma~\ref{low_dispersion}. 
\end{lemma}
\begin{proof}
The proof is as in \cite[Lemma~5.1]{MZ1}. We remark that the fast modes and slow modes are respectively constructed from the distinct nonzero eigenvalues $\mu_{j,0}^\pm$ and zero eigenvalue (with multiplicity $n$) of the matrices $E_\pm A_\pm^{-1}$ that are similar to $\mathcal{A}_\pm(0)$. The latter can be easily obtained by analytic inversion of the dispersion curves $\lambda_j^\pm(\xi)$, for $j=1,\ldots,n$ in Lemma~\ref{low_dispersion}.
\end{proof}

For small real $\lambda>0$, we order the eigenvalues $\gamma_j^\pm(\lambda)$ of $\mathcal A_\pm(\lambda)$ by decreasing real part, consistently with Corollary~\ref{consistent-splitting}. To match them with the analytic branches $\mu_j^\pm(\lambda)$ of Lemma~\ref{low_expansion}, we use the limits $\mu_{j,0}^\pm$ of the fast branches and the slopes $-1/a_j^{*\pm}$ of the slow branches at $\lambda=0$. The resulting correspondence extends analytically to a neighborhood of the origin. By~\ref{hyp:fast-modes}, we may arrange $\mu_{j,0}^\pm$ in descending order
\ba\label{mujorder}&\mu_{1,0}^+>\cdots>\mu_{r-j_+,0}^+>0>\mu_{r-j_++1,0}^+>\cdots>\mu_{r,0}^+,\\
&\mu_{1,0}^->\cdots>\mu_{j_-,0}^->0>\mu_{j_-+1,0}^->\cdots>\mu_{r,0}^-.
\ea
Also, arrange $a_j^{*\pm}$ in ascending order
\be\label{astarorder}
\begin{aligned}
&a_1^{*+}<\cdots<a_{n-k_+}^{*+}<0<a_{n-k_++1}^{*+}<\cdots<a_{n}^{*+},\\
&a_1^{*-}<\cdots<a_{k_-}^{*-}<0<a_{k_-+1}^{*-}<\cdots<a_{n}^{*-},
\end{aligned}
\ee
so that 
\[
\begin{aligned}
&-\f{1}{a_{n-k_++1}^{*+}}<\cdots<-\f{1}{a_{n}^{*+}}<0<-\f{1}{a_1^{*+}}<\cdots<-\f{1}{a_{n-k_+}^{*+}},\\
&-\f{1}{a_{k_-+1}^{*-}}<\cdots<-\f{1}{a_{n}^{*-}}<0<-\f{1}{a_1^{*-}}<\cdots<-\f{1}{a_{k_-}^{*-}}.
\end{aligned}
\]
By Corollary~\ref{consistent-splitting}, there must hold $k_++j_+=N-p$ and $k_-+j_-=p-1$. Combining with $0\leq k_\pm\leq n$, $0\leq j_\pm\leq r$, we derive that
\ba\label{compatibility_waves}
&\max\{0,r-p\} \leq j_+\leq \min\{N-p,r\}, &&\max\{0,p-1-n\}\leq j_-\leq \min\{p-1,r\},\\
&k_+=N-p-j_+,&&k_-=p-1-j_-.
\ea
The correspondences are 
\ba\label{correspondence}
&\gamma_{j}^+(\lambda)=\mu_j^+(\lambda),\quad z_{j,+}(\lambda)=V_j^+(\lambda),&&\text{for $1\leq j\leq r-j_+$,}\\
&\gamma_{j}^+(\lambda)=\mu_{p+r+1-j}^+(\lambda),\quad z_{j,+}(\lambda)=V_{p+r+1-j}^+(\lambda),&&\text{for $r-j_++1\leq j\leq p$,}\\
&\gamma_{j}^+(\lambda)=\mu_{p+N+1-j}^+(\lambda),\quad z_{j,+}(\lambda)=V_{p+N+1-j}^+(\lambda),&&\text{for $p+1\leq j\leq N-j_+$,}\\
&\gamma_{j}^+(\lambda)=\mu_{j-n}^+(\lambda),\quad z_{j,+}(\lambda)=V_{j-n}^+(\lambda),&&\text{for $ N-j_++1\leq j\leq N$,}\\
&\gamma_{j}^-(\lambda)=\mu_j^-(\lambda),\quad z_{j,-}(\lambda)=V_j^-(\lambda),&&\text{for $1\leq j\leq j_-$,}\\
&\gamma_{j}^-(\lambda)=\mu_{p+r-j}^-(\lambda),\quad z_{j,-}(\lambda)=V_{p+r-j}^-(\lambda),&&\text{for $j_-+1\leq j\leq p-1$,}\\
&\gamma_{j}^-(\lambda)=\mu_{p+N-j}^-(\lambda),\quad z_{j,-}(\lambda)=V_{p+N-j}^-(\lambda),&&\text{for $p\leq j\leq n+j_-$,}\\
&\gamma_{j}^-(\lambda)=\mu_{j-n}^-(\lambda),\quad z_{j,-}(\lambda)=V_{j-n}^-(\lambda),&&\text{for $ n+j_-+1\leq j\leq N$.}\\
\ea 

\subsection{Classification of the relaxation shock}\label{s:class} 
We follow Mascia--Zumbrun \cite{MZ1} in assigning to a relaxation subshock profile the hyperbolic type of its associated shock $(u_-,u_+)$ of the reduced equilibrium system \eqref{equilibrium_system}. Let $i_+=n-k_+$ denote the dimension of the stable subspace of $f^*_{u}(u_+)$, $i_-=n-k_-$ denote the dimension of the unstable subspace of $f^*_{u}(u_-)$ and $i:=i_++i_-=2n-k_--k_+=n-r+1+j_++j_-$. Indices $i_\pm$ count the number of incoming characteristics from the right/left of the shock, while $i$ counts the total number of incoming characteristics toward the shock. The associated equilibrium shock $(u_-,u_+)$ is classified as
\[
\left\{\begin{aligned}&\text{Lax type} &&\text{if $i=n+1$,}\\&\text{Undercompressive} &&\text{if $i\leq n$,}\\&\text{Overcompressive} &&\text{if $i\geq n+2$,} \end{aligned}\right.
\]
Correspondingly, the relaxation profile is said to be of reduced Lax, reduced undercompressive, or reduced overcompressive type. The associated equilibrium shock is called extreme if all characteristics are incoming on one side, that is, if $i_+=n$ or $i_-=n$.

Recall from \eqref{mujorder} that $j_+$ is the dimension of the stable manifold of the reduced profile ODEs at $x=+\infty$ and $j_-$ is the dimension of the unstable manifold of the reduced profile ODEs at $x=-\infty$. Let $j:=j_++j_-$, where $j_\pm$ are as in \eqref{mujorder}. Summing the two relations in \eqref{compatibility_waves} and using $i=2n-k_--k_+$ and $N=n+r$, we obtain
\be\label{typerel}
r-j=n+1-i.
\ee
Thus, the type of the reduced profile ODE connection is determined by the type of the associated equilibrium shock.
\subsection{Analyticity of resolvent kernels}\label{s:analyticity}
Next, we generalize \cite[Lemma~5.3]{YZ} showing that the interior-source and boundary-source resolvent kernels for the original coordinates \eqref{originalsol} are analytic at $\lambda=0$.
\begin{lemma}\label{GKanalytic} If $\lambda=0$ is a simple zero of $\Delta$ (in particular, if ELC holds), then the interior-source resolvent kernel $G_\lambda^{\widetilde U}(x;y)$ \eqref{def:G} and boundary-source resolvent kernel $K_\lambda^{\widetilde U}(x)$ \eqref{def:K} are analytic at $\lambda=0$.
 \end{lemma}
\begin{proof}
By \eqref{def:G1lambda} and Lemmas~\ref{conjugation_lemma} and~\ref{low_expansion}, $G_\lambda^{\widetilde U,1}(x;y)$ is analytic at $\lambda=0$. Moreover, \eqref{def:G2}, \eqref{def:G2tildelambda}, \eqref{G1lambda}, and \eqref{def:K} give
\be\label{GU2KU}
G_\lambda^{\widetilde U,2}(x;y)=K_\lambda^{\widetilde U}(x)\mathcal J_\lambda(y),
\ee
where $\mathcal J_\lambda(y)$ is analytic at $\lambda=0$ by \eqref{def:tildeG1lambda}. It therefore remains to prove analyticity of $K_\lambda^{\widetilde U}(x)$; the asserted analyticity of $G_\lambda^{\widetilde U}$ then follows from \eqref{def:G}.

By Definition~\ref{bsourceGkernel} and \eqref{solvability_equ}-\eqref{transition_projections}, write
\be\label{Kdetail}
K_\lambda^{\widetilde U}(x)=\left\{\begin{aligned}
B_-(x,\lambda)M^{-1}(\lambda),&x<0,\\
B_+(x,\lambda)M^{-1}(\lambda),&x>0,
\end{aligned}\right.
\ee
with
\begin{align*}
B_-(x,\lambda):={}&T_-(x,\lambda)e^{\mathcal{A}_-(\lambda)x}\bp z_{1,-}(\lambda)\,\cdots\,z_{p-1,-}(\lambda)\ep\bp 0_{(p-1)\times 1}\;\;-I_{p-1}\;\;0_{(p-1)\times(N-p)}\ep\\
&+\bar U_x\bp 1&0_{1\times (N-1)}\ep,\\
B_+(x,\lambda):={}&T_+(x,\lambda)e^{\mathcal{A}_{+}(\lambda)x}\bp z_{p+1,+}(\lambda)\,\cdots\,z_{N,+}(\lambda)\ep\bp 0_{(N-p)\times p}\;\;I_{N-p}\ep+\bar U_x\bp 1&0_{1\times (N-1)}\ep.
\end{align*}
Lemmas~\ref{conjugation_lemma} and~\ref{low_expansion}, together with \eqref{correspondence}, show that $B_\pm$ and $M$ are analytic at $\lambda=0$. Since $\Delta=\det M$ has a simple zero there, $M^{-1}={\rm adj}(M)/\Delta$ has at most a simple pole.

Since $\bar U_x$ solves \eqref{lineareqgoodLP_at_lambda_0}(i) and decays exponentially, \eqref{correspondence} yields, for suitable coefficients $\beta_{j,\pm}$,
\be\label{profile_modes}
\bar U_x=\left\{\begin{aligned}&T_-(x,0)e^{\mathcal{A}_-(0)x}\bp z_{1,-}(0)\,\cdots\,z_{j_-,-}(0)\ep\bp \beta_{1,-}\;\cdots\;\beta_{j_-,-}\ep^T,&x<0,\\
&T_+(x,0)e^{\mathcal{A}_{+}(0)x}\bp z_{N-j_++1,+}(0)\,\cdots\,z_{N,+}(0)\ep \bp\beta_{N-j_++1,+}\;\cdots\;\beta_{N,+}\ep^T&x>0.\end{aligned}\right.
\ee 
Taking the jump of \eqref{profileODEs} at $x=0$ gives
\[
\left[Q(\bar U) \right]_0=\left[A\bar U_x \right]_0,
\]
which, together with \eqref{concise_notations} and \eqref{profile_modes}, yields $M(0)u=0$, where
\[
u:=\bp 1&\beta_{1,-}&\cdots& \beta_{j_-,-}& 0_{1\times (N-1-j_--j_+)}& -\beta_{N-j_++1,+}&\cdots& -\beta_{N,+}\ep ^T.\]
The simple-zero hypothesis implies ${\rm rank}M(0)=N-1$, and hence ${\rm adj}(M(0))=cuv$ for some nonzero scalar $c$ and some row vector $v$ spanning the left kernel of $M(0)$. By \eqref{Kdetail} and \eqref{profile_modes}, $B_\pm(x,0)u=0$. Hence $B_\pm(x,0){\rm adj}(M(0))=0$. By analyticity,
\[
B_\pm(x,\lambda){\rm adj}(M(\lambda))=\mathcal O(\lambda).
\]
Since $\Delta(\lambda)=\lambda\Delta'(0)+\mathcal O(\lambda^2)$, the singularity of $K_\lambda^{\widetilde U}(x)=B_\pm(x,\lambda){\rm adj}(M(\lambda))/\Delta(\lambda)$ at the origin is removable. 
\end{proof}

\subsection{Bounded-frequency Green's kernel bounds}\label{s:ptwisegreen}
Assume ELC (see Definition~\ref{def:evans_lopatinsky_stability}), and let $b_{ \rm mid} > 0$. We derive pointwise bounds on the contribution to the Green's kernel obtained by inverse Laplace integration over appropriate contours in $B(0,b_{\rm mid})$, beginning with the interior resolvent kernel $G^{\widetilde U}_\lambda(x;y)$. By Corollary~\ref{consistent-splitting}, the alternate forms \eqref{def:G1lambda_alter}, \eqref{tildeG2lambda_alter}, \eqref{tildeGetalambda_alter}, and Lemma~\ref{GKanalytic}, there exists $0<\delta<b_{\rm mid}$ such that $G^{\widetilde U}_\lambda(x;y)$ is holomorphic on the open set
\[
\lbrace \lambda \in \CC:\, \Re \lambda > -2 \delta \rbrace \cap B(0,b_{\rm mid}).
\]
In particular, $G^{\widetilde U}_\lambda(x;y)$ is holomorphic on a neighborhood of the closed ball $\overline{B(0,\delta)}$. We therefore treat only the low-frequency region $|\lambda|\leq\delta$ explicitly.

By \eqref{def:G} and the preceding analyticity argument, on $\overline{B(0,\delta)}$ the interior $\widetilde U$-resolvent kernel $G^{\widetilde U}_{\lambda}(x;y) = G^{\widetilde U,1}_\lambda(x;y) + G^{\widetilde U,2}_\lambda(x;y)$ consists of the holomorphic direct-propagation part $G_\lambda^{\widetilde U,1}(x;y) = G_\lambda^{W,1}(x;y)$ and the holomorphic interface-mediated part $G_\lambda^{\widetilde U,2}(x;y)$.

By Corollary~\ref{consistent-splitting}, $\theta_d>0$. Moreover, the low-frequency expansions in Lemma~\ref{low_dispersion} and \eqref{e:lambda-plane-dissipativity} imply
\[
\theta_d\leq \min_{\substack{\pm\\1\leq j\leq n}}\f{\beta_j^{*\pm}}{(a_j^{*\pm})^2}.
\]
Fix $0<\theta\leq \theta_d/4$ and set
\be\label{dissipative_curve}
\lambda_{{\rm diss},\theta}(\tau):=-\theta\f{\tau^2}{1+\tau^2}+i\tau.
\ee
This fixed dissipative curve is entirely contained in the union of the domain of consistent splitting and the origin, $\Lambda \cup \lbrace 0 \rbrace$. The contour estimates of Appendix~\ref{appendix:steepest_descent} apply uniformly to the finitely many modes considered below.

Let $\tau_\delta>0$ satisfy $|\lambda_{{\rm diss},\theta}(\tau_\delta)|=\delta$ and set $\widetilde\delta:=\theta\tau_\delta^2/(1+\tau_\delta^2)$. After decreasing $\delta$ if necessary, the mid-frequency contour $\Gamma_{\rm mid}:=\{\lambda:\Re\lambda=-\widetilde\delta,\ \delta\leq|\lambda|\leq b_{\rm mid}\}$ lies in a compact subset of the domain of consistent splitting and joins the low-frequency contours at $\lambda_{{\rm diss},\theta}(\pm\tau_\delta)$. By Definition~\ref{def:interior_resolvent_kernels}, Lemma~\ref{conjugation_lemma}, and ELC, $G^{\widetilde U}_\lambda(x;y)$ is uniformly bounded in $x$, $y$, and $\lambda\in\Gamma_{\rm mid}$. Its inverse Laplace contribution is $\mathcal O(e^{-\widetilde\delta t})$. On $\Gamma_{\rm mid}$, the uniform exponential dichotomy gives spatial decay $Ce^{-c|x-y|}$ for direct propagation and $Ce^{-c(|x|+|y|)}$ for propagation through the subshock. Integration over the contour therefore bounds the middle-frequency contribution by $Ce^{-\widetilde\delta t-c|x-y|}$.

In the spirit of \cite{HoZ,MZ1}, for each mode in $G^{\widetilde U}_\lambda(x;y)$ we seek an appropriate contour $\Gamma \subset \overline{B(0,\delta)}$ that reaches the boundary of $B(0,\delta)$ along the fixed dissipative curve $\lambda_{{\rm diss},\theta}$. Integrating the mode along this contour yields a possible Gaussian contribution, up to a uniformly time-exponentially small residual. In the proof of Theorem~\ref{pointwiseintvGreen}, we outline the contour construction that, after suitable reparametrizations, applies to both parts of $G^{\widetilde U}$, with full details provided in Appendix~\ref{appendix:steepest_descent}.

\begin{theorem}\label{pointwiseintvGreen}
Assume ELC. Inverse Laplace integration of $G_\lambda^{\widetilde U,1}(x;y)$, $G_\lambda^{\widetilde U,2}(x;y)$, and $K_\lambda^{\widetilde U}(x)$ over suitable contours in $B(0,b_{\rm mid})$ defines bounded-frequency contributions $G_{{\rm bf}}^{\widetilde U,1}(x,t;y)$, $G_{{\rm bf}}^{\widetilde U,2}(x,t;y)$, and $K_{{\rm bf}}^{\widetilde U}(x,t)$ to the temporal kernels in \eqref{Greenkernel}. Set the outgoing and incoming index sets as
\[
\begin{aligned}
\mathcal O_-&:=\{j:1\leq j\leq k_-\},&\mathcal I_-&:=\{j:k_-+1\leq j\leq n\},\\
\mathcal O_+&:=\{j:n-k_++1\leq j\leq n\},&\mathcal I_+&:=\{j:1\leq j\leq n-k_+\}.
\end{aligned}
\]
For some sufficiently large $M>0$ and $\sigma,\tau\in\{-,+\}$, define the Gaussians
\[
\mathcal G_j^\sigma(z,t):=\f{1}{\sqrt t}e^{-\f{(z-a_j^{*\sigma}t)^2}{Mt}},\quad\mathcal G_{kj}^{\sigma\tau}(x,t;y):=\f{1}{\sqrt t}e^{-\f{(x/a_k^{*\sigma}-y/a_j^{*\tau}-t)^2}{Mt}}.
\]
The direct-propagation kernel satisfies
\ba\label{G1estimate}
G_{{\rm bf}}^{\widetilde U,1}(x,t;y)=&\,\sum_{j\in\mathcal O_-}\chi_{t>1,x<y<0}\,\mathcal O\big(\mathcal G_j^-(x-y,t)\big)+\sum_{j\in\mathcal I_-}\chi_{t>1,y<x<0}\,\mathcal O\big(\mathcal G_j^-(x-y,t)\big)\\
&\,+\sum_{j\in\mathcal O_+}\chi_{t>1,0<y<x}\,\mathcal O\big(\mathcal G_j^+(x-y,t)\big)+\sum_{j\in\mathcal I_+}\chi_{t>1,0<x<y}\,\mathcal O\big(\mathcal G_j^+(x-y,t)\big)\\
&\,+\mathcal O(e^{-\f{|x-y|+t}{M}}),
\ea
Here and below, the pointwise $y$-derivative bounds for the bounded-frequency interior kernel refer to the ordinary derivative away from $y=x$ and $y=0$; they do not include the diagonal distribution arising from its jump at $y=x$. Moreover, the derivative and dissipative-input kernels satisfy the common estimate
\ba\label{G1_yestimate}
&\left|\partial_y^{\rm reg}G_{{\rm bf}}^{\widetilde U,1}(x,t;y)\right|,\left|G_{{\rm bf}}^{\widetilde U,1}(x,t;y)\bp 0_{n\times r}\\ I_{r}\ep\right|\\
=&\,\sum_{j\in\mathcal O_-}\chi_{t>1,x<y<0}\,\mathcal G_j^-(x-y,t)\big(\mathcal O(\f{1}{\sqrt t})+\mathcal O(e^{-|y|/M})\big)\\
&\,+\sum_{j\in\mathcal I_-}\chi_{t>1,y<x<0}\,\mathcal O\big(t^{-\f12}\mathcal G_j^-(x-y,t)\big)\\
&\,+\sum_{j\in\mathcal O_+}\chi_{t>1,0<y<x}\,\mathcal G_j^+(x-y,t)\big(\mathcal O(\f{1}{\sqrt t})+\mathcal O(e^{-|y|/M})\big)\\
&\,+\sum_{j\in\mathcal I_+}\chi_{t>1,0<x<y}\,\mathcal O\big(t^{-\f12}\mathcal G_j^+(x-y,t)\big)+\mathcal O(e^{-\f{|x-y|+t}{M}}).
\ea
For the interface-mediated bounds, also set $\RR_-:=(-\infty,0)$ and $\RR_+:=(0,\infty)$. Then the interface-mediated kernel satisfies
\ba\label{G2_estimate}
G_{{\rm bf}}^{\widetilde U,2}(x,t;y)=&\,\chi_{t>1}\sum_{\sigma,\tau\in\{-,+\}}\chi_{x\in\RR_\sigma,y\in\RR_\tau}\sum_{k\in\mathcal O_\sigma}\sum_{j\in\mathcal I_\tau}\mathcal O\big(\mathcal G_{kj}^{\sigma\tau}(x,t;y)\big)\\
&+\chi_{t>1}\sum_{\tau\in\{-,+\}}\chi_{y\in\RR_\tau}\sum_{j\in\mathcal I_\tau}\mathcal O\big(e^{-|x|/M}\mathcal G_j^\tau(-y,t)\big)\\
&+\chi_{t>1}\sum_{\sigma\in\{-,+\}}\chi_{x\in\RR_\sigma}\sum_{k\in\mathcal O_\sigma}\mathcal O\big(e^{-|y|/M}\mathcal G_k^\sigma(x,t)\big)+\mathcal O\left(e^{-\f{|x-y|+t}{M}}\right),
\ea
where the first three terms are respectively the slow--slow, fast--slow, and slow--fast contributions. Moreover, the derivative and dissipative-input kernels satisfy the common estimate
\ba\label{G2_yestimate}
&\left|\partial_y^{\rm reg}G_{{\rm bf}}^{\widetilde U,2}(x,t;y)\right|,\left|G_{{\rm bf}}^{\widetilde U,2}(x,t;y)\bp 0_{n\times r}\\ I_{r}\ep\right|\\
=&\,\chi_{t>1}\sum_{\sigma,\tau\in\{-,+\}}\chi_{x\in\RR_\sigma,y\in\RR_\tau}\sum_{k\in\mathcal O_\sigma}\sum_{j\in\mathcal I_\tau}\mathcal O\left(\mathcal G_{kj}^{\sigma\tau}(x,t;y)\left(\f{1}{\sqrt t}+e^{-|y|/M}\right)\right)\\
&+\chi_{t>1}\sum_{\tau\in\{-,+\}}\chi_{y\in\RR_\tau}\sum_{j\in\mathcal I_\tau}\mathcal O\left(e^{-|x|/M}\mathcal G_j^\tau(-y,t)\left(\f{1}{\sqrt t}+e^{-|y|/M}\right)\right)\\
&+\chi_{t>1}\sum_{\sigma\in\{-,+\}}\chi_{x\in\RR_\sigma}\sum_{k\in\mathcal O_\sigma}\mathcal O\big(e^{-|y|/M}\mathcal G_k^\sigma(x,t)\big)+\mathcal O\left(e^{-\f{|x-y|+t}{M}}\right).
\ea
Finally, the boundary-source kernel satisfies
\ba\label{Kestimate}
K_{{\rm bf}}^{\widetilde U}(x,t)=&\,\chi_{t>1}\sum_{\sigma\in\{-,+\}}\chi_{x\in\RR_\sigma}\sum_{j\in\mathcal O_\sigma}\mathcal O\big(\mathcal G_j^\sigma(x,t)\big)+\mathcal O(e^{-\f{|x|+t}{M}}).
\ea
\end{theorem}

\begin{proof}

\smallskip

\noindent\textbf{The direct-propagation modes:} For $\lambda \in \overline{B(0,\delta)}$, consider the direct-propagation resolvent kernel $G_\lambda^{\widetilde U,1}(x;y)$. Take $y<x<0$ for concreteness. Then
\[
G_\lambda^{\widetilde U,1}(x;y) = T_-(x,\lambda)e^{\mathcal{A}_-(\lambda)(x-y)}P_{-,s}(\lambda)T_-^{-1}(y,\lambda)A^{-1}(y).
\]
The projection $P_{-,s}(\lambda)$ splits into fast and slow parts as
\[
P_{-,s}(\lambda)=\sum_{j=j_-+1}^rP_j^-(\lambda)+\sum_{j=r+k_-+1}^{N}P_j^-(\lambda)=:P_{-,s,f}(\lambda)+P_{-,s,s}(\lambda).
\]

The fast part satisfies
\[
\big|T_-(x,\lambda)e^{\mathcal{A}_-(\lambda)(x-y)}P_{-,s,f}(\lambda)T_-^{-1}(y,\lambda)A^{-1}(y)\big|=\mathcal{O}(e^{-\nu|x-y|})
\]
uniformly for $y<x<0$ and $\lambda\in \overline{B(0,\delta)}$, for some $\nu>0$. Integrating its product with $e^{\lambda t}$ over the low-frequency vertical segment $\{\lambda:\Re\lambda=-\widetilde\delta,\ |\lambda|\leq\delta\}$ therefore yields a term $\mathcal{O}(e^{-\min\{\widetilde\delta,\nu\}(t+|x-y|)})$; the mid-frequency part was bounded above.

For the slow part, we have
\be\label{slowG1}
T_-(x,\lambda)e^{\mathcal{A}_-(\lambda)(x-y)}P_{-,s,s}(\lambda)T_-^{-1}(y,\lambda)A^{-1}(y)=\sum_{j=k_-+1}^{n}e^{\mu_{r+j}^-(\lambda)(x-y)}M_{j,-}(\lambda;x,y),
\ee
where
\[
M_{j,-}(\lambda;x,y):=T_-(x,\lambda)P_{r+j}^-(\lambda)T_-^{-1}(y,\lambda)A^{-1}(y)
\]
is holomorphic on a neighborhood of $\overline{B(0,\delta)}$. For the corresponding Green's kernel, we study modewise integrals over contours $\Gamma_{j,q}$, where $q$ is defined in \eqref{defpq} below:
\[
\sum_{j=k_-+1}^{n}\f{1}{2\pi i}\int_{\Gamma_{j,q}}e^{\lambda t+\mu_{r+j}^-(\lambda)(x-y)}M_{j,-}(\lambda;x,y)\,d\lambda.
\]
We describe how to choose $\Gamma_{j,q}\subset\overline{B(0,\delta)}$ for each slow eigenvalue $\mu_{r+j}^-$, invoking Appendix~\ref{appendix:steepest_descent}. Denote $z=x-y>0$ and \[F(\lambda;t,z):=\lambda t+\mu_{j+r}^-(\lambda)z=\lambda t+\tilde{\mu}_{j+r}^-(\lambda)z+\underline{\mu}_{j+r}^-(\lambda)z,\]
where $k_-+1\leq j\leq n$,
\[
\tilde{\mu}_{j+r}^-(\lambda)=-\f{1}{a_j^{*-}}\lambda+\f{\beta_j^{*-}}{(a_j^{*-})^3}\lambda^2,\quad a_j^{*-},\beta_j^{*-}>0,\quad \underline{\mu}_{j+r}^-(\lambda):=\mu_{j+r}^-(\lambda)-\tilde{\mu}_{j+r}^-(\lambda)=\mathcal{O}(\lambda^3)
\]
is analytic for $\lambda\in \overline{B(0,\delta)}$.  Set
\be\label{defpq}
q=q\left(\f{z}{t}\right):=-\Big(1-\f{1}{a_j^{*-}}\f{z}{t}\Big)\Big(2\f{\beta^{*-}_j}{(a^{*-}_j)^3}\f{z}{t}\Big)^{-1},\quad p=p\left(\f{z}{t}\right):=\f{\beta^{*-}_j}{(a^{*-}_j)^3}\f{z}{t}> 0.
\ee
Note that in the present case of single modes $p$ can be expressed as a function of $q$,
\be\label{pofq}
p\left(q\right) = \left(\f{(a_j^{*-})^2}{\beta_j^{*-}}-2q\right)^{-1}.
\ee 
A short computation shows that
\be\label{def:F1}
F(\lambda;t,z) = F(\lambda;t,p,q):=tp\left(-2q\lambda+\lambda^2+\f{(a^{*-}_j)^3}{\beta^{*-}_j}\underline{\mu}_{j+r}^-(\lambda)\right)=:tp\,F_1(\lambda;q).
\ee
Slightly abusing notation, we use $F=F(\lambda;t,p,q) = F(\lambda;t,z)$ when $p$ and $q$ are defined through \eqref{defpq} for given $t,z>0$.

\noindent\emph{The critical case $|q|\leq  \varepsilon_0$:}

Consider the real-analytic function $F_{1r}(\cdot,\cdot,\cdot):(\lambda_r,\lambda_i,q) \mapsto \Re F_1(\lambda_r+i\lambda_i;q)$ in a neighborhood of $(0,0,0)$. We compute 
\[
(\partial_{\lambda_r}F_{1r},\partial_{\lambda_i}F_{1r})(0,0,0)=(0,0)\quad \text{and}\quad H=\bp \partial_{\lambda_r}^2F_{1r}& \partial_{\lambda_r} \partial_{\lambda_i}F_{1r}\\ \partial_{\lambda_r} \partial_{\lambda_i}F_{1r}&\partial_{\lambda_i}^2F_{1r}\ep(0,0,0)=\bp 2&0\\0&-2\ep.
\]
The parameter-dependent Morse lemma (see Hörmander \cite[p.~502, Lemma~C.6.1]{Hormander}), in the quantitative form stated in Lemma~\ref{Morse:lemma_gen}, applies uniformly to the finitely many slow modes. Indeed, $F$ and $F_1$ in \eqref{def:F1} have the general forms
\[
(\lambda,t,p,q) \mapsto tp(-2q\lambda + \lambda^2 + \tilde{F}(\lambda)) \quad\text{ and }\quad (\lambda,q) \mapsto -2q\lambda + \lambda^2 + \tilde{F}(\lambda)
\]
where $\tilde{F}$ is holomorphic on a neighborhood of $\overline{B(0,\delta)}$, real-valued on the real axis, and satisfies $|\tilde{F}(\lambda)| \leq \underline{F}|\lambda|^3$. The reality property follows from that of $\mu_{j+r}^\pm(\lambda)$. Choose $\underline{F}$ uniformly for the finitely many single modes. We justify the uniform choice for the mixed phases below.

By Lemma~\ref{Morse:lemma_gen}(i), there exist $\varepsilon_0>0$ and a real-analytic function $\lambda_*:[-\varepsilon_0,\varepsilon_0]\to\RR$ such that $(\lambda_*(q),0)$ is a nondegenerate saddle point of $F_{1r}(\cdot,\cdot,q)$ and $\lambda_*(q)=q+\mathcal O(q^2)$. By Lemma~\ref{Morse:lemma_gen}(ii), there are $\delta_1>0$ and a jointly real-analytic function $x_{\rm sd}(\tau,q)$, with $x_{\rm sd}(0,q)=0$ and $x_{\rm sd}(-\tau,q)=x_{\rm sd}(\tau,q)$, such that the image $\Gamma_{{\rm sd},q} = \lambda_{{\rm sd},q}([-\delta_1,\delta_1])$ of
\[
\lambda_{{\rm sd},q}:\,[-\delta_1,\delta_1] \rightarrow \CC, \quad \tau \mapsto \lambda_*(q) + x_{\rm sd}(\tau,q) + i \tau
\]
contains the saddle point $\lambda_*(q)$ and is a contour of steepest-descent for $\Re F_1(\cdot;q)$ with $\Im F_1(\lambda;q)=0$ for $\lambda\in\Gamma_{{\rm sd},q}$. Lemma~\ref{conjugation_lemma} and \eqref{slow_modes} imply that the first two $\lambda$-derivatives of $M_{j,-}$ are uniformly bounded on $\overline{B(0,\delta)}$ by a constant $\underline M_{j,-}>0$. Lemma~\ref{Morse:lemma_gen}(iii) yields
\[
\left|\int_{\Gamma_{{\rm sd},q}}e^{F(\lambda;t,p,q)}M_{j,-}(\lambda;x,y)\,d\lambda\right|\leq C\underline M_{j,-}e^{-\frac{1}{2}tpq^2}\left((tp)^{-\frac{1}{2}}+(tp)^{-\frac{3}{2}}\right)
\]
for some constant $C>0$. Using \eqref{defpq} and the identity for $p(q)$, we find for $q \in [-\varepsilon_0,\varepsilon_0]$, with $\varepsilon_0 < (a_j^{*-})^2/(4\beta_j^{*-})$, that
\[
-tpq^2 \leq - \f{(a_j^{*-})^2}{8\beta_j^{*-}}\f{\left((z/a_j^{*-})-t\right)^2}{t} \quad\text{ and }\quad \f{1}{tp} \leq \f{\f{(a_j^{*-})^2}{\beta_j^{*-}} + 2 \varepsilon_0}{t},
\]
and hence, for $t>1$ and $y<x<0$,
\[
\bigg|\,\int\limits_{\Gamma_{{\rm sd},q}} e^{F(\lambda;t,p,q)} M_{j,-}(\lambda;x,y)\,d\lambda\bigg| \leq C \f{1}{\sqrt{t}}e^{-\f{(x-y-a^{*-}_jt)^2}{Mt}}.
\]
Here and below, $C,M>0$ are sufficiently large constants.

By Lemma~\ref{Morse:lemma_gen} item (ii), at the end points of the steepest-descent contour, $\lambda_{{\rm sd},q}(\pm \delta_1)$, level contours $\Gamma^\pm_{{\rm level},q}$ of $F_{1r}$ are attached with uniformly bounded length $|\Gamma^\pm_{{\rm level},q}| \leq l_{\rm level}$ and $\Re F_1(\lambda;q) \leq -\delta_1^2/2$ for $\lambda \in \Gamma^\pm_{{\rm level},q}$. For $\sigma\in\{+,-\}$, the contour $\Gamma^\sigma_{{\rm level},q}$ intersects the dissipative curve $\lambda_{{\rm diss},\theta}$ transversally at $\lambda_{{\rm diss},\theta}(\sigma\tau_{\rm diss}(q))$. Lemma~\ref{Morse:lemma_gen}(iii) gives
\[
\bigg|\,\int\limits_{\Gamma_{{\rm level},q}^\pm} e^{F(\lambda;t,p,q)} M_{j,-}(\lambda;x,y) d\lambda\bigg| \leq e^{-\f12 tp \delta^2_1} l_{{\rm level}}\underline{M}_{j,-},
\]
where the right-hand side is exponentially small in time. Indeed, for $|q| \leq \varepsilon_0$, \eqref{pofq} implies $p \geq \left((a_j^{*-})^2/\beta_j^{*-}+ 2 \varepsilon_0\right)^{-1}>0$.

By Lemma~\ref{Morse:lemma_gen}(ii), $\tau_{\rm diss}(q)\geq\tau_{\min}>0$. The expansion $\mu_{j+r}^-(\lambda) = - \lambda/a_j^{*-}  + \mathcal{O}(\lambda^2)$ and $a_j^{*-} >0$ imply that $\Re \mu_{j+r}^-(\lambda)$ is negative for small real $\lambda>0$. Therefore, $\Re \mu_{j+r}^-(\lambda)$ remains negative as $\lambda$ varies in the domain of consistent splitting; in particular, $\Re \mu_{j+r}^-(\lambda)z<0$ when $\lambda$ is on the right of the dispersion curve associated with $\mu_{j+r}^-$. Hence, along the portions
\[
\Gamma^+_{{\rm diss},q}=\left\{\lambda_{{\rm diss},\theta}(\tau):\tau\in[\tau_{\rm diss}(q),\tau_\delta]\right\},\quad\Gamma^-_{{\rm diss},q}=\left\{\lambda_{{\rm diss},\theta}(\tau):\tau\in[-\tau_\delta,-\tau_{\rm diss}(q)]\right\},
\]
of the dissipative curve $\lambda_{{\rm diss},\theta}$, we find
\[
\Re F(\lambda;t,p,q) = \Re F(\lambda;t,z) = t \Re \lambda + z \Re\mu_{j+r}^-(\lambda) \leq - \theta \f{\tau_{\rm min}^2}{1+\tau_{\rm min}^2}t \quad \text{ for $\lambda \in \Gamma^\pm_{{\rm diss},q}$}.
\]
It then follows that 
\[
\bigg|\,\int\limits_{\Gamma^\pm_{{\rm diss},q}} e^{F(\lambda;t,p,q)} M_{j,-}(\lambda;x,y) d\lambda\bigg| \leq C e^{- \theta \f{\tau_{\rm min}^2}{1+\tau_{\rm min}^2}t }.
\]
For $|q|\leq\varepsilon_0$, the full contour $\Gamma_{j,q} = \Gamma^-_{{\rm diss},q} \cup \Gamma^-_{{\rm level},q} \cup \Gamma_{{\rm sd},q} \cup \Gamma^+_{{\rm level},q} \cup \Gamma^+_{{\rm diss},q}$ is contained in $\overline{B(0,\delta)}$ and meets its boundary only at $\lambda_{{\rm diss},\theta}(\pm \tau_{\delta})$.

\noindent\emph{The non-critical case $|q| \geq \varepsilon_0$:}

To cover the whole parameter range of $q$ and $p$ when $t>0$ and $y<x<0$ vary, we need to consider $|q| \geq \varepsilon_0$ for small $\varepsilon_0>0$. Since $p(q)>0$, the identity \eqref{pofq} implies $q<(a_j^{*-})^2/(2\beta_j^{*-})=:q_{\max,j}$. We therefore consider separately $q \in [\varepsilon_0,q_{\max,j})$ and $q \in (-\infty,-\varepsilon_0]$. Consider the case $q \in [\varepsilon_0,q_{\max,j})$. Since
\[
\theta\leq \f{\theta_d}{4}\leq \f{\beta_j^{*-}}{4(a_j^{*-})^2}=\f{1}{8q_{\max,j}},
\]
Lemma~\ref{lemma:large_q_estimates}, applied with $q_{\max}=q_{\max,j}$, allows us, after decreasing $\varepsilon_0$ if necessary, to choose $D>2$. Set $\tilde{\varepsilon}_0 = \varepsilon_0/D$. Following \cite{HoZ,MZ1} more closely, consider the contour
\[
\Gamma_{j,q}=\Gamma_> := \Gamma_{{\rm diss}, >}^- \cup \Gamma^-_2 \cup \Gamma_1 \cup \Gamma^+_2 \cup \Gamma_{{\rm diss}, >}^+
\]
where $\Gamma_1 := \left\lbrace \tilde{\varepsilon}_0 + i \tau: \, \tau \in [-\tilde{\varepsilon}_0, \tilde{\varepsilon}_0] \right\rbrace$ is a vertical contour, $\Gamma_2^\pm := \left\lbrace s \pm i \tilde{\varepsilon}_0: \, s \in [\Re\lambda_{{\rm diss},\theta}(\tilde{\varepsilon}_0),\tilde{\varepsilon}_0] \right\rbrace$ are horizontal contours, and $ \Gamma_{{\rm diss}, >}^\pm := \left\{\lambda_{{\rm diss},\theta}(\tau): \pm\tau\in[\tilde{\varepsilon}_0,\tau_\delta]\right\} $ are arcs of the dissipative curve $\lambda_{{\rm diss},\theta}$.

The contour integral over $\Gamma_>$ by \eqref{integralgammag} is time-exponentially small, since by \eqref{pofq} and $\varepsilon_0 \leq q<q_{\max,j}$, $p \geq \beta^{*-}_j(a_j^{*-})^{-2}>0$, and for $\pm\tau\in[\tilde{\varepsilon}_0,\tau_\delta]$  \[\Re F(\lambda_{{\rm diss},\theta}(\tau);t,p,q) = \Re F(\lambda_{{\rm diss},\theta}(\tau);t,z) \leq - t \theta \f{\tilde{\varepsilon}_0^2}{1+\tilde{\varepsilon}_0^2}.\]
For $q \in (-\infty,-\varepsilon_0]$, consider the contour $\Gamma_{j,q}=\Gamma_< := \Gamma_{{\rm diss}, <}^- \cup \Gamma_3 \cup \Gamma_{{\rm diss}, <}^+ \subset \overline{B(0,\delta)}$, where $\Gamma_3 := \lbrace \Re \lambda_{{\rm diss},\theta}(\tilde{\varepsilon}_0) + i \tau: \, \tau \in [-\tilde{\varepsilon}_0,\tilde{\varepsilon}_0] \rbrace$ is vertical and $\Gamma_{{\rm diss}, <}^\pm := \Gamma_{{\rm diss}, >}^\pm$. By the preceding bound for $\Re F(\lambda_{{\rm diss},\theta}(\tau);t,p,q)$ and
\[
\sup_{q\leq-\varepsilon_0}qp(q)=-\f{\varepsilon_0}{(a_j^{*-})^2/\beta_j^{*-}+2\varepsilon_0}<0,
\]
we deduce from \eqref{integralgammal} that the contour integral over $\Gamma_<$ is time-exponentially small.

This completes the treatment of single modes for $y<x<0$. The remaining cases $x<y<0$, $0<y<x$, and $0<x<y$ follow similarly. The estimate \eqref{G1estimate} then follows.

\smallskip

\noindent\textbf{The interface-mediated modes:} The factorization below pairs the interface-generated output encoded by $K_\lambda^{\widetilde U}(x)$ with the incoming source modes encoded by $\mathcal J_\lambda(y)$; we refer to the resulting two-mode products as mixed modes. Recall from \eqref{GU2KU} that $G^{\widetilde U,2}_\lambda(x;y)=K^{\widetilde U}_\lambda(x)\mathcal J_\lambda(y)$. Both factors admit fast/slow decompositions,
\[
K_\lambda^{\widetilde U}=K_{\lambda,{\rm fast}}^{\widetilde U}+K_{\lambda,{\rm slow}}^{\widetilde U},\qquad\mathcal J_\lambda=\mathcal J_{\lambda,{\rm fast}}+\mathcal J_{\lambda,{\rm slow}}.
\]
For instance, for $x<0$, \eqref{Kdetail} and \eqref{profile_modes} give the exact formulas 
\ba\label{Klambda_decom}
K_{\lambda,{\rm fast}}^{\widetilde U}(x):=&\,\Big(T_-(x,\lambda)e^{\mathcal{A}_-(\lambda)x}\bp z_{1,-}(\lambda)\,\cdots\,z_{j_-,-}(\lambda)\ep\bp 0_{j_-\times 1}\;\;-I_{j_-}\;\;0_{j_-\times(N-j_--1)}\ep\\
&\quad+T_-(x,0)e^{\mathcal{A}_-(0)x}\bp z_{1,-}(0)\,\cdots\,z_{j_-,-}(0)\ep\bp \beta_{1,-}\;\cdots\;\beta_{j_-,-}\ep^T\bp 1&0_{1\times (N-1)}\ep\Big) M^{-1}(\lambda),\\
K_{\lambda,{\rm slow}}^{\widetilde U}(x):=&\,T_-(x,\lambda)e^{\mathcal{A}_-(\lambda)x}\bp z_{j_-+1,-}(\lambda)\,\cdots\,z_{p-1,-}(\lambda)\ep \bp 0_{k_-\times (j_-+1)}\;\;-I_{k_-}\;\;0_{k_-\times(N-p)}\ep M^{-1}(\lambda).
\ea
The corresponding formulas for $x>0$ are analogous. Recalling \eqref{fast_modes}--\eqref{correspondence}, the $K$-factors have the concise modal representations
\[
\begin{aligned}
K^{\widetilde U}_{\lambda,{\rm fast}}(x)={}&\,\chi_{x<0}\sum_{j=1}^{j_-}e^{\frac{1}{2}\mu^-_{j,0}x}M^-_{K,j,{\rm fast}}(x,\lambda)+\chi_{x>0}\sum_{j=r-j_++1}^{r}e^{\frac{1}{2}\mu^+_{j,0}x}M^+_{K,j,{\rm fast}}(x,\lambda),\\
K^{\widetilde U}_{\lambda,{\rm slow}}(x)={}&\,\chi_{x<0}\sum_{j=1}^{p-1-j_-}e^{\mu^-_{r+j}(\lambda)x}M^-_{K,j,{\rm slow}}(x,\lambda)+\chi_{x>0}\sum_{j=p+1+j_+-r}^{n}e^{\mu^+_{r+j}(\lambda)x}M^+_{K,j,{\rm slow}}(x,\lambda).
\end{aligned}
\]
By \eqref{def:tildeG1lambda} and \eqref{fast_modes}--\eqref{correspondence}, the incoming source factors likewise have the modal representations
\begin{align}
\mathcal J_{\lambda,{\rm fast}}(y)={}&\,\chi_{y<0}\sum_{j=j_-+1}^{r}e^{-\frac{1}{2}\mu^-_{j,0}y}M^-_{\mathcal J,j,{\rm fast}}(y,\lambda)+\chi_{y>0}\sum_{j=1}^{r-j_+}e^{-\frac{1}{2}\mu^+_{j,0}y}M^+_{\mathcal J,j,{\rm fast}}(y,\lambda),\notag\\
\label{def:slow_part_J}
\mathcal J_{\lambda,{\rm slow}}(y)={}&\,\chi_{y<0}\sum_{j=p-j_-}^{n}e^{-\mu^-_{r+j}(\lambda)y}M^-_{\mathcal J,j,{\rm slow}}(y,\lambda)+\chi_{y>0}\sum_{j=1}^{p+j_+-r}e^{-\mu^+_{r+j}(\lambda)y}M^+_{\mathcal J,j,{\rm slow}}(y,\lambda).
\end{align}
Each coefficient matrix in these formulas is smooth in its spatial variable on the corresponding half-line, holomorphic in $\lambda$, and uniformly bounded on that half-line times $\overline{B(0,\delta)}$.

Because their exponentials decay on the corresponding half-lines, the fast--fast pairings are $\mathcal O(e^{-\nu(|x|+|y|)})$ for some $\nu>0$. Integrating their product with $e^{\lambda t}$ over the low-frequency vertical segment $\{\lambda:\Re\lambda=-\widetilde\delta,\ |\lambda|\leq\delta\}$ yields time-exponentially decaying terms.

The fast--slow pairings follow directly from the single-mode analysis. A typical exponential factor is $e^{\mu_{\ell,0}^{\sigma}x/2}e^{-\mu_{r+j}^{\tau}(\lambda)y}$, where $\sigma,\tau\in\{-,+\}$ denote the half-lines containing $x$ and $y$, respectively. The fast factor is $\mathcal O(e^{-\nu|x|})$, while the slow factor gives $\mathcal G_j^\tau(-y,t)$. Thus the resulting contribution is $\mathcal O(e^{-\nu|x|}\mathcal G_j^\tau(-y,t))$, up to time-exponentially small terms.

The slow--fast pairings are analogous and bounded by $\mathcal O(e^{-\nu|y|}\mathcal G_k^\sigma(x,t))$.

It remains to consider the slow--slow pairings. By \eqref{astarorder}--\eqref{compatibility_waves} and the modal ranges above, every slow output mode satisfies $a_kx>0$, whereas every slow source mode satisfies $a_jy<0$. Moreover, $\beta_k,\beta_j>0$ by Lemma~\ref{low_dispersion}. Suppressing the half-line superscripts, their phase is
\[
F(\lambda;t,x,y):=\lambda t+\mu_{k+r}(\lambda)x-\mu_{j+r}(\lambda)y,
\]
where
\[
\mu_{\ell+r}(\lambda)=-\f{\lambda}{a_\ell}+\f{\beta_\ell}{a_\ell^3}\lambda^2+\underline\mu_{\ell+r}(\lambda),\qquad\underline\mu_{\ell+r}(\lambda)=\mathcal O(\lambda^3),\qquad \ell\in\{k,j\}.
\]
Set
\be\label{def:pq_ss}
p:=\f{\beta_k}{a_k^3}\f{x}{t}-\f{\beta_j}{a_j^3}\f{y}{t}>0,\quad q:=-\f{1}{2p}\left(1-\f{x}{a_kt}+\f{y}{a_jt}\right),\quad r_1:=\f{x}{tp},\quad r_2:=\f{y}{tp}.
\ee
Then
\be\label{def:F1_ss}
F(\lambda;t,x,y)=tp\left(-2q\lambda+\lambda^2+\widetilde F_{kj}(\lambda;x,y)\right),\qquad\widetilde F_{kj}:=r_1\underline\mu_{k+r}-r_2\underline\mu_{j+r}.
\ee
Both summands in $p$ are positive, so $|r_1|\leq |a_k|^3/\beta_k$ and $|r_2|\leq |a_j|^3/\beta_j$. Thus $r_1,r_2$ are uniformly bounded over the finitely many mode pairs. Hence, after choosing one constant for all pairs,
\[
|\widetilde F_{kj}(\lambda;x,y)|\leq \underline F|\lambda|^3,\qquad \lambda\in\overline{B(0,\delta)},
\]
and $\widetilde F_{kj}$ is holomorphic in $\lambda$ and real-valued for real $\lambda$. Thus \eqref{def:F1_ss} has the form treated in Appendix~\ref{appendix:steepest_descent}. To convert its estimates to bounds in $t,x,y$, set $\nu_k:=\beta_k/a_k^2$, $\nu_j:=\beta_j/a_j^2$, and $A:=x/(a_kt)-y/(a_jt)>0$. With $\nu_{\min}:=\min\{\nu_k,\nu_j\}>0$ and $\nu_{\max}:=\max\{\nu_k,\nu_j\}>0$, \eqref{def:pq_ss} gives
\[
\nu_{\min}A\leq p\leq\nu_{\max}A,\qquad q=\f{A-1}{2p}<\f1{2\nu_{\min}}=:q_{\max}.
\]
The choice $\theta\leq\theta_d/4\leq\nu_{\min}/4=(8q_{\max})^{-1}$ meets the hypothesis of Lemma~\ref{lemma:large_q_estimates} for every pair. Decrease $\varepsilon_0$ if necessary so that $\varepsilon_0<\min\{q_{\max},1/(4\nu_{\max})\}$ for every mode pair. If $|q|\leq\varepsilon_0$, then $A=1+2pq$ and these inequalities imply $0<c\leq p\leq C$. In particular,
\[
tpq^2=\f{(x/a_k-y/a_j-t)^2}{4pt},
\]
so the steepest-descent estimate in \eqref{contour_estimates:small_q} has the asserted Gaussian form, and its level-set contribution is time-exponentially small. If $q\geq\varepsilon_0$, then $A\geq1$ and hence $p\geq\nu_{\min}$. If $q\leq-\varepsilon_0$, then $1=A-2pq\leq p(\nu_{\min}^{-1}-2q)$ and hence $-pq\geq(-q)/(\nu_{\min}^{-1}-2q)\geq\varepsilon_0/(\nu_{\min}^{-1}+2\varepsilon_0)$. These are precisely the lower bounds on $p$ and $-pq$ that make the central-contour terms in \eqref{integralgammag} and \eqref{integralgammal} time-exponentially small.

Let $M_{kj}(\lambda;x,y)$ denote the corresponding coefficient matrix. Its first two $\lambda$-derivatives are uniformly bounded on $\overline{B(0,\delta)}$. On the dissipative portions, $x\Re\mu_{k+r}(\lambda)-y\Re\mu_{j+r}(\lambda)\leq0$ by the signs of the spatial eigenvalues. Thus $\Re F\leq t\Re\lambda\leq-ct$ since these portions stay a fixed distance from the origin. Applying \eqref{contour_estimates:small_q} with the preceding bounds, we obtain for $|q|\leq\varepsilon_0$ and $t>1$
\[
\left|\int_{\Gamma_{{\rm sd},q}}e^{F(\lambda;t,x,y)}M_{kj}(\lambda;x,y)\,d\lambda\right|\leq \f{C}{\sqrt t}e^{-\f{((x/a_k)-(y/a_j)-t)^2}{Mt}},
\]
for sufficiently large constants $C,M>0$. The level-set and dissipative portions in this range, and the entire contours for $|q|\geq\varepsilon_0$, are time-exponentially small.

The fast--fast, fast--slow, slow--fast, and slow--slow bounds obtained above prove \eqref{G2_estimate}.

\smallskip
\noindent\textbf{The $y$-derivative and dissipative-input estimates:} Differentiating the slow resolvent part \eqref{slowG1} in $y$ and then deforming to $\Gamma_{j,q}$ gives
\[
\sum_{j=k_-+1}^{n}\f{1}{2\pi i}\int_{\Gamma_{j,q}}e^{\lambda t+\mu_{r+j}^-(\lambda)(x-y)}\big(\partial_yM_{j,-}(\lambda;x,y)-\mu_{r+j}^-(\lambda)M_{j,-}(\lambda;x,y)\big)\,d\lambda.
\]
We use the same contour $\Gamma_{j,q}$ as above. By the conjugation lemma, $\partial_yM_{j,-}=\mathcal O(e^{-\nu|y|})$ uniformly on $\overline{B(0,\delta)}$, and hence, on the steepest-descent portion for $|q|\leq\varepsilon_0$, $t>1$, and $y<x<0$,
\[
\left|\int_{\Gamma_{{\rm sd},q}}e^{\lambda t+\mu_{r+j}^-(\lambda)(x-y)}\partial_yM_{j,-}(\lambda;x,y)\,d\lambda\right|\leq C\f{e^{-|y|/M}}{\sqrt t}e^{-\f{(x-y-a_j^{*-}t)^2}{Mt}}.
\]
When $|q|\leq\varepsilon_0$, we deduce from \eqref{pofq} that
\ba\label{p_comparable_when_q_small}
\f{1}{2 \varepsilon_0 + \f{(a_j^{*-})^2}{\beta_j^{*-}}} \leq p = \f{\beta_j^{*-}}{(a_j^{*-})^3} \f{z}{t}\leq \f{1}{\f{(a_j^{*-})^2}{\beta_j^{*-}} - 2 \varepsilon_0}
\ea
after decreasing $\varepsilon_0$ if necessary. Thus $z$ and $t$ are comparable; when $y<x<0$, $|y|\geq z$, so the factor $e^{-|y|/M}$ is time-exponentially small. For $x<y<0$, however, no such conclusion follows.

The other amplitude $-\mu_{r+j}^-(\lambda)M_{j,-}(\lambda;x,y)$ vanishes at $\lambda=0$. We may therefore apply the improved steepest-descent estimate \eqref{contour_estimates:steepest_descent_lambda} together with \eqref{defpq} and \eqref{p_comparable_when_q_small} to obtain
\[
\left|\int_{\Gamma_{{\rm sd},q}}e^{F(\lambda;t,p,q)}\mu_{r+j}^-(\lambda)M_{j,-}(\lambda;x,y)\,d\lambda\right|\leq \f{C}{t}e^{-\f{(x-y-a_j^{*-}t)^2}{Mt}}.
\]
The non-critical contours remain time-exponentially small. The estimates for the other spatial configurations are analogous. This proves the $y$-derivative bound in \eqref{G1_yestimate}.

For the interface-mediated modes, differentiating a slow source factor produces an $\mathcal O(\lambda)+\mathcal O(e^{-|y|/M})$ amplitude, whereas differentiating a fast source factor preserves its $\mathcal O(e^{-\nu|y|})$ decay. The $y$-derivative bound in \eqref{G2_yestimate} follows by applying the fast/slow pairing estimates above to the differentiated factors.

For the dissipative-input bound in \eqref{G1_yestimate}, recalling the slow part \eqref{slowG1}, we compute 
\[
\begin{aligned}
M_{j,-}(\lambda;x,y)\bp 0_{n\times r}\\ I_{r}\ep =&\,T_-(x,\lambda)P_{r+j}^-(\lambda)T_-^{-1}(y,\lambda)A^{-1}(y)\bp 0_{n\times r}\\ I_{r}\ep\\
=&\,T_-(x,\lambda)P_{r+j}^-(\lambda)A^{-1}_-\bp 0_{n\times r}\\ I_{r}\ep\\
&+T_-(x,\lambda)P_{r+j}^-(\lambda)\Big(T_-^{-1}(y,\lambda)A^{-1}(y)-A^{-1}_-\Big)\bp 0_{n\times r}\\ I_{r}\ep
\end{aligned}
\]
By \eqref{slow_modes},
\be\label{Pinput}
P_{r+j}^-(0)A_-^{-1}\bp 0_{n\times r}\\ I_{r}\ep= 0_{N\times r},
\ee
yielding
\be\label{Minput}
M_{j,-}(\lambda;x,y)\bp 0_{n\times r}\\ I_{r}\ep=T_-(x,\lambda)\mathcal{O}(\lambda)+T_-(x,\lambda)P_{r+j}^-(\lambda)\mathcal{O}(e^{-|y|/M}).
\ee
The dissipative-input bound follows from the same contour estimates as the derivative bound.

For the interface-mediated modes, the slow source factors in \eqref{def:slow_part_J} have the form
\[
M^\pm_{\mathcal J,j,{\rm slow}}(y,\lambda) = A(0^\pm) T_{\pm}(0^\pm,\lambda) P^\pm_{r+j}(\lambda) T^{-1}_{\pm}(y,\lambda) A^{-1}(y) \quad y \gtrless 0,
\]
for the corresponding index $j$. The preceding calculation yields
\[
M^\pm_{\mathcal J,j,{\rm slow}}(y,\lambda)\bp 0_{n\times r}\\ I_{r}\ep= A(0^\pm) T_{\pm}(0^\pm,\lambda) \mathcal{O}(\lambda)+ A(0^\pm) T_{\pm}(0^\pm,\lambda) P^\pm_{r+j}(\lambda)\mathcal{O}(e^{-|y|/M}),
\]
while the fast source factors retain their $\mathcal O(e^{-\nu|y|})$ decay. Pairing these bounds with the slow and fast output factors proves the dissipative-input bound in \eqref{G2_yestimate}.

By the fast/slow decomposition \eqref{Klambda_decom} on $x<0$, integrating the product of $e^{\lambda t}$ and the fast part yields an exponentially decaying term. For the slow part, \eqref{correspondence} gives
\[
K_{\lambda,{\rm slow}}^{\widetilde U}(x)=\sum_{j=r+1}^{r+k_-}e^{\mu_j^-(\lambda)x}T_-(x,\lambda)V_j^-(\lambda)\bp 0_{1\times (p+r-j)}\;\;-1\;\;0_{1\times(n-p+j-1)}\ep M^{-1}(\lambda).
\]
The corresponding entry of the kernel vector $u$ in the proof of Lemma~\ref{GKanalytic} is zero. Hence
\[
\bp 0_{1\times (p+r-j)}\;\;-1\;\;0_{1\times(n-p+j-1)}\ep M^{-1}(\lambda)
\]
is analytic at $\lambda=0$. We may therefore treat $K_{\lambda,{\rm slow}}^{\widetilde U}(x)$ as in \eqref{slowG1}. The case $x>0$ is analogous, completing the proof of \eqref{Kestimate}.
\end{proof}

Next we study the Green's kernels associated to the time derivative of $\eta(t)$ \eqref{originalsol} given in \eqref{timeprimeoriginalsol2}. Taking time derivatives of $K^\eta$, $G^\eta$ in \eqref{Greenkernel}, we get an extra $\lambda$ factor which removes the singularity of the $\check{\eta}$ interior-source resolvent kernel $G_\lambda^\eta$ \eqref{G1lambda} and the $\check{\eta}$ boundary-source resolvent kernel $K_\lambda^\eta$ \eqref{K1lambda} at $\lambda= 0$. 

\begin{proposition}\label{extendlambdaGK}If $\lambda=0$ is a simple zero of $\Delta$ (in particular, if ELC holds), then the desingularized resolvent kernels $\lambda G_\lambda^\eta(y)$ and $\lambda K_\lambda^\eta$ extend holomorphically to $B(0,\delta)$ for sufficiently small $\delta$.
\end{proposition}
\begin{proof}
Defining 
\[
V_l=\lim_{\lambda\rightarrow 0}\lambda\bp 1&0_{1\times (N-1)}\ep M(\lambda)^{-1}=\bp 1&0_{1\times (N-1)}\ep\f{{\rm adj}(M(0))}{\partial_\lambda\big(\det(M(\lambda))\big)\big|_{\lambda=0}},
\]
there holds $\lambda K_\lambda^\eta=V_l+\mathcal{O}(|\lambda|)$ which is analytic at $\lambda=0$. By \eqref{G1lambda}, the singularity of $G_\lambda^\eta(y)=K_\lambda^\eta\mathcal J_\lambda(y)$ lies in $K_\lambda^\eta$, whence $\lambda G_\lambda^\eta(y)$ is also analytic at $\lambda=0$.
\end{proof}

\begin{theorem}\label{pointwiseinttimeetaGreen}
Assume ELC. Integrating the desingularized resolvent kernels $\lambda G_\lambda^\eta(y)$ and $\lambda K_\lambda^\eta$ over suitable bounded-frequency contours defines contributions $G_{t,{\rm bf}}^\eta(t;y)$ and $K_{t,{\rm bf}}^\eta(t)$ to the $\dot\eta$-Green's kernels in \eqref{timeprimeoriginalsol2}. For some $M,\bar\eta,\nu>0$, the kernel $G_{t,{\rm bf}}^\eta(t;y)$ satisfies
\ba\label{G1testimate}
G_{t,{\rm bf}}^\eta(t;y)=&\,\sum_{j=k_-+1}^n\chi_{t>1,y<0}\,\mathcal{O}(\f{1}{\sqrt{t}}e^{-\f{(y+a^{*-}_jt)^2}{Mt}})\\
&\,+\sum_{j=1}^{n-k_+}\chi_{t>1,0<y}\,\mathcal{O}(\f{1}{\sqrt{t}}e^{-\f{(y+a^{*+}_jt)^2}{Mt}})+\mathcal{O}(e^{-\bar\eta(|y|+t)}),
\ea
\ba\label{Geta_yestimate}
\partial_y^{\rm reg}G_{t,{\rm bf}}^{\eta}(t;y)=&\,\sum_{j=k_-+1}^{n}\chi_{t>1,y<0}\,\f{1}{\sqrt{t}}e^{-\f{(y+a^{*-}_jt)^2}{Mt}}\big(\mathcal{O}(\f{1}{\sqrt{t}})+\mathcal{O}(e^{-\nu|y|})\big)\\
&\,+\sum_{j=1}^{n-k_+}\chi_{t>1,0<y}\,\f{1}{\sqrt{t}}e^{-\f{(y+a^{*+}_jt)^2}{Mt}}\big(\mathcal{O}(\f{1}{\sqrt{t}})+\mathcal{O}(e^{-\nu|y|})\big)+\mathcal{O}(e^{-\bar\eta(|y|+t)}),
\ea 
and
\ba\label{Geta_vectorestimate}
G_{t,{\rm bf}}^{\eta}(t;y)\bp 0_{n\times r}\\ I_{r}\ep=&\,\sum_{j=k_-+1}^{n}\chi_{t>1,y<0}\,\f{1}{\sqrt{t}}e^{-\f{(y+a^{*-}_jt)^2}{Mt}}\big(\mathcal{O}(\f{1}{\sqrt{t}})+\mathcal{O}(e^{-\nu|y|})\big)\\
&\,+\sum_{j=1}^{n-k_+}\chi_{t>1,0<y}\,\f{1}{\sqrt{t}}e^{-\f{(y+a^{*+}_jt)^2}{Mt}}\big(\mathcal{O}(\f{1}{\sqrt{t}})+\mathcal{O}(e^{-\nu|y|})\big)+\mathcal{O}(e^{-\bar\eta(|y|+t)}).
\ea
The kernel $K_{t,{\rm bf}}^\eta(t)$ is time-exponentially decaying. 
\end{theorem}
\begin{proof}
Using Proposition~\ref{extendlambdaGK}, the proof is similar to that of Theorem~\ref{pointwiseintvGreen}. In particular, by \eqref{G1lambda} and \eqref{def:tildeG1lambda}, for $y>0$ we compute
\be\label{decomlambdaG1ylambda}
\partial_y G_\lambda^\eta=K_\lambda^\eta\partial_y\mathcal J_\lambda(y)=SY_{1,\lambda}(y)+SY_{2,\lambda},
\ee
where 
\be\label{SY_1}
SY_{1,\lambda}:=\sum_{j=r+1}^{N-k_+}-\mu_j^+(\lambda)e^{-\mu_j^+(\lambda)y}K_\lambda^\eta A(0^+)T_+(0^+,\lambda)P_{j}^+(\lambda)T_+^{-1}(y,\lambda)A^{-1}(y)\\
\ee
is analytic at $\lambda=0$ since $\mu_j^+(\lambda)=\mathcal O(\lambda)$ for $j>r$, and
\ba\label{SY_2}
SY_{2,\lambda}:=&\,\sum_{j=r+1}^{N-k_+}e^{-\mu_j^+(\lambda)y}K_\lambda^\eta A(0^+)T_+(0^+,\lambda)P_{j}^+(\lambda)\partial_y\Big(T_+^{-1}(y,\lambda)A^{-1}(y)\Big)\\
&\,+\sum_{j=1}^{r-j_+}K_\lambda^\eta A(0^+)T_+(0^+,\lambda)P_{j}^+(\lambda)\partial_y\Big(e^{-\mu_j^+(\lambda)y}T_+^{-1}(y,\lambda)A^{-1}(y)\Big).
\ea

We also compute for $y>0$
\be\label{decomlambdaG1vlambda}
G_\lambda^\eta\bp 0_{n\times r}\\ I_{r}\ep=SV_{1,\lambda}+SV_{2,\lambda},
\ee
where 
\be\label{SV_1}
SV_{1,\lambda}:=\sum_{j=r+1}^{N-k_+}e^{-\mu_j^+(\lambda)y}K_\lambda^\eta A(0^+)T_+(0^+,\lambda)P_{j}^+(\lambda)A^{-1}_+\bp 0_{n\times r}\\ I_{r}\ep\\
\ee
is analytic at $\lambda=0$ because $P_j^+(0)A_+^{-1}\bp 0_{n\times r}\\ I_{r}\ep=0$ by \eqref{slow_modes}, and
\ba\label{SV_2}
SV_{2,\lambda}:=&\,\sum_{j=r+1}^{N-k_+}e^{-\mu_j^+(\lambda)y}K_\lambda^\eta A(0^+)T_+(0^+,\lambda)P_{j}^+(\lambda)\Big(T_+^{-1}(y,\lambda)A^{-1}(y)-A^{-1}_+\Big)\bp 0_{n\times r}\\ I_{r}\ep\\
&\,+\sum_{j=1}^{r-j_+}e^{-\mu_j^+(\lambda)y}K_\lambda^\eta A(0^+)T_+(0^+,\lambda)P_{j}^+(\lambda)T_+^{-1}(y,\lambda)A^{-1}(y)\bp 0_{n\times r}\\ I_{r}\ep.
\ea
Both $SY_{2,\lambda}$ in \eqref{SY_2} and $SV_{2,\lambda}$ in \eqref{SV_2} have at most a simple pole at the origin. The coefficients of the slow exponentials are $\mathcal O(|\lambda|^{-1}e^{-\nu y})$, and the fast terms have the same spatial decay.

Multiplication by $\lambda$ removes these poles, leaving $\mathcal O(\lambda)+\mathcal O(e^{-\nu y})$ slow amplitudes in $\lambda\partial_yG_\lambda^\eta$ and $\lambda G_\lambda^\eta\bp 0_{n\times r}\\ I_{r}\ep$. The corresponding calculation for $y<0$ is analogous. The contour estimates used in Theorem~\ref{pointwiseintvGreen} now give \eqref{G1testimate}--\eqref{Geta_vectorestimate}; the fast terms contribute to the time-exponentially small remainder. Finally, holomorphy of $\lambda K_\lambda^\eta$ permits a fixed leftward contour, giving exponential decay of $K_{t,{\rm bf}}^\eta$.
\end{proof}

\section{High-frequency analysis}\label{sec:high}

For large frequencies $|\lambda| \gg 1$, a WKB-expansion of the solutions to the resolvent problem \eqref{lineareqgoodLP} is carried out. Uniformity of the expansion is ensured by the subshock Lopatinsky condition \eqref{e:subshock-lopatinsky} in~\ref{hyp:hyperbolic-subshock}. We begin the high-frequency analysis by an approximate diagonalization of the interior equations.
\begin{proposition}[Mascia--Zumbrun {\cite[Proposition~4.5, $p=1$]{MZ1}}]\label{prop:approxdiaginteriorequ}
Consider the homogeneous interior equation $\check W_x=\mathcal A(\lambda)\check W$ in \eqref{lineareqgoodLP}--\eqref{def:mathcalA}. On $(-\infty,0]$ there exist smooth matrix functions $R_0,R_{-1}$ and $\varepsilon>0$ such that
\[
R(x,\kappa):=R_0(x)+R_{-1}(x)\kappa
\]
is invertible for $x\leq 0$ and $|\kappa|<\varepsilon$. Set $L:=R^{-1}$ and $L_0:=R_0^{-1}$. The leading matrices satisfy
\[
L_0 A R_0={\rm diag}(\gamma_1,\ldots,\gamma_N),\qquad\big((\partial_x L_0)R_0\big)_{jj}=0,\quad j=1,\ldots,N.
\]
For every integer $K\geq1$, there exists $0<\varepsilon_K\leq\varepsilon$ such that $\kappa\mapsto L(\cdot,\kappa)$ is holomorphic in $C_b^K((-\infty,0];\CC^{N\times N})$ for $|\kappa|<\varepsilon_K$, with
\[
L(\cdot,\kappa)=L_0(\cdot)+L_{-1}(\cdot)\kappa+\mathcal O_{C_b^K}(\kappa^2),\qquad L_{-1}=-L_0R_{-1}L_0.
\]
For $m\in\{0,-1\}$, the coefficients $L_m(x)$ and $R_m(x)$ converge as $x\to-\infty$ to constant matrices $L_m^-$ and $R_m^-$, respectively, with
\[
|\partial_x^k(L_m(x)-L_m^-)|+|\partial_x^k(R_m(x)-R_m^-)|\leq Ce^{-c|x|},\qquad x\leq0,\quad k=0,1,
\]
for some $c,C>0$. For $|\lambda|>\varepsilon^{-1}$, the transformed variable $V=L(x,\lambda^{-1})\check W$ satisfies
\ba\label{diagonalizedWeq}
V_x = \bp M_u(x,\lambda)&0\\0&M_s(x,\lambda)\ep V +\f{1}{\lambda} N(x,\lambda^{-1})V,
\ea
where $\kappa\mapsto N(\cdot,\kappa)$ is holomorphic on $|\kappa|<\varepsilon_K$ with values in $C_b^{K-1}((-\infty,0];\CC^{N\times N})$. With $J=p-1$, the diagonal blocks and their coefficients are given by
\ba\label{Mdiagonal}
M_u(x,\lambda)&={\rm diag}_{1\leq i\leq J}\left(\f{-\lambda+\tilde E_{ii}(x)}{\gamma_i(x)}\right),\qquad M_s(x,\lambda)={\rm diag}_{J<j\leq N}\left(\f{-\lambda+\tilde E_{jj}(x)}{\gamma_j(x)}\right),\\
\tilde E_{jj}&=(L_0 E R_0)_{jj}-\partial_x\gamma_j,\qquad j=1,\ldots,N,
\ea
with $\lim_{x\to-\infty}\tilde E_{jj}(x)=\tilde E^-_{jj}=(L_0^-E_-R_0^-)_{jj}<0$.

There exist $\nu,\delta_{\rm gap},c,C>0$ such that for $\Re\lambda\geq-\nu$ and $|\lambda|$ sufficiently large, the stable and unstable entries satisfy the pairwise gap estimate
\ba\label{Mspectralgap}
\Re\left(\f{-\lambda+\tilde E_{jj}(x)}{\gamma_j(x)}-\f{-\lambda+\tilde E_{ii}(x)}{\gamma_i(x)}\right)\leq-\delta_{\rm gap}+Ce^{-c|x|},\qquad 1\leq i\leq J<j\leq N.
\ea
On $[0,\infty)$ the analogous statement holds with $J=p$ and limits taken as $x\to+\infty$. If $J=0$ or $J=N$, the empty block in \eqref{Mdiagonal} is omitted and \eqref{Mspectralgap} is vacuous.
\end{proposition}
\begin{proof}
By~\ref{hyp:hyperbolic-subshock}, the eigenvalues $-1/\gamma_j$ of $-A^{-1}$ are uniformly separated on $(-\infty,0]$. Thus applying \cite[Proposition~4.5]{MZ1} with $p=1$ yields \eqref{diagonalizedWeq} with scalar diagonal blocks and $R=R_0+\kappa R_{-1}$. The Neumann series for $R^{-1}$ in $C_b^K$ gives the stated expansion of $L$. The remainder is holomorphic in $C_b^{K-1}$ and the coefficients converge exponentially as $x\to-\infty$ by \eqref{asymptotic_constant} and \cite[Remarks~4.12--4.13 and~4.16]{MZ1}. With Goodman's normalization \cite{G} (see \cite[Lemma~4.10]{MZ1}), the order-one diagonal entry is $(L_0A^{-1}(E-A_x)R_0)_{jj}=\tilde E_{jj}/\gamma_j$, since $(L_0A_xR_0)_{jj}=\partial_x\gamma_j$.

Since the $j$th eigenvalue of $E_--\i\xi A_-$ has the expansion $-\i\xi\gamma_j^-+\tilde E_{jj}^-+\mathcal O(|\xi|^{-1})$ as $|\xi|\to\infty$, it follows from \eqref{dissipativity} that $\tilde E_{jj}^-<0$. Choose $0<\nu<\min_j(-\tilde E_{jj}^-)$. On $\Re\lambda=-\nu$, the real part of the $j$th entry in \eqref{Mdiagonal} converges exponentially as $x\to-\infty$ to $(\nu+\tilde E_{jj}^-)/\gamma_j^-$, which is positive for $j<p$ and negative for $j\geq p$. These signs establish \eqref{Mspectralgap} on $\Re\lambda=-\nu$. As $\Re\lambda$ increases, the unstable real parts increase and the stable real parts decrease, so the gap holds throughout $\Re\lambda\geq-\nu$.
\end{proof}

Write $N=(N_{ij})_{i,j=1}^2$ in blocks corresponding to $M_u$ and $M_s$ in \eqref{diagonalizedWeq}. On $(-\infty,0]$ with $J=p-1$, we seek the stable and unstable subspaces for $\Re\lambda\geq-\nu$ and $|\lambda|$ sufficiently large as graphs
\ba\label{def:stable_unstable_mfds}
V_s = \bp \Phi \\ I_{(N-J) \times (N-J)}\ep \tilde{V}_s \quad \textnormal{and} \quad V_u = \bp I_{J \times J} \\ \Psi \ep \tilde{V}_u,
\ea
where $\Phi \in \CC^{J \times (N-J)}$, $\tilde{V}_s \in \CC^{(N-J) \times 1}$ and $\Psi \in \CC^{(N-J) \times J}$,  $\tilde{V}_u \in \CC^{J \times 1}$.

Substituting \eqref{def:stable_unstable_mfds} into \eqref{diagonalizedWeq} yields the reduced systems
\be\label{reduced-system}
\tilde{V}_u'=M_u\tilde{V}_u+\f{1}{\lambda}\big(N_{12}\Psi+N_{11}\big)\tilde{V}_u,\quad \tilde{V}_s'=M_s\tilde{V}_s+\f{1}{\lambda}\big(N_{21}\Phi+N_{22}\big)\tilde{V}_s,
\ee
and the Riccati-type systems
\ba\label{Riccati}
\Phi'&=M_u\Phi-\Phi M_s+\f{1}{\lambda}\Big(N_{12}+N_{11}\Phi-\Phi N_{21}\Phi-\Phi N_{22}\Big)=:M_u\Phi-\Phi M_s+\f{1}{\lambda}F(\Phi,x,\lambda^{-1}),\\
\Psi'&=M_s\Psi-\Psi M_u+\f{1}{\lambda}\Big(N_{21}+N_{22}\Psi-\Psi N_{12}\Psi-\Psi N_{11}\Big)=:M_s\Psi-\Psi M_u+\f{1}{\lambda}G(\Psi,x,\lambda^{-1}).
\ea
The reduction on $[0,\infty)$ with $J=p$ is identical.
\begin{proposition} [Mascia--Zumbrun {\cite[Appendix~C.6.2(ii)]{MZ1}}] \label{prop:WKB_full_diag}
There exist constants $C,\nu>0$ such that, for $\Re\lambda\geq-\nu$ and $|\lambda|\geq C$, the Riccati systems \eqref{Riccati} admit on each half-line $I$ a unique pair $(\Phi,\Psi)$ satisfying
\[
\|\Phi(\cdot,\lambda)\|_{L^\infty(I)}+\|\Psi(\cdot,\lambda)\|_{L^\infty(I)}\leq C|\lambda|^{-1}
\]
and the endpoint condition
\[
\Phi(0^-,\lambda)=0\qquad\text{on }I=(-\infty,0],\qquad\Psi(0^+,\lambda)=0\qquad\text{on }I=[0,\infty).
\]
\end{proposition}
\begin{proof}
Because $M_u(x,\lambda)$ and $M_s(x,\lambda)$ are diagonal, the systems \eqref{Riccati} can be rewritten as
\begin{align*}
\big(e^{\int_0^x-M_u(y,\lambda)dy}\Phi (x,\lambda)e^{\int_0^x M_s(y,\lambda)dy} \big)'&=\f{1}{\lambda}e^{\int_0^x-M_u(y,\lambda)dy}F(\Phi,x,\lambda^{-1}) e^{\int_0^x M_s(y,\lambda)dy},\\
\big(e^{\int_0^x-M_s(y,\lambda)dy}\Psi (x,\lambda)e^{\int_0^x M_u(y,\lambda)dy} \big)'&=\f{1}{\lambda}e^{\int_0^x-M_s(y,\lambda)dy}G(\Psi,x,\lambda^{-1}) e^{\int_0^x M_u(y,\lambda)dy}.
\end{align*}
On $(-\infty,0]$, integrate the $\Phi$ equation from $0^-$ to $x$ using $\Phi(0^-,\lambda)=0$, and the $\Psi$ equation from $-\infty$ to $x$. Boundedness of $\Psi$ and the gap \eqref{Mspectralgap} make the boundary term at $-\infty$ vanish. This gives
\ba\label{PhiPsi}
\Phi(x,\lambda) &=\int_{0^-}^x \f{1}{\lambda}e^{\int_x^y-M_u(\tau,\lambda)d\tau}F(\Phi,y,\lambda^{-1}) e^{\int_x^y M_s(\tau,\lambda)d\tau} dy,\\
\Psi(x,\lambda) &=\int_{-\infty}^x\f{1}{\lambda}e^{\int_x^y-M_s(\tau,\lambda)d\tau}G(\Psi,y,\lambda^{-1}) e^{\int_x^y M_u(\tau,\lambda)d\tau} dy.
\ea
Consider the integral equation for $\Psi$ on $(-\infty,0]$. By \eqref{Mdiagonal} and $\tilde E^-_{jj}<0$, there exist $\delta,\nu>0$ such that for $\Re\lambda\geq-\nu$,
\[
\Re\sigma(M_u(-\infty,\lambda))\geq\delta,\qquad\Re\sigma(M_s(-\infty,\lambda))\leq-\delta.
\]
If in addition $|\lambda|\gg1$, then $|e^{\int_x^y M_u(\tau,\lambda)d\tau}|,|e^{\int_x^y -M_s(\tau,\lambda)d\tau}|\leq Ce^{-\delta |y-x|} $ for $-\infty < y < x \leq 0$ for some constant $C>0$. The exponential decay of the kernels and the factor $\lambda^{-1}$ make the integral operator for $\Psi$ a contraction on the closed ball of radius $C|\lambda|^{-1}$ centered at zero in $C_b((-\infty,0];\CC^{(N-J)\times J})$. Its unique fixed point satisfies the stated bound. See \cite[Appendix~C.6.2(ii)]{MZ1} for details. The integral equation for $\Phi$ can be treated similarly. On $[0,\infty)$, the proof is identical.
\end{proof}
With the solutions $\Phi$ and $\Psi$ of the Riccati equations \eqref{Riccati} constructed in Proposition~\ref{prop:WKB_full_diag}, we now expand the solution operators of the reduced systems \eqref{reduced-system} in powers of $\lambda^{-1}$.
\begin{corollary}[Mascia--Zumbrun {\cite[Corollary~3.10]{MZ4}}]\label{reduced_operator}
There exist constants $C,\delta,\nu>0$ such that, for every integer $m\geq0$ and all $\lambda$ with $|\lambda|>C$ and $\Re\lambda\geq-\nu$, the solution operators $\tilde{\mathcal{F}}_u^{y\to x}$ and $\tilde{\mathcal{F}}_s^{y\to x}$ of the reduced systems \eqref{reduced-system} satisfy
\ba\label{iteration}
\tilde{\mathcal{F}}_u^{y\to x} = \tilde{\mathcal{F}}_{u,0}^{y\to x}+ \sum_{j=1}^{m} \lambda^{-j} \mathcal{E}_{u,j}(x,y,\lambda)+ \mathcal{O}\left(|\lambda|^{-m-1}\right) e^{-\delta'|x-y|},\quad x<y<0,\\
\tilde{\mathcal{F}}_s^{y\to x} = \tilde{\mathcal{F}}_{s,0}^{y\to x}+ \sum_{j=1}^{m} \lambda^{-j} \mathcal{E}_{s,j}(x,y,\lambda)+ \mathcal{O}\left(|\lambda|^{-m-1}\right) e^{-\delta'|x-y|},\quad y<x<0,
\ea
for any $0<\delta'<\delta$, where $\mathcal{E}_{u,j}$, $\mathcal{E}_{s,j}$ are iterated integrals
\ba\label{mathcalE}
\mathcal{E}_{u,j+1}(x,y,\lambda) &:= \int_y^x \tilde{\mathcal{F}}_{u,0}^{z\to x}\big(N_{12}(z,\lambda^{-1})\Psi(z,\lambda)+N_{11}(z,\lambda^{-1})\big) \,\mathcal{E}_{u,j}(z,y,\lambda)\,dz,\\
\mathcal{E}_{s,j+1}(x,y,\lambda) &:= \int_y^x \tilde{\mathcal{F}}_{s,0}^{z\to x}\big(N_{21}(z,\lambda^{-1})\Phi(z,\lambda)+N_{22}(z,\lambda^{-1})\big)\,\mathcal{E}_{s,j}(z,y,\lambda)\,dz,
\ea
with $\mathcal{E}_{u,0} (x,y,\lambda)= \tilde{\mathcal{F}}_{u,0}^{y\to x}=e^{\int_y^xM_u(z,\lambda)dz}$ and $\mathcal{E}_{s,0} (x,y,\lambda)= \tilde{\mathcal{F}}_{s,0}^{y\to x}=e^{\int_y^xM_s(z,\lambda)dz}$. For fixed $m$ and $\delta'$, the remainder estimates are uniform in $x,y,\lambda$ over the indicated ranges. The analogous expansions and remainder estimates hold for the unstable flow on $0<x<y$ and for the stable flow on $0<y<x$.
\end{corollary}
\begin{proof}
Decrease $\nu$ from Proposition~\ref{prop:WKB_full_diag} if necessary such that $\nu<\min_j(-\tilde E^-_{jj})$. Set
\[
\delta:=\f12\min_{1\leq j\leq N}\f{-\tilde E^-_{jj}-\nu}{|\gamma_j^-|}>0,\quad \gamma_j^-:=\lim_{x\to-\infty}\gamma_j(x).
\]
Fix $y<0$ and assume the reduced systems \eqref{reduced-system} take the initial value $f_0$ at $y$, with $f_0\in\CC^J$ for the unstable block and $f_0\in\CC^{N-J}$ for the stable block. For $0<\delta'<\delta$, define the weighted supremum norms by
\[
\|f\|_u:=\sup_{x\leq y}e^{\delta'(y-x)}|f(x)|, \qquad \|f\|_s:=\sup_{y\leq x\leq0}e^{\delta'(x-y)}|f(x)|.
\]
By the variation-of-constants formula, define
\begin{align*}
\mathcal{T}_u f&:=\tilde{\mathcal{F}}_{u,0}^{y\to x} f_0+\int_y^x\f{1}{\lambda}\tilde{\mathcal{F}}_{u,0}^{z\to x}\big(N_{12}(z,\lambda^{-1})\Psi(z,\lambda)+N_{11}(z,\lambda^{-1})\big)f(z)dz,\quad x<y<0,\\
\mathcal{T}_s f&:=\tilde{\mathcal{F}}_{s,0}^{y\to x}f_0+\int_y^x\f{1}{\lambda}\tilde{\mathcal{F}}_{s,0}^{z\to x}\big(N_{21}(z,\lambda^{-1})\Phi(z,\lambda)+N_{22}(z,\lambda^{-1})\big)f(z)dz,\quad y<x<0.
\end{align*}
For $\Re\lambda\geq-\nu$, exponential convergence at $-\infty$ from \eqref{asymptotic_constant} gives $(\Re\tilde E_{jj}(z)-\Re\lambda)/|\gamma_j(z)|\leq-2\delta+Ce^{-c|z|}$. Integrating this bound for the diagonal modes in \eqref{Mdiagonal} yields
\[
|\tilde{\mathcal F}_{u,0}^{z\to x}|\leq Ce^{-2\delta(z-x)},\quad x\leq z\leq y<0,\qquad |\tilde{\mathcal F}_{s,0}^{z\to x}|\leq Ce^{-2\delta(x-z)},\quad y\leq z\leq x\leq0.
\]
Let $a\in\{u,s\}$. In the norm $\|\cdot\|_a$, the integral part has operator norm at most $\f{C}{|\lambda|}\int_0^\infty e^{-(2\delta-\delta')r}\,dr\leq\f{C}{\delta|\lambda|}$ uniformly in $y<0$ and $0<\delta'<\delta$. Take $|\lambda|$ large enough that $q:=C/(\delta|\lambda|)\leq\f12$. In the space of continuous functions equipped with the norm $\| \cdot \|_a$, $\mathcal T_a$ preserves the closed ball centered at $g_a:=\mathcal T_a(0)=\tilde{\mathcal F}_{a,0}^{y\to x}f_0$ of radius $2q\|g_a\|_a$, since on this ball $\|\mathcal T_a f-g_a\|_a\leq q\|f\|_a\leq q(1+2q)\|g_a\|_a\leq2q\|g_a\|_a$. Its Lipschitz constant is at most $q$. The fixed point of $\mathcal T_a$ corresponds to the solution $x\mapsto\tilde{\mathcal F}_a^{y\to x}f_0$. Starting the iteration with $g_a=\mathcal T_a(0)$, $(\mathcal T_a^m g_a)(x)=(\mathcal T_a^{m+1}(0))(x)=\sum_{j=0}^m\lambda^{-j}\mathcal E_{a,j}(x,y,\lambda)f_0$, yielding \eqref{mathcalE}. The error after $m$ iterations from $g_a$ is at most $2q^{m+1}\|g_a\|_a$. Since $\|g_a\|_a\leq C_0|f_0|$, \eqref{iteration} then follows. 
\end{proof}
Fix $\lambda\in\CC$ with $|\lambda|>C$ and $\Re\lambda\geq-\nu$, where $C$ and $\nu$ are the constants from Corollary~\ref{reduced_operator}. To recover the unstable and stable flows of the Laplace-transformed linearized problem \eqref{lineareqgoodLP} in good unknowns, we apply the changes of variables in Propositions~\ref{prop:approxdiaginteriorequ} and~\ref{prop:WKB_full_diag} to the reduced solution operators of the corollary. The resulting flows are
\ba\label{def:WKB_dichotomies}
\mathcal{F}_{u}^{y\to x} & = R(x,\lambda^{-1})\bp \Id \\ \Psi(x,\lambda) \ep \tilde{\mathcal{F}}_u^{y \rightarrow x}\left( \Id - \Phi(y,\lambda) \Psi(y,\lambda)\right)^{-1} \bp \Id & - \Phi(y,\lambda) \ep L(y,\lambda^{-1}),\\
\mathcal{F}_{s}^{y\to x} & = R(x,\lambda^{-1})\bp \Phi(x,\lambda) \\ \Id\ep \tilde{\mathcal{F}}_s^{y \rightarrow x}\left( \Id - \Psi(y,\lambda) \Phi(y,\lambda)\right)^{-1} \bp - \Psi(y,\lambda) & \Id\ep L(y,\lambda^{-1}).
\ea
As in \eqref{vpm}--\eqref{solvability_equ}, substituting the one-sided traces at $x=0^\pm $ into the Rankine--Hugoniot condition \eqref{lineareqgoodLP}(ii) reduces the resolvent problem to the algebraic system
\begin{align}\label{equ:WKB_boundary_condition}
M_{\rm hf}(\lambda) \bp \check{\eta}(\lambda) \\ \tilde{V}_{u,0^-}(\lambda) \\ \tilde{V}_{s,0^+}(\lambda)\ep = F_{\rm hf}(\lambda)
\end{align}
where the quantities $(\check{\eta}(\lambda),\tilde{V}_{u,0^-}(\lambda), \tilde{V}_{s,0^+}(\lambda))^T \in \CC \times \CC^{(p-1) \times 1} \times \CC^{(N-p) \times 1}$ are to be found. In \eqref{equ:WKB_boundary_condition}, we have set
\[
M_{\rm {hf}}(\lambda) := \bp [Q(\bar{U}) - \lambda \bar{U}]_0 & M_{\rm hf}^{\rm out}(\lambda)\ep,
\]
with
\[
M_{\rm hf}^{\rm out}(\lambda) := \bp - A(0^-)R(0^-,\lambda^{-1}) \bp I_{p-1} \\ \Psi(0^-,\lambda) \ep & A(0^+) R(0^+,\lambda^{-1}) \bp \Phi(0^+,\lambda) \\ I_{N-p}\ep\ep \in \CC^{N \times (N-1)}
\]
and
\[
F_{\rm hf}(\lambda) = \check{\calN}_{\rm bd}(\lambda) + A(0^-)\check{W}_{s,0^-}(\lambda) - A(0^+)\check{W}_{u,0^+}(\lambda),
\]
where the incoming traces of $\check W$ at the subshock are
\begin{align*}
\check{W}_{s,0^-}(\lambda) &= \int_{-\infty}^{0^-} \mathcal{F}_{s}^{y\to 0^-}A^{-1}(y)\left(W_0(y) + \check{\calN}_{\rm int}(y,\lambda)\right)dy,\\
\check{W}_{u,0^+}(\lambda) &= -\int_{0^+}^{\infty} \mathcal{F}_{u}^{y\to 0^+}A^{-1}(y)\left(W_0(y) + \check{\calN}_{\rm int}(y,\lambda)\right)dy.
\end{align*}
The vectors $\tilde{V}_{u,0^-}(\lambda)$ and $\tilde{V}_{s,0^+}(\lambda)$ are the initial data for the outgoing reduced flows \eqref{reduced-system} on the left and right half-lines, respectively.

Set $S(\lambda):=M_{\rm hf}(\lambda){\rm diag}(\lambda^{-1},I_{N-1})$. By Propositions~\ref{prop:approxdiaginteriorequ} and~\ref{prop:WKB_full_diag},
\[
S(\lambda)=S_\infty+\mathcal O(|\lambda|^{-1}),\qquad S_\infty:=\bp-[\bar U]_0&M_{\rm hf}^{{\rm out},\infty}\ep,
\]
where
\[
M_{\rm hf}^{{\rm out},\infty}:=\bp-A(0^-)R_0(0^-)\bp I_{p-1}\\0\ep &A(0^+)R_0(0^+)\bp 0\\I_{N-p}\ep\ep.
\]
Since the columns of $S_\infty$ are nonzero multiples of the corresponding columns in the subshock Lopatinsky condition \eqref{e:subshock-lopatinsky}, $S_\infty$ is invertible. The holomorphic Riccati iterates in the proof of Proposition~\ref{prop:WKB_full_diag} converge locally uniformly in $\lambda$, so $S$ is holomorphic for $\Re\lambda>-\nu$ and $|\lambda|>C$. Increasing $C$ if necessary, $S(\lambda)^{-1}=S_\infty^{-1}+\mathcal O(|\lambda|^{-1})$ uniformly for $\Re\lambda\geq-\nu$ and $|\lambda|>C$. The holomorphic inverse of $M_{\rm hf}$ thus satisfies
\be\label{prop:M_hf_invserse}
M_{\rm hf}(\lambda)^{-1}={\rm diag}(\lambda^{-1},I_{N-1})S(\lambda)^{-1}={\rm diag}(\lambda^{-1},I_{N-1})S_\infty^{-1}+\bp\mathcal O(|\lambda|^{-2})\\\mathcal O(|\lambda|^{-1})\ep.
\ee
Set
\[
D_\eta={\rm diag}(1,0_{p-1},0_{N-p}),\quad D_-={\rm diag}(0,I_{p-1},0_{N-p}),\quad D_+={\rm diag}(0,0_{p-1},I_{N-p}).
\]
For $D\in\{D_\eta,D_-,D_+\}$, $M_{\rm hf}DM_{\rm hf}^{-1}=SDS^{-1}$, so the projections \eqref{transition_projections} satisfy
\ba\label{equ:trans_proj_hf_expansion}
\Pi_{\check{\eta}(\lambda)}&=\Pi_{\eta}^\infty+\mathcal O(|\lambda|^{-1}),&\Pi_{\eta}^\infty&=-[\bar U]_0 e_1^T S_\infty^{-1},\\
\Pi_{\pm,{\rm tr}}(\lambda)&=\Pi_{\pm,{\rm tr}}^\infty+\mathcal O(|\lambda|^{-1}),&\Pi_{\pm,{\rm tr}}^\infty&=S_\infty D_\pm S_\infty^{-1}.
\ea
The spatial resolvent kernels for high frequencies can be represented in the following way:

The direct-propagation kernel is
\ba\label{def:G1lambda_hf}
G_\lambda^{W,1}(x;y)=G_\lambda^{\widetilde U,1}(x;y)=&\left\{\begin{aligned}
&-\mathcal{F}_{u}^{y\to x}A(y)^{-1},&x<y<0,\\
&\mathcal{F}_{s}^{y\to x}A(y)^{-1},&y<x<0,\\
&\mathcal{F}_{s}^{y\to x}A(y)^{-1},&0<y<x,\\
&-\mathcal{F}_{u}^{y\to x}A(y)^{-1},&0<x<y,\\
& 0,& \quad \text{otherwise.}
\end{aligned}\right.
\ea
The interface-mediated kernel
\ba\label{def:G2lambda_hf}
G_\lambda^{\widetilde U,2}(x;y) = G_\lambda^{W,2}(x;y) + \bar{U}_x(x) G^{\eta}_{\lambda}(y) = K_{{\rm hf},\lambda}^W(x) \mathcal{J}_{{\rm hf},\lambda}(y) + \bar{U}_x(x) G^{\eta}_{\lambda}(y)
\ea
is composed from the auxiliary kernels
\[
K_{{\rm hf},\lambda}^W(x) =\left\{\begin{aligned}&-\mathcal{F}^{0^- \rightarrow x}_{u}A(0^-)^{-1}\Pi_{-,{\rm tr}}(\lambda) && x <0,\\
&\mathcal{F}^{0^+ \rightarrow x}_{s}A(0^+)^{-1}\Pi_{+,{\rm tr}}(\lambda) && x >0,
\end{aligned}\right.
\]
and
\[
\mathcal{J}_{{\rm hf},\lambda}(y) = \left\{\begin{aligned}&A(0^-) \mathcal{F}^{y \rightarrow 0^-}_{s}A(y)^{-1} && y <0,\\
&A(0^+) \mathcal{F}^{y \rightarrow 0^+}_{u}A(y)^{-1} && y >0,
\end{aligned}\right.
\]
and the interior $\check{\eta}$-kernel 
\ba\label{def:Geta_lambda_hf}
G^{\eta}_{\lambda}(y) = K^{\eta}_{{\rm hf},\lambda} \mathcal{J}_{{\rm hf},\lambda}(y)
\ea
with
\ba\label{def:Keta_hf}
K^{\eta}_{{\rm hf},\lambda} = \bp 1 & 0_{1 \times (N-1)}\ep M_{\rm hf}^{-1}.
\ea
Finally, the boundary source kernel is given by
\ba\label{def:K_hf}
K^{\widetilde U}_{\lambda}(x) = K^W_{{\rm hf}, \lambda}(x) + \bar{U}_x(x) K^{\eta}_{{\rm hf},\lambda}.
\ea
\begin{remark}
    The coordinate-independent descriptions of the spatial resolvent kernels in \eqref{def:G1lambda_alter}, \eqref{tildeG2lambda_alter}, and \eqref{tildeGetalambda_alter} continue to hold. However, the kernel representations obtained through the application of the Conjugation Lemma~\ref{conjugation_lemma} are not well-suited for the desired uniform estimates of the high-frequency part of the Green's kernel. It is the WKB-expansion that reveals the uniform solvability of the resolvent equation \eqref{lineareqgoodLP} if the subshock within the profile satisfies Majda's subshock Lopatinsky condition \eqref{e:subshock-lopatinsky}.
\end{remark}

Let $\nu_0$ denote the constant $\nu$ in Corollary~\ref{reduced_operator} and take $C$ as in the derivation of \eqref{prop:M_hf_invserse}. Recall from Section~\ref{s:ptwisegreen} that $\Gamma_{\rm mid}$ lies on $\Re\lambda=-\widetilde\delta$. Taking $b_{\rm mid}$ sufficiently large and decreasing the low-frequency radius $\delta$ if necessary, we may assume that
\[
\widetilde\delta\leq\nu_0,\qquad D=(b_{\rm mid}^2-\widetilde\delta^2)^{\f12}>C.
\]
For the high-frequency inversion we take $\nu=\widetilde\delta$, so that the high-frequency rays join $\Gamma_{\rm mid}$ at $-\nu\pm iD$.

\begin{theorem}\label{pointwiseintvGreenhf}
Integrating the terms of the resolvent kernels $G_\lambda^{\widetilde U,1}(x;y)$, $G_\lambda^{\widetilde U,2}(x;y)$, and $K_\lambda^{\widetilde U}$ over the two vertical rays $-\nu+i[-D,D]^{c}$ yields the high-frequency contributions $G_{{\rm hf}}^{\widetilde U,1}(x,t;y)$, $G_{{\rm hf}}^{\widetilde U,2}(x,t;y)$, and $K_{{\rm hf}}^{\widetilde U}(x,t)$ to the $\widetilde U$-Green's kernel $G^{\widetilde U,1}(x,t;y)$, $G^{\widetilde U,2}(x,t;y)$, and $K^{\widetilde U}(x,t)$ defined in \eqref{Greenkernel}. For a constant $\tilde{\nu} \in (0,\nu]$, the kernel $G_{{\rm hf}}^{\widetilde U,1}(x,t;y)$ satisfies

\ba\label{G1estimatehf}
&\,G_{{\rm hf}}^{\widetilde U,1}(x,t;y)=\\
&\,-\chi_{x<y<0}\,\sum_{j=1}^{p-1}e^{\int_y^x \gamma_j(z)^{-1}\tilde{E}_{jj}(z)dz}\delta(t-\int_y^x\gamma_j(z)^{-1}dz)R_{0j}(x)L_{0j}(y)A(y)^{-1}\\
&\,+\chi_{y<x<0}\,\sum_{j=p}^{N}e^{\int_y^x \gamma_j(z)^{-1}\tilde{E}_{jj}(z)dz}\delta(t-\int_y^x\gamma_j(z)^{-1}dz)R_{0j}(x)L_{0j}(y)A(y)^{-1}\\
&\,+\chi_{0<y<x}\,\sum_{j=p+1}^{N}e^{\int_y^x \gamma_j(z)^{-1}\tilde{E}_{jj}(z)dz}\delta(t-\int_y^x\gamma_j(z)^{-1}dz)R_{0j}(x)L_{0j}(y)A(y)^{-1}\\
&\,-\chi_{0<x<y}\,\sum_{j=1}^{p}e^{\int_y^x \gamma_j(z)^{-1}\tilde{E}_{jj}(z)dz}\delta(t-\int_y^x\gamma_j(z)^{-1}dz)R_{0j}(x)L_{0j}(y)A(y)^{-1}\\
&\,+\mathcal{O}(e^{-\tilde{\nu}(|x-y|+t)}),
\ea
where $R_{0j}(x)$ is the $j$th column of $R_0(x)$ and $L_{0j}(y)$ is the $j$th row of $L_0(y)$. The kernel $G_{{\rm hf}}^{\widetilde U,2}(x,t;y)$ satisfies
\ba\label{G2estimatehf}
G_{{\rm hf}}^{\widetilde U,2}(x,t;y)=&\,-\chi_{x<0,y<0}\, \sum_{j=1}^{p-1}\sum_{k=p}^N c_{jk}^{--}\Delta_{jk}(x,y,t)R_{0j}(x) L_{0k}(y)A(y)^{-1}\\
&\,+\chi_{x>0,y<0}\, \sum_{j=p+1}^{N}\sum_{k=p}^N c_{jk}^{+-} \Delta_{jk}(x,y,t)R_{0j}(x) L_{0k}(y)A(y)^{-1}\\
&\,-\chi_{x<0,y>0}\, \sum_{j=1}^{p-1}\sum_{k=1}^p c_{jk}^{-+} \Delta_{jk}(x,y,t)R_{0j}(x) L_{0k}(y)A(y)^{-1}\\
&\,+\chi_{x>0,y>0}\, \sum_{j=p+1}^{N}\sum_{k=1}^p c_{jk}^{++} \Delta_{jk}(x,y,t) R_{0j}(x)L_{0k}(y)A(y)^{-1}\\
&\,+\mathcal{O}(e^{-\tilde{\nu}(|x|+|y|+t)}),
\ea
where 
\[
\begin{aligned}
c_{jk}^{ss'}&:=L_{0j}(0^s)A(0^s)^{-1}\Pi_{s,{\rm tr}}^{\infty}A(0^{s'})R_{0k}(0^{s'})\\
\Delta_{jk}(x,y,t)&:=e^{\int_0^x \gamma_j(z)^{-1}\tilde{E}_{jj}(z)dz+\int_y^0 \gamma_k(z)^{-1}\tilde{E}_{kk}(z)dz}\delta(t-\int_0^x\gamma_j(z)^{-1}dz-\int_y^0\gamma_k(z)^{-1}dz).
\end{aligned}
\]
The kernel $K_{{\rm hf}}^{\widetilde U}(x,t)$ satisfies
\ba\label{Kestimatehf}
K_{{\rm hf}}^{\widetilde U}(x,t)=&\,-\chi_{x<0}\,\sum_{j=1}^{p-1}e^{\int_0^x \gamma_j(z)^{-1}\tilde{E}_{jj}(z)dz}\delta(t-\int_0^x\gamma_j(z)^{-1}dz)R_{0j}(x)L_{0j}(0^-)A(0^-)^{-1}\Pi_{-,{\rm tr}}^{\infty}\\
&\,+\chi_{x>0}\,\sum_{j=p+1}^{N}e^{\int_0^x \gamma_j(z)^{-1}\tilde{E}_{jj}(z)dz}\delta(t-\int_0^x\gamma_j(z)^{-1}dz)R_{0j}(x)L_{0j}(0^+)A(0^+)^{-1}\Pi_{+,{\rm tr}}^{\infty}\\
&\,+\mathcal{O}(e^{-\tilde{\nu}(|x|+t)}).
\ea
\end{theorem}
\begin{proof}
By Corollary~\ref{reduced_operator} and the form of $G_\lambda^{\widetilde U,1}(x;y)$ in \eqref{def:G1lambda_hf}, we can write for $x<y<0$ 
\[
G_\lambda^{\widetilde U,1}(x;y)=-R(x,\lambda^{-1})\bp \Id \\ \Psi(x,\lambda) \ep \tilde{\mathcal{F}}_u^{y\to x}\big(\Id-\Phi(y,\lambda)\Psi(y,\lambda)\big)^{-1}\bp \Id&-\Phi(y,\lambda) \ep L(y,\lambda^{-1})A^{-1}(y).
\]
By Proposition~\ref{prop:approxdiaginteriorequ}, \eqref{PhiPsi} and \eqref{mathcalE}, we have
\begin{align*}
L(x,\lambda^{-1})&=L_0(x)+L_{-1}(x)\lambda^{-1}+\mathcal{O}(\lambda^{-2})\\
R(x,\lambda^{-1})&=R_0(x)+R_{-1}(x)\lambda^{-1},\\
\Phi(x,\lambda) &= \f{1}{\lambda}\Phi_{-1}(x,\lambda)+\mathcal{O}(|\lambda|^{-2}),\;\; \Phi_{-1}(x,\lambda):=\int_0^x e^{\int_x^y-M_u(\tau,\lambda)d\tau}N_{12}(y,0) e^{\int_x^y M_s(\tau,\lambda)d\tau} dy,\\
\Psi(x,\lambda) &=\f{1}{\lambda}\Psi_{-1}(x,\lambda)+\mathcal{O}(|\lambda|^{-2}),\;\; \Psi_{-1}(x,\lambda):=-\int_x^{-\infty} e^{\int_x^y-M_s(\tau,\lambda)d\tau}N_{21}(y,0) e^{\int_x^y M_u(\tau,\lambda)d\tau} dy,\\
\mathcal{E}_{u,1}(x,y,\lambda)&=\mathcal{E}_{u,1,0}(x,y,\lambda)+\mathcal{O}(|\lambda|^{-1}e^{-c|x-y|}),\\
\mathcal{E}_{u,1,0}&:=\int_y^x \tilde{\mathcal{F}}_{u,0}^{z\to x}N_{11}(z,0)\tilde{\mathcal{F}}_{u,0}^{y\to z}\,dz.
\end{align*}
Here $c>0$ is chosen smaller than the spatial decay rate of the leading flow to absorb the factor $|x-y|$ from the integral. For $x<y<0$, set $F=\tilde{\mathcal F}_{u,0}^{y\to x}$. Substituting these expansions and \eqref{iteration} with $m=1$ gives
\begin{align*}
G_\lambda^{\widetilde U,1}(x;y)&=-R_0\bp F&0\\0&0\ep L_0 A(y)^{-1}-\f{1}{\lambda}R_{-1}\bp F&0\\0&0\ep L_0 A(y)^{-1}\\
&\quad-\f{1}{\lambda}R_0\bp F&0\\0&0\ep L_{-1} A(y)^{-1}-\f{1}{\lambda}R_0\bp 0&0\\\Psi_{-1}F&0\ep L_0 A(y)^{-1}\\
&\quad-\f{1}{\lambda}R_0\bp \mathcal E_{u,1,0}&0\\0&0\ep L_0 A(y)^{-1}-\f{1}{\lambda}R_0\bp 0&-F\Phi_{-1}\\0&0\ep L_0 A(y)^{-1}+\mathcal O(|\lambda|^{-2}e^{-c|x-y|})\\
&=I+II+III+IV+V+VI+\mathcal O(|\lambda|^{-2}e^{-c|x-y|}).
\end{align*}
Integrating $e^{\lambda t} I$ over the vertical line $-\nu+i\mathbb{R}$ yields a high-frequency term
\[
-\sum_{j=1}^{p-1}e^{\int_y^x\gamma_j(z)^{-1}\tilde E_{jj}(z)\,dz}\delta\Big(t-\int_y^x\gamma_j(z)^{-1}\,dz\Big)R_{0j}(x)L_{0j}(y)A(y)^{-1}.
\]
The integral of $e^{\lambda t} I$ over the segment $-\nu+i[-D,D]$ is $\mathcal{O}(e^{-\nu t-c(y-x)})$ for some $c>0$ and is absorbed in the remainder. The integrals of $e^{\lambda t} II, e^{\lambda t} III, e^{\lambda t} IV, e^{\lambda t} V$ and $e^{\lambda t} VI$ over the vertical tails $-\nu+i[-D,D]^c$ are also absorbed in the remainder by the estimates in \cite{RYZ}. For the integrals of $e^{\lambda t} II$ and $e^{\lambda t} III$, we use Jordan's Lemma as in \cite{RYZ}.

Applying the same computation to the representations \eqref{def:G2lambda_hf}--\eqref{def:K_hf} gives the decompositions \eqref{G2estimatehf} and \eqref{Kestimatehf}, using the row bounds from \eqref{prop:M_hf_invserse},
\[
\bp 1&0_{1\times (N-1)}\ep M_{\rm hf}(\lambda)^{-1} = \mathcal{O}(|\lambda|^{-1}) \textnormal{ and } \bp 0_{(N-1) \times 1} & I_{N-1} \ep M_{\rm hf}(\lambda)^{-1} = \mathcal{O}(1),
\]
and the expansions \eqref{equ:trans_proj_hf_expansion} of the transition projections $\Pi_{\pm,{\rm tr}}(\lambda)$ with leading terms $\Pi_{\pm,{\rm tr}}^\infty$.
\end{proof}

\begin{theorem}\label{pointwiseinttimeetaGreenhf}
Integrating the terms of the desingularized resolvent kernels $\lambda G_\lambda^\eta(y)$ and $\lambda K_\lambda^\eta$ over $-\nu+i[-D,D]^{c}$ yields the high-frequency contributions $G_{t,{\rm hf}}^\eta(t;y)$ and $K_{t,{\rm hf}}^\eta(t)$ to the $\dot{\eta}$-Green's kernels $G_t^\eta(t;y)$ and $K_t^\eta(t)$ in \eqref{timeprimeoriginalsol2}. For some constant $\tilde{\nu} \in (0,\nu]$, the kernels $G_{t,{\rm hf}}^\eta(t;y)$ and $K_{t,{\rm hf}}^\eta(t)$ satisfy
\ba\label{G1testimatehf}
G_{t,{\rm hf}}^\eta(t;y)=&\,\chi_{y>0}V_hA(0^+)\sum_{j=1}^{p}e^{\int_y^0 \gamma_j(z)^{-1}\tilde{E}_{jj}(z)dz}\delta(t-\int_y^0\gamma_j(z)^{-1}\,dz)R_{0j}(0^+) L_{0j}(y)A(y)^{-1}\\
&\,+\chi_{y<0}V_hA(0^-)\sum_{j=p}^{N}e^{\int_y^0 \gamma_j(z)^{-1}\tilde{E}_{jj}(z)dz}\delta(t-\int_y^0\gamma_j(z)^{-1}\,dz)R_{0j}(0^-) L_{0j}(y)A(y)^{-1}\\
&\,+\mathcal{O}(e^{-\tilde{\nu} (t+|y|)}),\\
K_{t,{\rm hf}}^\eta(t)=&\,V_h\delta(t)+\mathcal{O}(e^{-\tilde{\nu} t}),
\ea 
where
\[
V_h=\lim_{|\xi|\to\infty}(-\nu+i\xi)e_1^T M_{\rm hf}(-\nu+i\xi)^{-1}=e_1^T S_\infty^{-1},\qquad V_h[\bar U]_0=-1.
\]
\end{theorem}
\begin{proof}
The theorem follows by a calculation similar to that in the proof of Theorem~\ref{pointwiseintvGreenhf}.
\end{proof}

\section{Linear stability}\label{s:linstab}
The pointwise bounds obtained in Sections~\ref{sec:low_mid} and \ref{sec:high} imply the linear estimates used in the nonlinear stability argument.  The only difference from the bounds in \cite{YZ} is the appearance, in estimates such as \eqref{G1_yestimate}, of exponentially localized factors $e^{-\theta|y|}$. We will show these additional terms are harmless in the stability argument.

\subsection{Linear orbital stability estimates}\label{s:linorb}

\begin{lemma}\label{etadotlem}
Let $G_t^\eta$ and $K_t^\eta$ denote the distributional time derivatives of the kernels in \eqref{Greenkernel}, extended by zero to $t<0$, obtained by inverse Laplace transformation of $\lambda G_\lambda^\eta$ and $\lambda K_\lambda^\eta$, respectively. The time derivative of the second equation in \eqref{originalsol} is
\be\label{timeprimeoriginalsol2}
\dot \eta(t)=\int_0^t K_t^\eta(t-s)\calN_{\rm bd}(s)ds+\int_{-\infty}^{\infty}G_t^\eta(t;y)\widetilde U_0(y)dy+\int_0^t\int_{-\infty}^{\infty}G_t^\eta(t-s;y)\calN_{\rm int}(y,s)dyds.
\ee
\end{lemma}
\begin{proof}
Taking the Laplace transform of \eqref{originalsol}(ii), multiplying by $\lambda$, and using $\mathcal L[\dot\eta](\lambda)=\lambda\check\eta(\lambda)$ since $\eta(0)=0$, we obtain
\[
\lambda\check\eta(\lambda)=\lambda K_\lambda^\eta\check{\calN}_{\rm bd}(\lambda)+\int_{-\infty}^{\infty}\lambda G_\lambda^\eta(y)\big(\widetilde U_0(y)+\check{\calN}_{\rm int}(y,\lambda)\big)\,dy.
\]
Inverse Laplace transformation yields \eqref{timeprimeoriginalsol2}. The distributional derivatives include any jump at $t=0$: in particular, the term $V_h\delta(t)$ in \eqref{G1testimatehf} already contributes $V_h\calN_{\rm bd}(t)$ through the boundary convolution. Hence no separate zero-time terms are added. This corrects \cite[(8.1)]{YZ} by omitting both $K_1(0)B_S(t)$ and $\int_{-\infty}^{\infty}G_1(0;y)I_S(t,y)\,dy$ when the kernel time derivatives are interpreted distributionally.
\end{proof}

Taking $\calN_{\rm int}=0$ and $\calN_{\rm bd}=0$ in \eqref{originalsol} gives the homogeneous linearized solution formula
\begin{equation}\label{linearintegral}
\widetilde U(x,t)=\int_{-\infty}^\infty G^{\widetilde U}(x,t;y)\widetilde U_0(y)dy,\qquad\dot \eta(t)=\int_{-\infty}^\infty G_t^\eta(t;y)\widetilde U_0(y)dy.
\end{equation}
In Theorems~\ref{pointwiseintvGreen}--\ref{pointwiseinttimeetaGreen} and~\ref{pointwiseintvGreenhf}--\ref{pointwiseinttimeetaGreenhf}, we split the kernels into bounded-frequency parts and high-frequency parts subscripted by ${\cdot}_{\rm bf}$ and ${\cdot}_{\rm hf}$, respectively. We now use these pointwise bounds to estimate the integral operators for $\widetilde U$ and $\dot\eta$.

\begin{lemma}\label{Glem}
Assume ELC. Let $1\leq q\leq p\leq\infty$ and choose $\rho$ so that $1/\rho+1/q=1+1/p$. In the notation of Theorem~\ref{pointwiseintvGreen}, for $t>1$, $\sigma,\tau\in\{-,+\}$, $x\in\RR_\sigma$, and $y\in\RR_\tau$, set
\[
\begin{aligned}
\Theta(x,t;y)={}&\chi_{\sigma=\tau,\,|x|>|y|}\sum_{k\in\mathcal O_\sigma}\mathcal G_k^\sigma(x-y,t)+\sum_{k\in\mathcal O_\sigma}\sum_{j\in\mathcal I_\tau}\mathcal G_{kj}^{\sigma\tau}(x,t;y)\\
&+e^{-|x|/M}\sum_{j\in\mathcal I_\tau}\mathcal G_j^\tau(-y,t)+\sum_{k\in\mathcal O_\sigma}\mathcal G_k^\sigma(x,t),\\
\widetilde\Theta(y,t)={}&\sum_{j\in\mathcal I_\tau}\mathcal G_j^\tau(-y,t)=\f{1}{\sqrt t}\sum_{j\in\mathcal I_\tau}e^{-\f{(y+a_j^{*\tau}t)^2}{Mt}}.
\end{aligned}
\]
Set both sums to zero for $0\leq t\leq1$. For fixed $t$ and $y$, $\Theta(\cdot,t;y)$ denotes the function $x\mapsto\Theta(x,t;y)$ on $\RR_-\cup\RR_+$. Then the following estimates hold
\begin{align}
\left|\int_{-\infty}^{\infty}G^{\widetilde U}_{\rm bf}(\cdot,t;y)f(y)dy\right|_{L^p}\leq&\,C(1+t)^{-\f12(1-1/\rho)}|f|_{L^q}+Ce^{-\bar\eta t}|f|_{L^p},\label{GU0bf}\\
\left|\int_{-\infty}^{\infty}G^{\widetilde U}_{\rm bf}(\cdot,t;y)\begin{pmatrix}0\\ f(y)\end{pmatrix}dy\right|_{L^p}\leq&\,\begin{aligned}[t]&C(1+t)^{-\f12(2-1/\rho)}|f|_{L^q}+Ce^{-\bar\eta t}|f|_{L^p}\\
&\quad+C\left|\int_\RR\Theta(\cdot,t;y)e^{-\kappa|y|}|f(y)|\,dy\right|_{L^p},
\end{aligned}\label{GUvectorbf}\\
\left|\int_{-\infty}^{\infty}\partial_y^{\rm reg}G^{\widetilde U}_{\rm bf}(\cdot,t;y)f(y)dy\right|_{L^p}\leq&\,\begin{aligned}[t]&C(1+t)^{-\f12(2-1/\rho)}|f|_{L^q}+Ce^{-\bar\eta t}|f|_{L^p}\\
&\quad+C\left|\int_\RR\Theta(\cdot,t;y)e^{-\kappa|y|}|f(y)|\,dy\right|_{L^p},
\end{aligned}\label{GUybf}\\
\left|\int_{-\infty}^{\infty}G^{\widetilde U}_{\rm hf}(\cdot,t;y)f(y)dy\right|_{L^p}\leq& \,Ce^{-\bar\eta t}|f|_{L^p},\label{GUhf}\\
\left|\int_0^t K^{\widetilde U}_{\rm bf}(\cdot,t-s)g(s)ds\right|_{L^p}\leq &\, C|(1+t-\cdot)^{-\f12(1-1/p)}g|_{L^1(0,t)},\label{Kbf}\\
\left|\int_0^t K^{\widetilde U}_{\rm hf}(\cdot,t-s)g(s)ds\right|_{L^p}\leq&\, C|e^{-\bar\eta(t-\cdot)}g|_{L^p(0,t)},\label{Khf}\\
\left|\int_{-\infty}^{\infty}G_{t,{\rm bf}}^\eta(t;y)f(y)dy\right|\leq&\, C(1+t)^{-\f{1}{2q}}|f|_{L^q},\label{Getatbf}\\
\left|\int_{-\infty}^{\infty}G_{t,{\rm bf}}^\eta(t;y)\begin{pmatrix}0\\ f(y)\end{pmatrix}dy\right|\leq&\,C(1+t)^{-\f12-\f{1}{2q}}|f|_{L^q}+C\int_\RR\widetilde\Theta(y,t)e^{-\kappa|y|}|f(y)|\,dy,\label{Getatvectorbf}\\
\left|\int_{-\infty}^{\infty}\partial_y^{\rm reg}G_{t,\rm bf}^\eta(t;y)f(y)dy\right|\leq&\,C(1+t)^{-\f12-\f{1}{2q}}|f|_{L^q}+C\int_\RR\widetilde\Theta(y,t)e^{-\kappa|y|}|f(y)|\,dy,\label{Getatybf}\\
\left|\int_{-\infty}^{\infty}G_{t,{\rm hf}}^\eta(t;y)f(y)dy\right|\leq&\, Ce^{-\bar\eta t}|f|_{L^\infty},\label{Getathf}\\
\left|\int_0^t K_t^\eta(t-s)g(s)ds\right|\leq&\,C\sup_{t/2\le s\le t}|g(s)|+Ce^{-\frac{1}{2}\bar\eta t}|g|_{L^\infty(0,t)},\label{K1lem-est}
\end{align}
for all $t\ge0$ and some $C,\bar\eta,\kappa>0$.
\end{lemma}

\begin{proof}
The estimates follow by applying Young's inequality to the bounded-frequency pointwise bounds and using exponential localization for the singular pieces. We indicate the only points that differ from \cite[\S 8.1]{YZ}.

In \eqref{G1_yestimate}, each outgoing Gaussian has a term with the factor $e^{-|y|/M}$, for instance, on $x<y<0$ 
\[
e^{-|y|/M}\mathcal G_j^-(x-y,t)=e^{-|y|/M}\f{1}{\sqrt t}e^{-\f{(x-y-a_j^{*-}t)^2}{Mt}}.
\]
In \eqref{G2_yestimate}, the same factor occurs in the slow--slow and fast--slow sums and multiplies the entire slow--fast sum. The resulting terms in \eqref{G1_yestimate} and \eqref{G2_yestimate} are bounded by a constant times $e^{-|y|/M}\Theta(x,t;y)$. The corresponding weight for the incoming Gaussians in \eqref{Geta_yestimate}--\eqref{Geta_vectorestimate} is $e^{-\nu|y|}$, so their weighted sum is $e^{-\nu|y|}\widetilde\Theta(y,t)$. The two weighted integral bounds in the lemma now follow for any $0<\kappa\leq\min\{1/M,\nu\}$.

For the regular remainder in \eqref{Kestimatehf}, take $0<\bar\eta<\tilde\nu$ and apply H\"older's inequality in $s$ to $e^{-(\tilde\nu-\bar\eta)(t-s)}e^{-\bar\eta(t-s)}|g(s)|$ to obtain the weighted $L^p(0,t)$ bound in \eqref{Khf}.

Finally, by \eqref{Kestimate}, $|K_{\rm bf}^{\widetilde U}(\cdot,\tau)|_{L^p_x}\leq C(1+\tau)^{-\f12(1-1/p)}$. Applying Minkowski's integral inequality to the convolution in \eqref{Kbf} and then using this bound, we obtain
\[
\begin{aligned}
\left|\int_0^t K_{\rm bf}^{\widetilde U}(\cdot,t-s)g(s)\,ds\right|_{L^p_x}&\leq\int_0^t |K_{\rm bf}^{\widetilde U}(\cdot,t-s)|_{L^p_x}|g(s)|\,ds\\
&\leq C\int_0^t(1+t-s)^{-\f12(1-1/p)}|g(s)|\,ds.
\end{aligned}
\]

\end{proof}
\subsection{Linear phase estimates}\label{s:phase}

\begin{lemma}\label{intK1lem}
Assume ELC.  The kernel $K^\eta$ satisfies
\begin{equation}\label{K1bd}
K^\eta(t)=V_h+O(1-e^{-\bar\eta t}),\qquad t>0,
\end{equation}
\begin{equation}\label{intK1eq}
\left|\int_0^t K^\eta(t-s)g(s)ds\right|\le C|g|_{L^1(0,t)},
\end{equation}
for all $t\ge0$ and some $C,\bar\eta>0$.
\end{lemma}

\begin{proof}
We take the primitive of $K_t^\eta$ that vanishes for negative times. Including the delta mass at zero and applying Theorem~\ref{pointwiseinttimeetaGreen} and \eqref{G1testimatehf}, we obtain for $t>0$
\[
K^\eta(t)=\int_0^tK_t^\eta(s)ds=V_h+O(1-e^{-\bar\eta t}).
\]
The convolution estimate follows immediately from the boundedness of $K^\eta(t)$.
\end{proof}

\begin{lemma}\label{intG1lem}
Assume ELC. For each $y\ne0$, $G^\eta(\cdot;y)$ has bounded variation on $[0,\infty)$. For all $t>0$, $1\leq q\leq\infty$ and $f\in L^q(\RR)$, we have
\begin{gather}
\sup_{s\geq0,\,y\ne0}|G^\eta(s;y)|\leq C,\label{Getabound}\\
\int_{-\infty}^\infty\left(\left|G^\eta_{\rm bf}(t;y)\bp 0_{n\times r}\\ I_r\ep\right|+|\partial_y G^\eta_{\rm bf}(t;y)|\right)|f(y)|\,dy\leq C(1+t)^{-\f{1}{2q}}|f|_{L^q}+C|e^{-\kappa|\cdot|}f|_{L^1},\label{phbf}\\
|G^\eta_{\rm hf}(t;\cdot)|_{L^1}+|K^\eta_{\rm hf}(t)|\leq Ce^{-\bar\eta t},\label{phhf}
\end{gather}
for some $C,\kappa,\bar\eta>0$. In \eqref{phbf}, $\partial_y$ is taken separately on each half-line.
\end{lemma}

\begin{proof}
Since $a_j^{*\pm}\ne0$ by~\ref{hyp:reduced-equilibrium}, the Gaussian terms of $G^\eta_{t,{\rm bf}}$ in \eqref{G1testimate} are integrable in $t$ uniformly in $y$ by \cite[proof of (8.19)]{YZ}. The Dirac masses of $G^\eta_{t,{\rm hf}}$ in \eqref{G1testimatehf} have weights $\mathcal O(e^{-c|y|})$ by the proof of Corollary~\ref{reduced_operator}. Thus each component of $G_t^\eta(\cdot;y)$ is a finite signed measure whose total variation is bounded independently of $y\ne0$. Since $G^\eta=0$ for $t<0$, we obtain \eqref{Getabound} and the claimed bounded variation for $G^\eta(\cdot;y)$.

As in \cite[Lemma~8.7]{YZ}, the analytic terms $SY_{1,\lambda}$ in \eqref{SY_1} and $SV_{1,\lambda}$ in \eqref{SV_1} contribute $\mathcal O(\widetilde\Theta(y,t)+e^{-c(t+|y|)})$. Shifting the contour past zero, we bound the contributions of $SY_{2,\lambda}$ in \eqref{SY_2} and $SV_{2,\lambda}$ in \eqref{SV_2}, including any residues, by $Ce^{-\kappa|y|}$ on both half-lines. Thus \eqref{phbf} follows by H\"older's inequality and $|\widetilde\Theta(\cdot,t)|_{L^{q'}}\lesssim(1+t)^{-1/(2q)}$, $1/q+1/q'=1$.

For fixed $y\ne0$, the bounds on $G^\eta_{t,{\rm hf}}$ and $K^\eta_{t,{\rm hf}}$ in \eqref{G1testimatehf} imply that $G^\eta_{\rm hf}(t;y)$ and $K^\eta_{\rm hf}(t)$ have finite limits as $t\to\infty$. To see that both limits vanish, consider the high-frequency rays $\lambda=-\nu+i\xi$, $|\xi|>D$. By \eqref{iteration}, \eqref{def:WKB_dichotomies} and \eqref{prop:M_hf_invserse}, the kernels $G^\eta_\lambda(y)$ and $K^\eta_{{\rm hf},\lambda}$ in \eqref{def:Geta_lambda_hf}--\eqref{def:Keta_hf} are $\mathcal O(|\lambda|^{-1})$ and hence square integrable in $\xi$. Extending both kernels by zero for $|\xi|\leq D$ and using $e^{\lambda t}=e^{-\nu t}e^{i\xi t}$, we obtain by Plancherel's theorem
\[
\int_0^\infty e^{2\nu t}\big(|G^\eta_{\rm hf}(t;y)|^2+|K^\eta_{\rm hf}(t)|^2\big)\,dt\lesssim\int_{|\xi|>D}\f{d\xi}{\nu^2+\xi^2}<\infty.
\]
Hence, the limits are zero. Integrating the time derivatives over $(t,\infty)$ now yields $|G^\eta_{\rm hf}(t;y)|\lesssim e^{-c(t+|y|)}$ and $|K^\eta_{\rm hf}(t)|\lesssim e^{-ct}$, since each contributing mass has $t\leq C|y|$ by \eqref{e:lax-subshock} and weight $\mathcal O(e^{-c|y|})$. Integration in $y$ yields \eqref{phhf}.
\end{proof}

\subsection{Auxiliary estimates}\label{s:aux}

\begin{lemma}\label{Glemaux}
Assume ELC.  For all $t\ge0$ and $x\gtrless0$, the following estimates hold:
\be\label{aux1}
\int_0^t\left|\int_{-\infty}^{\infty}G^{\widetilde U}(x,s;y)f(y)dy\right|ds\leq C|f|_{L^1\cap L^\infty},
\ee
\ba\label{aux2}
&\int_0^t(1+s)^{-\f12}\left|\int_0^s\int_{-\infty}^{\infty}G^{\widetilde U}_{\rm bf}(x,s-\tau;y)\begin{pmatrix}0\\ f(y,\tau)\end{pmatrix}dy d\tau\right|ds\\
&\qquad\leq C\int_0^t(1+\tau)^{-\f12+\eps}|f(\cdot,\tau)|_{L^2}d\tau,
\ea
\ba\label{aux3}
&\int_0^t(1+s)^{-\f12}\left|\int_0^s\int_{-\infty}^{\infty}\partial_y^{\rm reg}G^{\widetilde U}_{\rm bf}(x,s-\tau;y)f(y,\tau)dy d\tau\right|ds\\
&\qquad\leq C\int_0^t(1+\tau)^{-\f12+\eps}|f(\cdot,\tau)|_{L^2}d\tau,
\ea
\be\label{aux4}
\int_0^t(1+s)^{-\f12}\left|\int_0^sG^{\widetilde U}_{\rm bf}(x,s-\tau;0^\pm)f(\tau)d\tau\right|ds\le C\int_0^t(1+\tau)^{-\f12}|f(\tau)|d\tau,
\ee
\be\label{aux5}
\int_0^t(1+s)^{-\f12}\left|\int_0^sK^{\widetilde U}(x,s-\tau)f(\tau)d\tau\right|ds\le C\int_0^t(1+\tau)^{-\f12}|f(\tau)|d\tau,
\ee
\be\label{aux6}
\int_0^t(1+s)^{-\f12}\left|\int_0^s\int_{-\infty}^{\infty}G^{\widetilde U}_{\rm hf}(x,s-\tau;y)f(y,\tau)dy d\tau\right|ds\le C\int_0^t(1+\tau)^{-\f12}|f(\cdot,\tau)|_{L^\infty}d\tau.
\ee
Here $\eps>0$ is arbitrary and $C=C(\eps)$.
\end{lemma}

\begin{proof}
The proof follows \cite[Lemma~8.8]{YZ}. For the terms $\Theta(x,s-\tau;y)e^{-\kappa|y|}$ in \eqref{aux2}--\eqref{aux3}, we use the vertical Gaussian estimates of \cite[Proposition~2.3]{YZ3}.
\end{proof}

\section{Local existence and nonlinear damping estimates}\label{s:damping}
We will make use in our nonlinear iteration arguments of the following results connected to well-posedness/short time existence and regularity of quasilinear strictly hyperbolic systems in 1-D.

\bpr[Local existence \cite{Me}]\label{loc_existence}
Let $\bar U$ be the stationary profile of~\ref{hyp:profile}. Assume strict hyperbolicity and noncharacteristicity as in~\ref{hyp:hyperbolic-subshock}, and suppose the Lax $p$-subshock at $x=0$ satisfies Majda's subshock Lopatinsky condition $\delta_{\rm sub}\ne0$ in \eqref{e:subshock-lopatinsky}. Let $\widetilde U_0\in H^s(\RR_*)$, $s\geq2$, be supported away from the subshock, with $U_0=\bar U+\widetilde U_0$ taking values in a compact subset of the strictly hyperbolic region. Then there exists a maximal time $T_{max}\in(0,\infty]$ and a unique solution $U$ of \eqref{generalsystem} with initial data $U_0$ and a single shock at $\eta(t)$. Setting $\widetilde U(x,t)=U(x+\eta(t),t)-\bar U(x)$, we have\footnote{In \cite[Proposition~9.1]{YZ}, the time regularity $C^{s+1}$ stated for the shock location $\eta$ should read $H^{s+1}$.}
\begin{equation}\label{locreg}
    (\widetilde U,\eta) \in C([0,T]; H^s(\RR_*))\times H^{s+1}(0,T),\qquad 0<T<T_{max}.
\end{equation}
The solution continues past any finite time as long as $|\widetilde U(\cdot,t)|_{W^{1,\infty}(\RR_*)}$ stays bounded, the states remain in a compact subset of the strictly hyperbolic region, and the one-sided traces and shock speed remain in a compact subset of the noncharacteristic Lax shocks satisfying the subshock Lopatinsky condition.
\epr
Under the assumptions of Proposition~\ref{loc_existence}, if initial data $\widetilde U_0^r\in H^{r+\f12}(\RR_*)$, $r\geq s$, supported away from the subshock converge to $\widetilde U_0$ in $H^s(\RR_*)$, then the corresponding solutions $(\widetilde U^r,\eta^r)$ converge to $(\widetilde U,\eta)$ in the spaces in \eqref{locreg} for each fixed $0<T<T_{max}$. See the approximation argument in \cite{Me,YZ}. Therefore, we can invoke the results of \cite{Ba,Z3} on nonlinear damping estimates for small perturbations $\tilde{U}$ of the discontinuous profile $\bar{U}$.
\bpr[Nonlinear damping \cite{Ba,Z3}]\label{damping}
In addition to the hypotheses of Proposition~\ref{loc_existence}, assume the endstate dissipativity condition~\ref{hyp:diffusive-spectrum}. Let $0<T<T_{max}$. Then, there exist $\theta,C,c>0$ such that
\be
\label{dampest}
 |\widetilde U|_{{H^s}}^2(t)\le Ce^{-\theta t} |\widetilde U_0|_{{H^s}}^2+
 C\int_0^te^{-\theta(t-\tau)} \big( |\widetilde U|_{{L^2}}^2 + |\dot \eta|^2 \big)(\tau)d\tau, \quad 0\leq t\leq T 
\ee
provided that
\be
\sup_{0\leq t\leq T} \left(|\widetilde U(\cdot,t)|_{H^s(\RR_*)} + |\dot{\eta}(t)|\right) \leq c.
\ee
\epr
\section{The nonlinear iteration}\label{Sec:nonlinear}
\begin{proof}[Proof of Theorem~\ref{main}]
We write the solution and interior source with space before time, as in $\widetilde U(y,s)$ and $\calN_{\rm int}(y,s)$. For Green's kernels, we retain the convention $G^{\widetilde U}(x,t;y)$ and $G^\eta(t;y)$ of \eqref{Greenkernel}, with a semicolon separating the source point $y$. Spatial derivatives of the source functions are taken separately on the two half-lines.

Define the bootstrap quantity
\begin{align*}
\zeta(t) = \sup_{2\leq p \leq \infty}\sup_{0\leq s\leq t}\Bigl((1+s)^{\f{1}{2}(1-\f{1}{p})}&|\widetilde U(\cdot,s)|_{L^p} + (1+s)^\f{1}{2}|\dot{\eta}(s)|\\&+ (1+s)^\f{1}{4}|\widetilde U(\cdot,s)|_{H^2} + \sup_{y \in \RR_*}\int_0^s(1+\tau)^{-\f{1}{2}}|\widetilde U(y,\tau)|\,d\tau\Bigr),
\end{align*}
for $t \in [0,T_{\rm max})$, and note that $\zeta(t)$ is continuous and nondecreasing by Proposition~\ref{loc_existence}. We fix $t\in [0,T_{\rm max})$ with $\zeta(t)\leq c_0:=\min\{\f12,c\}$, where $c$ is the constant from Proposition~\ref{damping}, and set $E_0=|\widetilde U_0|_{L^1\cap H^2}$.

We first record the jumps of the Green's kernels with respect to the variable $y$. By \eqref{concise_notations}-\eqref{transition_projections}, \eqref{def:G1lambda}-\eqref{def:G}, and \eqref{def:K}, $G_\lambda^{\widetilde U,1}(x;\cdot)$, $G_\lambda^{\widetilde U,2}(x;\cdot)$, and $G_\lambda^\eta(\cdot)$ have jumps 
\[
\begin{aligned}
\relax[G_\lambda^{\widetilde U,1}(x;\cdot)]_x&=-A^{-1}(x),\qquad [G_\lambda^{\widetilde U,2}(x;\cdot)]_x=0,\qquad x\neq 0,\\
[G_\lambda^{\widetilde U,1}(x;\cdot)]_0&=\left\{\begin{aligned}&T_-(x,\lambda)e^{\mathcal A_-(\lambda)x}P_{-,u}(\lambda)T_-^{-1}(0^-,\lambda)A^{-1}(0^-),&x<0,\\
&T_+(x,\lambda)e^{\mathcal A_+(\lambda)x}P_{+,s}(\lambda)T_+^{-1}(0^+,\lambda)A^{-1}(0^+),&x>0,
\end{aligned}\right.\\
[G_\lambda^{\widetilde U,2}(x;\cdot)]_0&=K_\lambda^{\widetilde U}(x)[\mathcal J_\lambda]_0=-[G_\lambda^{\widetilde U,1}(x;\cdot)]_0,\qquad x\neq 0,\qquad [G_\lambda^\eta]_0=K_\lambda^\eta[\mathcal J_\lambda]_0=0.
\end{aligned}
\]
Thus, for $x\neq 0$,
\[
[G_\lambda^{\widetilde U}(x;\cdot)]_x=-A^{-1}(x),\qquad [G_\lambda^{\widetilde U}(x;\cdot)]_0=0.
\] 

Since the diagonal jump $[G_\lambda^{\widetilde U}(x;\cdot)]_x$ is independent of $\lambda$, we integrate it directly over the upward-oriented vertical segment $\Gamma_{\rm bf}:=\{-\widetilde\delta+i\xi:-b_{\rm bf}\leq\xi\leq b_{\rm bf}\}$, where $b_{\rm bf}:=\sqrt{b_{\rm mid}^2-\widetilde\delta^2}$. Set
\[
\rho_{\rm bf}(t):=\f{1}{2\pi i}\int_{\Gamma_{\rm bf}}e^{\lambda t}\,d\lambda=e^{-\widetilde\delta t}\f{\sin(b_{\rm bf}t)}{\pi t},\qquad t>0,
\]
and extend $\rho_{\rm bf}(t)$ continuously to $t=0$. After decreasing $\bar\eta>0$ if necessary, we have
\be\label{rhobd}
|\rho_{\rm bf}(t)|\leq Ce^{-\bar\eta t}.
\ee
Consequently,
\be\label{bfjump}
[G_{\rm bf}^{\widetilde U}(x,t;\cdot)]_x=-\rho_{\rm bf}(t)A^{-1}(x).
\ee
At the interface, the range identity ${\rm ran}(I_N-\mathcal J_\lambda(0^\pm))={\rm ran} S_\pm(\lambda)$ follows from \eqref{Pus}, \eqref{concise_notations}, and \eqref{def:tildeG1lambda}. Thus $K_\lambda^\eta(I_N-\mathcal J_\lambda(0^\pm))=0$. For the interior kernel, \eqref{transition_projections}, \eqref{def:G1lambda}, and \eqref{deftildeK} imply $K_\lambda^W(x)(I_N-\mathcal J_\lambda(0^\pm))=G_\lambda^{W,1}(x;0^\pm)$. Adding the interface-mediated part gives $G_\lambda^{\widetilde U}(x;0^\pm)=K_\lambda^{\widetilde U}(x)$ for $x\ne0$. Inverting both sides on the same contour yields $G_{\rm bf}^{\widetilde U}(x,t;0^\pm)=K_{\rm bf}^{\widetilde U}(x,t)$. Thus, by \eqref{defsource}, the interface term from integration by parts is the negative of the bounded-frequency boundary-source contribution. In \eqref{originalsol}(i) with sources \eqref{defsource}, we integrate by parts separately across $y=x,0$, writing $\partial_y^{\rm reg}G_{\rm bf}^{\widetilde U}$ for the ordinary derivative away from these points. By \eqref{bfjump} and the interface identity above, for $0\leq s\leq t$ we obtain
\begin{equation}\label{duhamelU}
\widetilde U(x,s)=\widetilde U_I(x,s)+\widetilde U_B(x,s),
\end{equation}
with
\begin{equation}\label{duhamelI}
\begin{aligned}
\widetilde U_I(x,s) &= \int_{-\infty}^\infty G^{\widetilde U}(x,s;y)\widetilde U_0(y)\,dy+\int_0^s\int_{-\infty}^\infty G^{\widetilde U}(x,s-\tau;y)\calN_{\rm int}(y,\tau)\,dy\,d\tau\\&=\int_{-\infty}^\infty G^{\widetilde U}(x,s;y)\widetilde U_0(y)\,dy\\
&\qquad-\int_0^s\int_{-\infty}^\infty \partial_y^{\rm reg}G^{\widetilde U}_{\rm bf}(x,s-\tau;y)\Big(\dot{\eta}(\tau) \widetilde U(y,\tau)-N_F(\widetilde U(y,\tau))\Big)\,dy\,d\tau\\
&\qquad+\int_0^s\int_{-\infty}^\infty G^{\widetilde U}_{\rm hf}(x,s-\tau;y)\Big(\dot{\eta}(\tau)\partial_y\widetilde U(y,\tau)-\partial_yN_F(\widetilde U(y,\tau))\Big)\,dy\,d\tau\\
&\qquad+\int_0^s\int_{-\infty}^\infty G^{\widetilde U}(x,s-\tau;y)N_Q(\widetilde U(y,\tau))\,dy\,d\tau\\
&\qquad-\int_0^s K^{\widetilde U}_{\rm bf}(x,s-\tau)\calN_{\rm bd}(\tau)\,d\tau\\
&\qquad+\int_0^s\rho_{\rm bf}(s-\tau)A^{-1}(x)\Big(\dot\eta(\tau)\widetilde U(x,\tau)-N_F(\widetilde U(x,\tau))\Big)\,d\tau\\
&=:\widetilde U_{I1}(x,s)+\widetilde U_{I2}(x,s)+\widetilde U_{I3}(x,s)+\widetilde U_{I4}(x,s)+\widetilde U_{I5}(x,s)+\widetilde U_{I6}(x,s),
\end{aligned}
\end{equation}
\begin{equation}\label{duhamelB}
\widetilde U_B(x,s) = \int_0^sK^{\widetilde U}(x,s-\tau)\calN_{\rm bd}(\tau)\,d\tau.
\end{equation}
In particular,
\be\label{bdcancel}
\widetilde U_{I5}(x,s)+\widetilde U_B(x,s)=\int_0^s K_{\rm hf}^{\widetilde U}(x,s-\tau)\calN_{\rm bd}(\tau)\,d\tau.
\ee
For the phase, we use the distributional time-derivative formula \eqref{timeprimeoriginalsol2} of Lemma~\ref{etadotlem}. Integrating by parts in the bounded-frequency flux term gives
\be\label{duhameleta}
\dot\eta(s)=\dot\eta_I(s)+\dot\eta_B(s),
\ee
where
\begin{equation}\label{etaduhamelI}
\begin{aligned}
\dot\eta_I(s)={}&\int_{-\infty}^\infty G_t^\eta(s;y)\widetilde U_0(y)\,dy+\int_0^s\int_{-\infty}^\infty G_{t,{\rm bf}}^\eta(s-\tau;y) N_Q(\widetilde U(y,\tau))\,dy\,d\tau\\
&-\int_0^s\int_{-\infty}^\infty\partial_y^{\rm reg}G_{t,{\rm bf}}^\eta(s-\tau;y)\Big(\dot\eta(\tau)\widetilde U(y,\tau)-N_F(\widetilde U(y,\tau))\Big)\,dy\,d\tau\\
&+\int_0^s\int_{-\infty}^\infty G_{t,{\rm hf}}^\eta(s-\tau;y)\Big(\dot\eta(\tau)\partial_y\widetilde U(y,\tau)-\partial_yN_F(\widetilde U(y,\tau))+N_Q(\widetilde U(y,\tau))\Big)\,dy\,d\tau\\
&-\int_0^sK_{t,{\rm bf}}^\eta(s-\tau)\calN_{\rm bd}(\tau)\,d\tau\\
=:{}&\dot\eta_{I1}(s)+\dot\eta_{I2}(s)+\dot\eta_{I3}(s)+\dot\eta_{I4}(s)+\dot\eta_{I5}(s),
\end{aligned}
\end{equation}
\begin{equation}\label{etaduhamelB}
\dot\eta_B(s)=\int_0^sK_t^\eta(s-\tau)\calN_{\rm bd}(\tau)\,d\tau.
\end{equation}
By \eqref{G1lambda} and the identity $K_\lambda^\eta(I_N-\mathcal J_\lambda(0^\pm))=0$ proved after \eqref{bfjump}, $G_\lambda^\eta(0^\pm)=K_\lambda^\eta$. After inversion of the time derivatives on the same bounded-frequency contour, $G_{t,{\rm bf}}^\eta(t;0^\pm)=K_{t,{\rm bf}}^\eta(t)$. By \eqref{defsource}, the boundary term from integration by parts at $y=0$ is
\[
\begin{aligned}
\dot\eta_{I5}(s)={}&-\int_0^s\Big[G_{t,{\rm bf}}^\eta(s-\tau;\cdot)\big(\dot\eta(\tau)\widetilde U(\cdot,\tau)-N_F(\widetilde U(\cdot,\tau))\big)\Big]_0\,d\tau\\
={}&-\int_0^sK_{t,{\rm bf}}^\eta(s-\tau)\big(\dot\eta(\tau)[\widetilde U(\cdot,\tau)]_0-[N_F(\widetilde U(\cdot,\tau))]_0\big)\,d\tau\\
={}&-\int_0^sK_{t,{\rm bf}}^\eta(s-\tau)\calN_{\rm bd}(\tau)\,d\tau.
\end{aligned}
\]
Consequently,
\be\label{etabdcancel}
\dot\eta_{I5}(s)+\dot\eta_B(s)=\int_0^sK_{t,{\rm hf}}^\eta(s-\tau)\calN_{\rm bd}(\tau)\,d\tau.
\ee
The instantaneous contribution $V_h\calN_{\rm bd}(s)$ is included through the delta mass of $K_{t,{\rm hf}}^\eta$ in \eqref{G1testimatehf}.

We next record two Gaussian bounds. The first bound follows by scaling the Gaussian sums of Lemma~\ref{Glem} in $x$. For the second, each incoming speed $a$ is nonzero, so either $|y|\geq |a|t/2$ or $|y+at|\geq |a|t/2$. In the first case $e^{-\kappa|y|/2}$ decays exponentially in $t$, and in the second the Gaussian does. Thus for $t\geq0$ and $2\leq p\leq\infty$,
\be\label{etaloc}
\sup_{y\in\RR_*}|\Theta(\cdot,t;y)|_{L^p_x}\leq C(1+t)^{-\f12(1-1/p)},\qquad\widetilde\Theta(y,t)e^{-\kappa|y|}\leq Ce^{-c(t+|y|)}.
\ee

By \eqref{def:NFQ} and the definition of $\zeta$, for $2\leq p\leq\infty$ we have
\begin{subequations}\label{srcbounds}
\be\label{srcLp}
|\dot\eta\,\widetilde U-N_F(\widetilde U)|_{L^p}+|N_Q(\widetilde U)|_{L^p}\lesssim (1+s)^{-1+1/(2p)}\zeta(t)^2.
\ee
Taking one-sided traces in \eqref{defsource} and applying \eqref{srcLp} with $p=\infty$, we obtain
\be\label{srcbd}
|\calN_{\rm bd}(s)|\lesssim(1+s)^{-1}\zeta(t)^2.
\ee
For the derivative of the flux remainder, we estimate
\be\label{iteration_lp_der}
\begin{aligned}
|\dot\eta(s)\partial_y\widetilde U(\cdot,s)-\partial_yN_F(\widetilde U(\cdot,s))|_{L^p}&\lesssim\big(|\dot\eta(s)|+|\widetilde U(\cdot,s)|_{L^\infty}\big)\big(|\partial_y\widetilde U(\cdot,s)|_{L^p}+|\widetilde U(\cdot,s)|_{L^p}\big)\\
&\lesssim\big(|\dot\eta(s)|+|\widetilde U(\cdot,s)|_{L^\infty}\big)\big(|\widetilde U(\cdot,s)|_{H^2}+|\widetilde U(\cdot,s)|_{L^p}\big)\\
&\lesssim(1+s)^{-\f34}\zeta(t)^2,
\end{aligned}
\ee
for every $2\leq p\leq\infty$, using the boundedness of $\bar U_y$ on each half-line and the embedding $H^2(\mathbb R_*)\hookrightarrow W^{1,\infty}(\mathbb R_*)$.
\end{subequations}

\medskip

\noindent\textbf{Vertical bound on $\widetilde U$.} In \eqref{duhamelI}--\eqref{duhamelB}, apply \eqref{aux1} to the initial data, \eqref{aux2}--\eqref{aux3} to the bounded-frequency $N_Q$ and flux terms, and \eqref{aux6} to their high-frequency parts. Here $N_Q$ has zero first block by \eqref{e:FQ-block}. Apply \eqref{aux4} to the interface trace and \eqref{aux5} to the boundary-source term, using $|\calN_{\rm bd}|\leq 2|\dot\eta\,\widetilde U-N_F|_{L^\infty}$ by \eqref{defsource}. With $\varepsilon=1/8$ in \eqref{aux2}--\eqref{aux3} and the source bounds \eqref{srcbounds}, we find
\begin{align*}
\int_0^s &(1+\tau)^{-\f{1}{2}} |\widetilde U(y,\tau)-\widetilde U_{I6}(y,\tau)| \,d\tau\\& \lesssim |\widetilde U_0|_{L^1\cap L^\infty}+ \int_0^s (1+\tau)^{-\f{3}{8}}(|N_Q(\widetilde U(\cdot,\tau))|_{L^2\cap L^\infty} + |\dot{\eta}(\tau) \widetilde U(\cdot,\tau) - N_F(\widetilde U(\cdot,\tau))|_{L^2\cap W^{1,\infty}}) \,d\tau \\
&\lesssim E_0+ \zeta(t)^2 \int_0^s (1+\tau)^{-\f{3}{8}} (1+\tau)^{-\f{3}{4}}\,d\tau \lesssim E_0+ \zeta(t)^2.
\end{align*}
For the diagonal term in \eqref{duhamelI}, we apply \eqref{rhobd} and exchange the order of time integration to obtain
\[
\begin{aligned}
\int_0^s(1+\tau)^{-\f12}|\widetilde U_{I6}(y,\tau)|\,d\tau&\leq C\zeta(t)\int_0^s(1+r)^{-1}|\widetilde U(y,r)|\,dr\leq C\zeta(t)^2.
\end{aligned}
\]
Combining these estimates and taking the supremum in $y\in\mathbb R_*$ yields the vertical bound. 

\medskip

\noindent\textbf{Bound on $|\widetilde U(\cdot,s)|_{L^p}$.} Let $2\leq p\leq\infty$. For $\widetilde U_{I1}$ use \eqref{GU0bf} with $q=1$ and \eqref{GUhf}. For $\widetilde U_{I2}$ and the bounded-frequency part of $\widetilde U_{I4}$, apply \eqref{GUybf} and \eqref{GUvectorbf}, respectively, with $q=2$. The convolution of $(1+s-\tau)^{-3/4+1/(2p)}$ with the $L^2$ source bound $(1+\tau)^{-3/4}\zeta(t)^2$ is bounded by $C(1+s)^{-\f12(1-1/p)}\zeta(t)^2$, by splitting at $\tau=s/2$. For $\widetilde U_{I3}$ and the high-frequency part of $\widetilde U_{I4}$ use \eqref{GUhf} and the source estimates \eqref{srcLp} and \eqref{iteration_lp_der}. Summing the four contributions, we obtain
\begin{align*}
(1+s)^{\f{1}{2}(1-\f{1}{p})} |\widetilde U_{I1}(\cdot,s)+\widetilde U_{I2}(\cdot,s)+\widetilde U_{I3}(\cdot,s)+\widetilde U_{I4}(\cdot,s)|_{L^p} \lesssim E_0 + \zeta(t)^2 + (1+s)^{\f{1}{2}(1-\f{1}{p})}R^{\widetilde U}(s)
\end{align*}
where the pointwise bounds \eqref{G1_yestimate} and \eqref{G2_yestimate} allow us to bound the localized source terms by
\begin{align*}
R^{\widetilde U}(s) &= \left|\int_0^\f{s}{2} \int_{-\infty}^\infty \Theta(\cdot,s-\tau;y)(|N_{Q}(\widetilde U(y,\tau))| + |\dot{\eta}(\tau)\widetilde U(y,\tau)| + |N_F(\widetilde U(y,\tau))|) e^{-\kappa |y|}\,dy\,d\tau \right|_{L^p} \\
&\qquad+ \left|\int_{\f{s}{2}}^s \int_{-\infty}^\infty \Theta(\cdot,s-\tau;y) (|N_{Q}(\widetilde U(y,\tau))| + |\dot{\eta}(\tau)\widetilde U(y,\tau)| + |N_F(\widetilde U(y,\tau))|)e^{-\kappa |y|}\,dy\,d\tau\right|_{L^p}\\&= R_1^{\widetilde U}(s) +R_2^{\widetilde U}(s).
\end{align*}
We estimate
\begin{align*}
R_1^{\widetilde U}(s) &\lesssim \left| \int_{-\infty}^\infty e^{-\kappa |y|} \int_0^\f{s}{2} \Theta(\cdot,s-\tau;y)(|N_{Q}(\widetilde U(y,\tau))| + |\dot{\eta}(\tau)\widetilde U(y,\tau)| + |N_F(\widetilde U(y,\tau))|) \,d\tau \,dy\right|_{L^p} \\
&\lesssim \int_{-\infty}^\infty e^{-\kappa |y|} \int_0^\f{s}{2} (1+s-\tau)^{-\f{1}{2}(1-\f{1}{p})}(|\dot{\eta}(\tau)| + |\widetilde U(\cdot,\tau)|_{L^\infty})|\widetilde U(y,\tau)| \,d\tau \,dy \\
&\lesssim (1+s)^{-\f{1}{2}(1-\f{1}{p})} \zeta(t)\sup_{y\in \RR_*}\int_0^\f{s}{2} (1+\tau)^{-\f{1}{2}} |\widetilde U(y,\tau)| \,d\tau \lesssim (1+s)^{-\f{1}{2}(1-\f{1}{p})}\zeta(t)^2
\end{align*}
and 
\begin{align*}
R_2^{\widetilde U}(s) &\lesssim \int^s_{\f{s}{2}} (1+s-\tau)^{-\f{1}{2}(1-\f{1}{p})} (|\dot{\eta}(\tau)| + |\widetilde U(\cdot,\tau)|_{L^\infty})|\widetilde U(\cdot,\tau)|_{L^\infty} \,d\tau \\
&\lesssim \zeta(t)^2\int^s_{\f{s}{2}} (1+s-\tau)^{-\f{1}{2}(1-\f{1}{p})} (1+\tau)^{-1}\,d\tau \\
&\lesssim (1+s)^{-1}\zeta(t)^2\int^s_{\f{s}{2}} (1+s-\tau)^{-\f{1}{2}(1-\f{1}{p})}\,d\tau \lesssim (1+s)^{-\f{1}{2}(1-\f{1}{p})} \zeta(t)^2
\end{align*}
Here we used \eqref{etaloc} and Minkowski's inequality. We estimate the interface and boundary-source terms together. By \eqref{bdcancel}, \eqref{Khf}, and the trace bound \eqref{srcbd},
\[
|\widetilde U_{I5}(\cdot,s)+\widetilde U_B(\cdot,s)|_{L^p}\leq C\big|e^{-\bar\eta(s-\cdot)}\calN_{\rm bd}(\cdot)\big|_{L^p(0,s)}\leq C\zeta(t)^2\big|e^{-\bar\eta(s-\cdot)}(1+\cdot)^{-1}\big|_{L^p(0,s)}\leq C\zeta(t)^2(1+s)^{-1}.
\]
The additional diagonal term is estimated using the boundedness of $A^{-1}$, the quadratic bound on $N_F$, and \eqref{rhobd}:
\be\label{I6bound}
\begin{aligned}
|\widetilde U_{I6}(\cdot,s)|_{L^p}&\leq C\int_0^s e^{-\bar\eta(s-\tau)}\big(|\dot\eta(\tau)|+|\widetilde U(\cdot,\tau)|_{L^\infty}\big)|\widetilde U(\cdot,\tau)|_{L^p}\,d\tau\\
&\leq C\zeta(t)^2\int_0^s e^{-\bar\eta(s-\tau)}(1+\tau)^{-1+1/(2p)}\,d\tau\leq C\zeta(t)^2(1+s)^{-1+1/(2p)}.
\end{aligned}
\ee
This concludes the bound for $|\widetilde U(\cdot,s)|_{L^p}$.

\medskip

\noindent \textbf{Bound on $|\dot{\eta}(s)|$.} We first estimate the initial and high-frequency volume terms using \eqref{Getatbf} with $q=1$, \eqref{Getathf}, and the bounds \eqref{srcLp} and \eqref{iteration_lp_der} with $p=\infty$.
\[
\begin{aligned}
|\dot\eta_{I1}(s)|+|\dot\eta_{I4}(s)|&\leq C(1+s)^{-\f12}E_0\\
&\quad+C\int_0^s e^{-\bar\eta(s-\tau)}\left(\big|\dot\eta(\tau)\partial_y\widetilde U(\cdot,\tau)-\partial_yN_F(\widetilde U(\cdot,\tau))\big|_{L^\infty}+|N_Q(\widetilde U(\cdot,\tau))|_{L^\infty}\right)\,d\tau\\
&\leq C(1+s)^{-\f12}E_0+C(1+s)^{-\f34}\zeta(t)^2.
\end{aligned}
\]
For $\dot\eta_{I2}$ and $\dot\eta_{I3}$, apply \eqref{Getatvectorbf} and  \eqref{Getatybf}, respectively, with $q=2$. The $L^2$ terms give the convolution of $(1+s-\tau)^{-3/4}$ with $(1+\tau)^{-3/4}\zeta(t)^2$. Keeping the localized terms yields
\[
|\dot\eta_{I2}(s)|+|\dot\eta_{I3}(s)|\leq C(1+s)^{-\f12}\zeta(t)^2+CR^\eta(s),
\]
with
\begin{align*}
R^\eta(s)= \int_0^s \int_{-\infty}^\infty \widetilde\Theta(y,s-\tau)(|N_{Q}(\widetilde U(y,\tau))| + |\dot{\eta}(\tau)\widetilde U(y,\tau)| + |N_F(\widetilde U(y,\tau))|) e^{-\kappa |y|}\,dy\,d\tau .
\end{align*}
By \eqref{etaloc} and the quadratic source bounds,
\[
R^\eta(s)\lesssim\zeta(t)^2\int_0^s e^{-c(s-\tau)}(1+\tau)^{-1}\,d\tau\lesssim\zeta(t)^2(1+s)^{-1}.
\]
Finally, \eqref{etabdcancel} leaves the high-frequency boundary kernel. Using \eqref{G1testimatehf} and \eqref{srcbd} to estimate the delta mass and regular remainder separately, we find
\[
|\dot\eta_{I5}(s)+\dot\eta_B(s)|\leq C|\calN_{\rm bd}(s)|+C\int_0^s e^{-\bar\eta(s-\tau)}|\calN_{\rm bd}(\tau)|\,d\tau\leq C\zeta(t)^2(1+s)^{-1}.
\]

\medskip

\noindent\textbf{Bound on $|\widetilde U(\cdot,s)|_{H^2}$.} Substituting the preceding bounds on $|\widetilde U|_{L^2}$ and $|\dot\eta|$ into the order-two damping estimate \eqref{dampest}, we find for $0\leq s\leq t$
\begin{align*}
|\widetilde U(\cdot,s)|_{H^2}^2 \lesssim e^{-\theta s}E_0^2 + \int_0^s e^{-\theta(s-\tau)} (1+\tau)^{-\f{1}{2}}(E_0 + \zeta(t)^2)^2\,d\tau
\end{align*}
and therefore
\begin{align*}
|\widetilde U(\cdot,s)|_{H^2} \lesssim (1+s)^{-\f{1}{4}}(E_0 + \zeta(t)^2).
\end{align*}

\medskip

\noindent\textbf{Closing the iteration.} We have shown
\begin{align}\label{key}
\zeta(t) \leq C(E_0 +\zeta(t)^2)
\end{align}
for all $t\in[0,T_{\rm max})$ with $\zeta(t)\leq c_0$ and some $C\geq1$. Increase $C$ if necessary so that $\zeta(0)\leq CE_0$, and choose $E_0$ so that $2CE_0<c_0$ and $4C^2E_0<1$. If $t_0$ were the first time with $\zeta(t_0)=2CE_0$, then \eqref{key} would give
\[
2CE_0=\zeta(t_0)\leq CE_0+4C^3E_0^2<2CE_0,
\]
a contradiction. Thus $\zeta(t)\leq2CE_0$ throughout $[0,T_{\rm max})$. For $E_0$ sufficiently small, the $H^2$ bound keeps the states in a compact subset of the strictly hyperbolic region, and the trace and shock-speed bounds preserve the noncharacteristic Lax and subshock Lopatinsky conditions of~\ref{hyp:hyperbolic-subshock}. The solution therefore continues globally at order two by Proposition~\ref{loc_existence}.

\medskip

\noindent\textbf{Bound on $|\eta(t)|$.} Recalling the formula for $\eta(t)$ in \eqref{originalsol}(ii), we first note a cancellation at $y=0$ similar to those in \eqref{bdcancel} and \eqref{etabdcancel}. Integrating $G_\lambda^\eta(0^\pm)=K_\lambda^\eta$ on the same bounded-frequency contour yields $G^\eta_{\rm bf}(t;0^\pm)=K^\eta_{\rm bf}(t)$. Thus, by \eqref{defsource}, integration by parts in $y$ on each half-line produces the boundary term
\[
-K^\eta_{\rm bf}(t-s)\big[\dot\eta(s)\widetilde U(\cdot,s)-N_F(\widetilde U(\cdot,s))\big]_0=-K^\eta_{\rm bf}(t-s)\calN_{\rm bd}(s).
\]
This cancels the bounded-frequency boundary source, reducing \eqref{originalsol}(ii) to
\ba\label{phaseDuhamel}
\eta(t)={}&\int_{-\infty}^\infty G^\eta(t;y)\widetilde U_0(y)\,dy+\int_0^t\int_{-\infty}^\infty G^\eta_{\rm bf}(t-s;y)N_Q(\widetilde U(y,s))\,dy\,ds\\
&-\int_0^t\int_{-\infty}^\infty \partial_y G^\eta_{\rm bf}(t-s;y)\big(\dot\eta(s)\widetilde U(y,s)-N_F(\widetilde U(y,s))\big)\,dy\,ds\\
&+\int_0^t\int_{-\infty}^\infty G^\eta_{\rm hf}(t-s;y)\calN_{\rm int}(y,s)\,dy\,ds+\int_0^t K^\eta_{\rm hf}(t-s)\calN_{\rm bd}(s)\,ds\\
=:&\,\eta_{I1}(t)+\eta_{I2}(t)+\eta_{I3}(t)+\eta_{I4}(t)+\eta_{B,h}(t).
\ea
By \eqref{Getabound}, $|\eta_{I1}(t)|\lesssim|\widetilde U_0|_{L^1}\leq E_0$. Set $f:=|\dot\eta\,\widetilde U-N_F(\widetilde U)|+|N_Q(\widetilde U)|$. By \eqref{def:NFQ}, the definition of $\zeta$ and the uniform bound $\zeta(t)\lesssim E_0$ proved above,
\ba\label{phaseSourceBounds}
f(y,s)&\lesssim E_0(1+s)^{-\f12}|\widetilde U(y,s)|,\qquad \sup_{y\ne0}\int_0^\infty f(y,s)\,ds\lesssim E_0^2,\\
|f(\cdot,s)|_{L^p}&\lesssim E_0^2(1+s)^{-1+1/(2p)},\qquad 2\leq p\leq\infty.
\ea
Since the first block of $N_Q$ vanishes by \eqref{e:FQ-block}, applying \eqref{phbf} with $q=2$ to $f(\cdot,s)$ and using \eqref{phaseSourceBounds}, we obtain
\[
\begin{aligned}
|\eta_{I2}(t)|+|\eta_{I3}(t)|&\lesssim\int_0^t(1+t-s)^{-\f14}|f(\cdot,s)|_{L^2}\,ds+\int_{-\infty}^\infty e^{-\kappa|y|}\int_0^t f(y,s)\,ds\,dy\\
&\lesssim E_0^2\Big(1+\int_0^t(1+t-s)^{-\f14}(1+s)^{-\f34}\,ds\Big)\lesssim E_0^2.
\end{aligned}
\]

By \eqref{defsource} and \eqref{srcLp}--\eqref{iteration_lp_der} with $p=\infty$,
\[
|\calN_{\rm int}(\cdot,s)|_{L^\infty}\lesssim E_0^2(1+s)^{-\f34},\qquad |\calN_{\rm bd}(s)|\lesssim E_0^2(1+s)^{-1}.
\]
Applying \eqref{phhf} to the last two terms of \eqref{phaseDuhamel}, we obtain
\ba\label{phaseHFdecay}
|\eta_{I4}(t)|+|\eta_{B,h}(t)|&\lesssim\int_0^t e^{-\bar\eta(t-s)}\big(|\calN_{\rm int}(\cdot,s)|_{L^\infty}+|\calN_{\rm bd}(s)|\big)\,ds\\
&\lesssim E_0^2\int_0^t e^{-\bar\eta(t-s)}(1+s)^{-\f34}\,ds\lesssim E_0^2(1+t)^{-\f34}.
\ea
Thus the last two terms tend to zero as $t\to\infty$, and summing the five bounds yields $|\eta(t)|\lesssim E_0+E_0^2\lesssim E_0$.

\medskip
\noindent\textbf{Bound on $|\widetilde U(\cdot,t)|_{H^s}$ for $s>2$.} For data small in $L^1\cap H^s$, consider the interval on which $|\widetilde U|_{H^s}+|\dot\eta|$ stays below the smallness threshold of Proposition~\ref{damping}. By applying \eqref{dampest} at order $s$ and using the preceding bounds on $|\widetilde U|_{L^2}$ and $|\dot\eta|$, we obtain
\[
|\widetilde U(\cdot,t)|_{H^s}^2
\lesssim e^{-\theta t}|\widetilde U_0|_{H^s}^2+
E_0^2\int_0^t e^{-\theta(t-\tau)}(1+\tau)^{-\f12}\,d\tau
\lesssim (1+t)^{-\f12}|\widetilde U_0|_{L^1\cap H^s}^2.
\]
For sufficiently small data this improves the smallness bound, so continuity and Proposition~\ref{loc_existence} give the $H^s$ estimate in \eqref{mainests} for all $t\geq0$.
\end{proof}

\section{Phase convergence}\label{sec:phaseconv}

Throughout this section, we restrict to the reduced Lax or undercompressive case, so that $k_-+k_+\geq n-1$, and assume ELC. Our objective is to strengthen orbital stability to phase-asymptotic orbital stability. Recalling \eqref{def:tildeG1lambda}--\eqref{K1lambda} and Proposition~\ref{extendlambdaGK}, set
\be\label{phres}
\psi(y):=\lim_{\lambda\to0}\lambda G^\eta_\lambda(y)=V_l\mathcal J_0(y),\qquad\text{where}\quad V_l=\lim_{\lambda\to0}\lambda K^\eta_\lambda.
\ee
With $N_F$ and $N_Q$ as in \eqref{def:NFQ}, we shall show that the phase $\eta(t)$ in \eqref{phaseDuhamel} converges as $t\to\infty$ to
\ba\label{phlimit}
\eta_\infty={}&\int_{-\infty}^\infty \psi(y)\widetilde U_0(y)\,dy\\
&+\int_0^\infty\int_{-\infty}^\infty \Big(\psi(y)N_Q(\widetilde U(y,s))-\psi'(y)\big(\dot\eta(s)\widetilde U(y,s)-N_F(\widetilde U(y,s))\big)\Big)\,dy\,ds,
\ea
where the double integral converges absolutely and is $\mathcal O(\eps^2)$. Here $\eps=|\widetilde U_0|_{L^1\cap H^s}$ is the norm of the initial perturbation in Theorem~\ref{main}. We shall also prove that in the reduced Lax case, the double integral vanishes and \eqref{phlimit} reduces to \eqref{phaseformula}.

\begin{lemma}\label{lem:phres}
For $y\ne0$, $G^\eta(t;y)\to\psi(y)$ as $t\to\infty$. Moreover, for some $C,c>0$ and all $t>0$,
\begin{align}
|\psi'(y)|+\left|\psi(y)\bp 0_{n\times r}\\ I_r\ep\right|&\leq Ce^{-c|y|},\label{phloc}\\
|\partial_y G^\eta_{\rm bf}(t;y)-\psi'(y)|+\left|\big(G^\eta_{\rm bf}(t;y)-\psi(y)\big)\bp 0_{n\times r}\\ I_r\ep\right|&\leq C\widetilde\Theta(y,t)+Ce^{-c(t+|y|)},\label{phrem}
\end{align}
where $\widetilde\Theta$ is as in Lemma~\ref{Glem}, with $M$ increased if necessary.
\end{lemma}

\begin{proof}
By Lemma~\ref{intG1lem}, $G^\eta(\cdot;y)$ has bounded variation on $[0,\infty)$ for each $y\ne0$ and hence admits a limit in $\RR^{1\times N}$ as $t\to\infty$. To identify this limit, we note that by \eqref{Getabound} the Laplace transform $\int_0^\infty e^{-\lambda t}G^\eta(t;y)\,dt$ is analytic in $\Re\lambda>0$. The resolvent kernel $G_\lambda^\eta(y)$ is also analytic in $\Re\lambda>0$ by Corollary~\ref{consistent-splitting}, \eqref{def:tildeG1lambda}--\eqref{K1lambda} and ELC. By \eqref{Greenkernel}, $\int_0^\infty e^{-\lambda t}G^\eta(t;y)\,dt$ coincides with $G_\lambda^\eta(y)$ for $\Re\lambda$ sufficiently large. By the identity theorem, the two functions coincide throughout the right half-plane. We then obtain that for real $\lambda>0$
\[
\lambda G_\lambda^\eta(y)=\lambda\int_0^\infty e^{-\lambda t}G^\eta(t;y)\,dt=\int_0^\infty e^{-\tilde t}G^\eta(\tilde t/\lambda;y)\,d\tilde t.
\]
For each $\tilde t>0$, $\tilde t/\lambda\to\infty$ as $\lambda\downarrow0$, and by \eqref{Getabound}, $|e^{-\tilde t}G^\eta(\tilde t/\lambda;y)|\leq Ce^{-\tilde t}$. Thus by \eqref{phres} and the dominated convergence theorem,
\[
\psi(y)=\lim_{\lambda\downarrow0}\lambda G_\lambda^\eta(y)=\int_0^\infty e^{-\tilde t}\lim_{\lambda\downarrow0}G^\eta(\tilde t/\lambda;y)\,d\tilde t=\lim_{t\to\infty}G^\eta(t;y).
\]

Recall the decompositions \eqref{decomlambdaG1ylambda} and \eqref{decomlambdaG1vlambda} used to prove \eqref{Geta_yestimate}--\eqref{Geta_vectorestimate}. Since $SY_{1,\lambda}$ in \eqref{SY_1} and $SV_{1,\lambda}$ in \eqref{SV_1} are analytic at zero, it follows from \eqref{phres} that
\[
\psi'(y)=\lim_{\lambda\to0}\lambda SY_{2,\lambda}(y),\qquad \psi(y)\bp 0_{n\times r}\\ I_r\ep=\lim_{\lambda\to0}\lambda SV_{2,\lambda}(y).
\]
Since $\mu_{r+j}^\pm(0)=0$ by \eqref{slow_modes}, the coefficient bounds for $SY_{2,\lambda}$ in \eqref{SY_2} and $SV_{2,\lambda}$ in \eqref{SV_2} yield \eqref{phloc} on both half-lines.

For \eqref{phrem}, we apply the contour estimates of Section~\ref{s:ptwisegreen} to the regular parts
\[
\partial_y G^\eta_\lambda(y)-\f{\psi'(y)}{\lambda},\qquad \Big(G^\eta_\lambda(y)-\f{\psi(y)}{\lambda}\Big)\bp 0_{n\times r}\\ I_r\ep.
\]
As in the estimate \eqref{G1testimate} for $G^\eta_{t,{\rm bf}}$, $SY_{1,\lambda}$ and $SV_{1,\lambda}$ contribute $\mathcal O(\widetilde\Theta(y,t))+\mathcal O(e^{-c(t+|y|)})$. On the segment $\{\Re\lambda=-\widetilde\delta,\ |\lambda|\leq\delta\}$, the same coefficient bounds and \eqref{phloc} show that the remaining terms are $\mathcal O(e^{-c|y|})$, since $|\Re\mu_{r+j}^\pm(\lambda)|\leq\nu/2$ for small $\delta$. Here $\nu$ denotes the spatial decay rate in \eqref{Geta_yestimate}--\eqref{Geta_vectorestimate}. Their contribution is $\mathcal O(e^{-c(t+|y|)})$, as is that of $\Gamma_{\rm mid}$ by consistent splitting. By \eqref{phloc}, the polar parts contribute their residues up to the same error, since shifting the low-frequency contour $\Gamma$ across zero to this segment yields $\f{1}{2\pi i}\int_\Gamma e^{\lambda t}\lambda^{-1}\,d\lambda=1+\mathcal O(e^{-\widetilde\delta t})$.
\end{proof}

\begin{proof}[Proof of Theorem~\ref{thm:phaseconv}]
In view of \eqref{phaseHFdecay}, it remains to determine the limits of the first three terms of $\eta(t)$ in \eqref{phaseDuhamel} as $t\to \infty$. By Lemma~\ref{lem:phres}, \eqref{Getabound} and dominated convergence, $\eta_{I1}(t)$ tends to the first term of \eqref{phlimit}.

We next show that $\eta_{I2}(t)+\eta_{I3}(t)$ tends to the double integral in \eqref{phlimit}. Recall that $f(y,s):=|\dot\eta(s)\widetilde U(y,s)-N_F(\widetilde U(y,s))|+|N_Q(\widetilde U(y,s))|$ and the first block of $N_Q$ vanishes. By \eqref{phloc}, the absolute value of the integrand of the double integral in \eqref{phlimit} is bounded by $Ce^{-c|y|}f(y,s)$. By \eqref{phaseSourceBounds},
\[
C\int_{-\infty}^\infty e^{-c|y|}\int_0^\infty f(y,s)\,ds\,dy\lesssim E_0^2\leq\eps^2.
\]
Thus the double integral in \eqref{phlimit} converges absolutely. In \eqref{phaseDuhamel}, replace $G^\eta_{\rm bf}(t-s;y)$ in $\eta_{I2}(t)$ by $\psi(y)$ and $\partial_y G^\eta_{\rm bf}(t-s;y)$ in $\eta_{I3}(t)$ by $\psi'(y)$. The resulting sum is precisely this double integral restricted to $0\leq s\leq t$. It therefore suffices to show that the error tends to zero as $t\to\infty$.

We estimate the error using \eqref{phrem}. By \eqref{phaseSourceBounds} with $p=\infty$, the exponential remainder contributes $\mathcal O(\eps^2(1+t)^{-1})$. To show that the contribution of $\widetilde\Theta$ tends to zero, we use the following \emph{outgoing characteristic localization estimate} proved in Appendix~\ref{app:outloc}. For every $\delta>0$ and $\sigma\in\{-,+\}$,
\be\label{outloc}
\sqrt{1+t}\sup_{\substack{x\in\RR_\sigma\\ |x-a_j^{*\sigma}t|\geq\delta t\ \text{for all }j\in\mathcal O_\sigma}}|\widetilde U(x,t)|\longrightarrow0\qquad\text{as }t\to\infty.
\ee
Recall from \eqref{astarorder} and Theorem~\ref{pointwiseintvGreen} that $\sigma a_j^{*\sigma}>0$ for $j\in\mathcal O_\sigma$, so the outgoing rays $x=a_j^{*\sigma}t$ lie in $\RR_\sigma$ for $t>0$. If $\mathcal O_\sigma$ is empty, the supremum is over the entire half-line.

 Setting $s=tr$, we compute
\[
\int_0^t\int_{-\infty}^\infty\widetilde\Theta(y,t-s)f(y,s)\,dy\,ds=\int_0^1t\int_{-\infty}^\infty\widetilde\Theta(y,t(1-r))f(y,tr)\,dy\,dr=:\int_0^1F_t(r)\,dr.
\]
By the definition of $\widetilde\Theta$ in Lemma~\ref{Glem}, $|\widetilde\Theta(\cdot,q)|_{L^2}\lesssim(1+q)^{-1/4}$. Applying Cauchy--Schwarz and \eqref{phaseSourceBounds} with $p=2$, we obtain
\[
0\leq F_t(r)\leq\f{C\eps^2t}{(1+t(1-r))^{\f14}(1+tr)^{\f34}}\leq\f{C\eps^2}{r^{\f34}(1-r)^{\f14}},\qquad 0<r<1.
\]
The right-hand side is integrable in $r$. By the dominated convergence theorem, it therefore suffices to show that $F_t(r)\to0$ as $t\to\infty$ for a.e. $r\in(0,1)$. For any nonzero speed $a$, write
\[
\theta_a(x,q)=(1+q)^{-\f12}e^{-(x-aq)^2/(M(1+q))}.
\]
Fix a source half-line $\RR_\sigma$ and an incoming speed $a=a_j^{*\sigma}$, $j\in\mathcal I_\sigma$. The corresponding Gaussian in $\widetilde\Theta(y,t-s)$ is bounded by $C\theta_a(-y,t-s)$. Its center $y=-a(t-s)$ meets an outgoing ray $y=\hat a s$, $\hat a=a_k^{*\sigma}$, $k\in\mathcal O_\sigma$, only when
\[
-a(1-r)=\hat a r,\qquad r=\f{a}{a-\hat a}\in(0,1),
\]
since $a$ and $\hat a$ have opposite signs.

Fix $r\in(0,1)$ distinct from these finitely many values. Since $f\geq0$, we may extend the integral to the whole line. Setting $y=y_t(z):=-at(1-r)+\sqrt{1+t(1-r)}\,z$, we obtain
\[
t\int_{\RR_\sigma}\theta_a(-y,t(1-r))f(y,tr)\,dy\leq\int_{-\infty}^\infty e^{-z^2/M}\,t f(y_t(z),tr)\,dz.
\]
For each fixed $z$, $y_t(z)/(tr)\to-a(1-r)/r\in\RR_\sigma$. Since this limit differs from every outgoing speed on $\RR_\sigma$, there exists $\delta=\delta(r)>0$ such that, for all sufficiently large $t$,
\[
y_t(z)\in\RR_\sigma,\qquad |y_t(z)-a_k^{*\sigma}tr|\geq\delta tr\qquad\text{for all }k\in\mathcal O_\sigma.
\]
Applying \eqref{outloc} at time $tr$ and using \eqref{phaseSourceBounds}, we obtain
\[
t f(y_t(z),tr)\lesssim\f{\eps}{r}\sqrt{1+tr}\,|\widetilde U(y_t(z),tr)|\longrightarrow0.
\]
For each such $r$, the integrand is bounded by $C\eps^2e^{-z^2/M}/r$ by \eqref{phaseSourceBounds} with $p=\infty$. Thus the integral tends to zero by dominated convergence in $z$. Summing over the finitely many incoming modes on both half-lines, we conclude that $F_t(r)\to0$ as $t\to\infty$ for almost every $r\in(0,1)$. By dominated convergence in $r$,
\[
\int_0^t\int_{-\infty}^\infty\widetilde\Theta(y,t-s)f(y,s)\,dy\,ds=\int_0^1 F_t(r)\,dr\longrightarrow0.
\]
Hence $\eta_{I2}(t)+\eta_{I3}(t)$ tends to the double integral in \eqref{phlimit}, completing the proof that $\eta(t)\to\eta_\infty$.

It remains to derive the mass formula \eqref{phaseformula} in the reduced Lax case. We shall show that $\psi$ is then constant and acts only on the conserved variables. To determine this constant, we first establish the normalization
\be\label{phnorm}
V_l[\bar U]_0+\int_{-\infty}^\infty\psi(y)\bar U_y(y)\,dy=-1,
\ee
which holds for both reduced Lax and reduced undercompressive shocks.

Recall from Remark~\ref{remark_good_unknowns_eigenfunction} that $(\bar U_y,-1)$ is the translational eigenfunction at $\lambda=0$. For each real $\lambda>0$, we determine the sources for which the same pair solves the inhomogeneous resolvent equations \eqref{lineareqgoodLP}. Substituting $(\check W,\check\eta)=(\bar U_y,-1)$ and using \eqref{def:mathcalA}, we find
\[
\begin{aligned}
W_0+\check{\calN}_{\rm int}&=\lambda\bar U_y+(A\bar U_y)_y-E\bar U_y=\lambda\bar U_y,\qquad y\gtrless0,\\
\check{\calN}_{\rm bd}&=-[Q(\bar U)-\lambda\bar U]_0+[A\bar U_y]_0=\lambda[\bar U]_0.
\end{aligned}
\]
By ELC this pair is the unique bounded solution for these sources. Thus the phase component in \eqref{resolventsol}(ii) satisfies
\[
-1=\lambda K_\lambda^\eta[\bar U]_0+\int_{-\infty}^\infty\lambda G_\lambda^\eta(y)\bar U_y(y)\,dy.
\]
By \eqref{Getabound} and the Laplace transform identity in the proof of Lemma~\ref{lem:phres},
\[
|\lambda G_\lambda^\eta(y)|\leq\lambda\int_0^\infty e^{-\lambda t}|G^\eta(t;y)|\,dt\leq C.
\]
Since $\bar U_y$ is integrable by \eqref{asymptotic_constant}, we may let $\lambda\downarrow0$ by dominated convergence to obtain \eqref{phnorm} from \eqref{phres}.

We next relate $\psi$ on each half-line to its trace $V_l$. Take $(\check W,\check\eta)=(W,0)$ with $W\in C_c^\infty(\RR_*;\RR^N)$. The interior source is now $\lambda W+(AW)_y-EW$, and the boundary source vanishes since $W$ vanishes near $y=0$. Multiplying \eqref{resolventsol}(ii) by $\lambda$, we obtain
\[
0=\int_{-\infty}^\infty\lambda G_\lambda^\eta(y)\big(\lambda W+(AW)_y-EW\big)(y)\,dy.
\]
Letting $\lambda\downarrow0$ as above and integrating by parts, we find
\[
0=\int_{-\infty}^\infty\psi\big((AW)_y-EW\big)\,dy=-\int_{-\infty}^\infty(\psi'A+\psi E)W\,dy.
\]
Since $W$ is arbitrary, $\psi'A=-\psi E$ on each half-line. Taking residues in the trace identity $G_\lambda^\eta(0^\pm)=K_\lambda^\eta$, we obtain the initial value problems
\[
\psi'=-\psi EA^{-1},\qquad y\gtrless0,\qquad \psi(0^\pm)=V_l.
\]
Write $\pi_u=(I_n\ \ 0)$. Since $\pi_u E=0$ by \eqref{e:E-block}, any constant row of the form $\ell\pi_u$ satisfies the differential equation. Hence, if $V_l$ has this form, uniqueness on each half-line implies $\psi(y)\equiv V_l$.

Suppose now that the shock is of reduced Lax type. By Section~\ref{s:class}, $k_-+k_+=n-1$. The reduced Lopatinsky determinant $\delta$ in \eqref{ELderiv} is, up to a nonzero factor, the determinant formed by $[u]_\infty:=u_+-u_-$ and the $n-1$ outgoing reduced eigenvectors. Since $\Delta'(0)=\gamma\delta\ne0$ by ELC, these vectors form a basis of $\RR^n$. Thus there is a unique row vector $\ell_{\rm sh}$ satisfying
\be\label{lshchar}
\ell_{\rm sh}[u]_\infty=1,\qquad \ell_{\rm sh}r_j^{*\sigma}=0,\qquad j\in\mathcal O_\sigma,\quad\sigma\in\{-,+\}.
\ee

We show that $V_l$ is a multiple of $\ell_{\rm sh}\pi_u$ by identifying the left kernel of $M(0)$. By \eqref{K1lambda} and \eqref{phres},
\[
K_\lambda^\eta M(\lambda)=(1\ \ 0_{1\times(N-1)}),\qquad V_l M(0)=\lim_{\lambda\to0}\lambda K_\lambda^\eta M(\lambda)=0.
\]
As noted in the proof of Lemma~\ref{GKanalytic}, $M(0)$ has rank $N-1$. Its left kernel is therefore one-dimensional, so it suffices to show that $\ell_{\rm sh}\pi_u M(0)=0$.

The first column in \eqref{concise_notations} is $[Q(\bar U)]_0$, whose upper block vanishes by \eqref{e:FQ-block}. In the basis \eqref{correspondence}, each column of $S_\pm(0)$ is the trace $A(0^\pm)W(0^\pm)$ of a mode satisfying $(AW)_y=EW$. By \eqref{e:E-block},
\[
(\pi_u AW)_y=\pi_u EW=0,\qquad
\pi_u A(0^\pm)W(0^\pm)=\lim_{y\to\pm\infty}\pi_u A(y)W(y).
\]
For a fast mode the limit is zero by exponential decay. For an outgoing slow mode $j\in\mathcal O_\pm$, we have $W(y)\to V_{r+j}^\pm(0)$ as $y\to\pm\infty$ by Lemma~\ref{conjugation_lemma} and \eqref{slow_modes}. Thus the limit is
\[
\pi_u A_\pm V_{r+j}^\pm(0)
=(A_{11,\pm}-A_{12,\pm}E_{22,\pm}^{-1}E_{21,\pm})r_j^{*\pm}
=f_u^*(u_\pm)r_j^{*\pm}=a_j^{*\pm}r_j^{*\pm},
\]
where we used the formula for $f_u^*(u_\pm)$ in the proof of Lemma~\ref{low_dispersion}. Thus \eqref{lshchar} implies $\ell_{\rm sh}\pi_u S_\pm(0)=0$, as claimed.

Consequently, $V_l=b\ell_{\rm sh}\pi_u$ for some scalar $b$, and $\psi\equiv V_l$ follows. Adding the subshock jump to the increments of $\bar u$ on the two half-lines, we obtain
\[
[\bar u]_0+\int_{-\infty}^\infty\bar u_y(y)\,dy
=[\bar u]_0+\bar u(0^-)-u_-+u_+-\bar u(0^+)=[u]_\infty.
\]
Thus the normalization \eqref{phnorm} and \eqref{lshchar} yield
\[
-1=b\ell_{\rm sh}\Big([\bar u]_0+\int_{-\infty}^\infty\bar u_y(y)\,dy\Big)=b\ell_{\rm sh}[u]_\infty=b.
\]
Hence $\psi\equiv-\ell_{\rm sh}\pi_u$ and $\psi'=0$. Moreover, $\psi N_Q=0$ since $\pi_u N_Q=0$. The double integral in \eqref{phlimit} therefore vanishes, leaving
\[
\eta_\infty=-\ell_{\rm sh}\int_{-\infty}^\infty\tilde u_0(y)\,dy,
\]
as asserted in \eqref{phaseformula}.
\end{proof}

\begin{remark}\label{rmk:hydphase}
Theorem~\ref{thm:phaseconv} applies to the discontinuous hydraulic shock profiles of the Saint Venant equations considered in \cite[Theorem~1.2]{YZ}, for which spectral stability was established in \cite{SYZ}. The associated equilibrium shock connects water heights $H_L>H_R>0$ and is of Lax type for the scalar conservation law $h_t+(h^{3/2})_x=0$. Thus \eqref{lshchar} reduces to $\ell_{\rm sh}(H_R-H_L)=1$. Writing $\tilde h_0$ for the initial perturbation of the water height, we obtain from \eqref{phaseformula}
\[
\eta_\infty=\f{1}{H_L-H_R}\int_{-\infty}^\infty\tilde h_0(x)\,dx.
\]
Here the shock location in the original coordinates is $ct+\eta(t)$, whereas the convention in \cite{YZ} is $ct-\eta(t)$.
\end{remark}

\begin{remark}
For reduced undercompressive shocks, the mass formula \eqref{phaseformula} continues to hold in the degenerate case that the outgoing reduced eigenvectors do not span $\RR^n$. Indeed, by the calculation of $\pi_u S_\pm(0)$ in the proof of Theorem~\ref{thm:phaseconv},
\[
(\ell,0)M(0)=0\quad\Longleftrightarrow\quad \ell r_j^{*\sigma}=0\quad\text{for all }j\in\mathcal O_\sigma,\quad \sigma\in\{-,+\}.
\]
Since the left kernel of $M(0)$ is one-dimensional, $V_l$ must then be of the form $(\ell,0)$. Hence $\psi\equiv V_l$, and \eqref{phnorm} yields $\ell[u]_\infty=-1$. Thus \eqref{phaseformula} holds with $\ell_{\rm sh}=-\ell$. See \cite{LZ95b} for similar considerations in the viscous case.

Conversely, in the generic case that the outgoing reduced eigenvectors span $\RR^n$, the last $r$ components of $V_l$ cannot all vanish, since $V_l=0$ would imply $\psi\equiv0$, contradicting \eqref{phnorm}. Since $\psi(0^\pm)=V_l$, we may choose $h\in C_c^\infty(\RR_*;\RR^r)$ such that
\[
\int_{-\infty}^\infty\psi(y)\bp 0\\ h(y)\ep\,dy=1.
\]
Taking $\tilde u_0=0$ and $\tilde v_0=\alpha h$, we obtain an initial perturbation with zero relative $u$-mass for which, by \eqref{phlimit}, $\eta_\infty=\alpha+\mathcal O(\alpha^2)\ne0$ for all sufficiently small nonzero $\alpha$.
\end{remark}

\appendix

\section{Low- and mid-frequencies: method of steepest-descent}
\label{appendix:steepest_descent}
We use the dissipative curve $\lambda_{{\rm diss},\theta}$ fixed in \eqref{dissipative_curve}. Throughout this section, $\delta>0$ is the low-frequency radius chosen above, $\Omega\subset\CC$ is a neighborhood of $\overline{B(0,\delta)}$, and $\widetilde F:\Omega\to\CC$ is holomorphic, real-valued on $\Omega\cap\RR$, and satisfies $\widetilde F(\lambda)=\mathcal O(\lambda^3)$ at the origin. Thus, for some $\underline F>0$,
\[
|\widetilde F(\lambda)|\leq \underline F|\lambda|^3,\qquad \lambda\in\overline{B(0,\delta)}.
\]
For $t,p>0$ and $q\in\RR$, set
\[
F(\lambda;t,p,q):=tpF_1(\lambda;q),\qquad F_1(\lambda;q):=-2q\lambda+\lambda^2+\widetilde F(\lambda),
\]
and write $F_{1r}(\lambda_r,\lambda_i,q):=\Re F_1(\lambda_r+i\lambda_i;q)$. We first construct the contours for small $|q|$ and then record the resulting integral bounds.

\begin{lemma}\label{Morse:lemma_gen}
There exist $0<\delta_0<\delta$, $0<2\delta_1<\min\{1,\delta_0\}$, and $\varepsilon_0>0$ such that the following hold for $|q|\leq\varepsilon_0$.
\begin{enumerate}
\item[(i)] \emph{Saddle point and Morse coordinate.} The function $F_{1r}(\cdot,\cdot,q)$ has a unique nondegenerate saddle point $(\lambda_*(q),0)$ in $B((0,0),\delta_0)$, where $q\mapsto \lambda_*(q)$ is real-analytic and $\lambda_*(q)=q+\mathcal O(q^2)$. Moreover,
\be\label{saddleF1}
F_1(\lambda_*(q);q)=-q^2+\mathcal O(|q|^3)\leq-\f{q^2}{2},\qquad 1<\partial_\lambda^2F_1(\lambda_*(q);q)=2+\mathcal O(|q|)<3.
\ee
There is a function $(\lambda,q)\mapsto z_q(\lambda)$, real-analytic in $(\Re\lambda,\Im\lambda,q)$ and holomorphic in $\lambda$, such that, setting $\mathcal U_q:=z_q(B(0,\delta_0))$, the map $z_q:B(0,\delta_0)\longrightarrow\mathcal U_q$ is biholomorphic for each $|q|\leq\varepsilon_0$, and
\be\label{Morse-coordinate}
F_1(\lambda;q)=F_1(\lambda_*(q);q)+z_q(\lambda)^2,\qquad z_q(\overline\lambda)=\overline{z_q(\lambda)}.
\ee
\item[(ii)] \emph{Integration contour.} For each $|q|\leq\varepsilon_0$, we can choose a contour $\Gamma_q\subset\overline{B(0,\delta)}$ with the following components
\[
\Gamma_q=\Gamma_{{\rm diss},q}^-\cup\Gamma_{{\rm level},q}^-\cup\Gamma_{{\rm sd},q}\cup\Gamma_{{\rm level},q}^+\cup\Gamma_{{\rm diss},q}^+.
\]

The steepest-descent portion $\Gamma_{{\rm sd},q}\subset B(0,\delta_0)$ is parametrized by
\[
\lambda_{{\rm sd},q}(\tau):=\lambda_*(q)+x_{\rm sd}(\tau,q)+i\tau,\qquad |\tau|\leq\delta_1,
\]
where $x_{\rm sd}$ is jointly real-analytic and satisfies $x_{\rm sd}(0,q)=0$ and $x_{\rm sd}(-\tau,q)=x_{\rm sd}(\tau,q)$. Along this portion, $\Im F_1=0$, $\Re F_1$ decreases most rapidly away from the saddle point, and 
\ba\label{F_1_expansion_on_steepest_descent}
F_1(\lambda_{{\rm sd},q}(\tau);q)-F_1(\lambda_*(q);q)=-\tau^2\left(\f12\partial_\lambda^2F_1(\lambda_*(q);q)+\tilde F_1(\tau;q)\right),
\ea
where $\tilde F_1$ is jointly real-analytic and even in $\tau$ with $\tilde F_1(\tau;q)=\mathcal O(\tau^2)$.

There is a positive real-analytic function $\tau_{\rm diss}(q)$ such that, for $\sigma\in\{+,-\}$, the $\Re F_1$-level portion $\Gamma_{{\rm level},q}^\sigma\subset B(0,\delta_0)$ joins $\lambda_{{\rm sd},q}(\sigma\delta_1)$ to $\lambda_{{\rm diss},\theta}(\sigma\tau_{\rm diss}(q))$. For some $l_{\rm level},\tau_{\min}>0$, the following bounds hold uniformly for $|q|\leq\varepsilon_0$:
\[
|\Gamma_{{\rm level},q}^\sigma|\leq l_{\rm level},\qquad\tau_{\rm diss}(q)\geq\tau_{\min},\qquad\Re F_1(\lambda;q)\leq-\f{\delta_1^2}{2}\quad\text{on} \quad\Gamma_{{\rm level},q}^\sigma.
\]

Let $\tau_\delta>0$ be the unique positive solution of $|\lambda_{{\rm diss},\theta}(\tau_\delta)|=\delta$. For $\sigma\in\{+,-\}$, the dissipative portion $\Gamma_{{\rm diss},q}^\sigma\subset \overline{B(0,\delta)}$ is defined by
\[
\Gamma_{{\rm diss},q}^\sigma:=\{\lambda_{{\rm diss},\theta}(\tau):\sigma\tau\in[\tau_{\rm diss}(q),\tau_\delta]\},
\]
and meets $\partial B(0,\delta)$ only at $\lambda_{{\rm diss},\theta}(\sigma\tau_\delta)$.

\item[(iii)] \emph{Integral estimates.} Suppose that $M$ is analytic near $\overline{B(0,\delta)}$ and $\sup_{|\lambda|\leq\delta}|\partial_\lambda^kM(\lambda)|\leq\underline M$ for $0\leq k\leq2$. Then, uniformly for $|q|\leq\varepsilon_0$, $t,p>0$, and $\sigma\in\{+,-\}$,
\ba\label{contour_estimates:small_q}
\left|\int_{\Gamma_{{\rm sd},q}}e^F M\,d\lambda\right|&\leq Ce^{-\f12 tpq^2}\left(|M(\lambda_*(q))|(tp)^{-\f12}+\underline M(tp)^{-\f32}\right),\\
\left|\int_{\Gamma_{{\rm level},q}^\sigma}e^F M\,d\lambda\right|&\leq l_{\rm level}\underline M e^{-\f12 tp\delta_1^2},\\
\left|\int_{\Gamma_{{\rm diss},q}^\sigma}e^F M\,d\lambda\right|&\leq2(1+2\theta\delta)\tau_\delta\underline M\exp\left(\max_{\tau\in[\tau_{\min},\tau_\delta]}\Re F(\lambda_{{\rm diss},\theta}(\tau);t,p,q)\right).
\ea
If $M(0)=0$, then
\ba\label{contour_estimates:steepest_descent_lambda}
\left|\int_{\Gamma_{{\rm sd},q}}e^F M\,d\lambda\right|\leq C\underline M e^{-\f14 tpq^2}\left((tp)^{-1}+(tp)^{-\f32}\right).
\ea
\end{enumerate}
\end{lemma}

\begin{proof}
We first construct the saddle point and analytic Morse coordinate locally, then choose $\delta_0$, $\delta_1$, and $\varepsilon_0$ in that order.

(i) Since $\partial_\lambda F_1(\lambda;q)=-2q+2\lambda+\mathcal O(\lambda^2)$, applying the analytic implicit function theorem at $(\lambda,q)=(0,0)$ gives a unique real-analytic critical point $\lambda_*(q)=q+\mathcal O(q^2)$. Substitution yields
\[
F_1(\lambda_*(q);q)=-q^2+\mathcal O(|q|^3),\qquad\partial_\lambda^2F_1(\lambda_*(q);q)=2+\mathcal O(|q|).
\]
Since $F_1$ is real on the real axis and by the Cauchy--Riemann equations, we find that the Hessian of $F_{1r}$ at $(\lambda_*(q),0)$ has opposite eigenvalues $\pm\partial_\lambda^2F_1(\lambda_*(q);q)$. Thus the critical point is a nondegenerate saddle point, and \eqref{saddleF1} follows from choosing $\varepsilon_0>0$ sufficiently small. 

By analytic factorization at the critical point,
\[
F_1(\lambda;q)-F_1(\lambda_*(q);q)=(\lambda-\lambda_*(q))^2g(\lambda,q),
\]
where $g$ is jointly analytic and $g(\lambda_*(q),q) =\f12\partial_\lambda^2F_1(\lambda_*(q);q)>\f12>0$. Choosing the analytic square root of $g$ that is positive on the real axis and defining $z_q(\lambda):=(\lambda-\lambda_*(q))\sqrt{g(\lambda,q)}$ yields \eqref{Morse-coordinate}. Since $z_0(0)=0$ and $\partial_\lambda z_0(0)=1$, we can solve $z_q(\lambda)-z=0$ near $(\lambda,z,q)=(0,0,0)$ for $\lambda$ as a jointly analytic function of $(z,q)$ by the analytic implicit function theorem. Thus, choosing $0<\delta_0<\delta$ and $\varepsilon_0>0$ sufficiently small, the map $z_q:B(0,\delta_0)\to\mathcal U_q:=z_q(B(0,\delta_0))$ is biholomorphic for all $|q|\leq \varepsilon_0$.

(ii) Writing $z_q=z_1+iz_2$ and taking the real part of the first identity in \eqref{Morse-coordinate} yields
\[
F_{1r}(\lambda_r,\lambda_i,q)=F_1(\lambda_*(q);q)+z_1^2-z_2^2.
\]
The steepest-descent contour is the inverse image of the $z_2$-axis, equivalently $z_1=0$. To parametrize it by $\tau=\Im\lambda$, set $\Phi(x,\tau,q):=\Re z_q(\lambda_*(q)+x+i\tau)$. Since $\Phi(0,0,q)=0$ and $\partial_x\Phi(0,0,q)=\sqrt{g(\lambda_*(q),q)}>0$, it follows that there exists a jointly real-analytic function $x_{\rm sd}(\tau,q)$ satisfying $\Phi(x_{\rm sd}(\tau,q),\tau,q)=0$ and $x_{\rm sd}(0,q)=0$. Conjugation symmetry and uniqueness imply $x_{\rm sd}(-\tau,q)=x_{\rm sd}(\tau,q)$. Hence $\lambda_{{\rm sd},q}(\tau)=\lambda_*(q)+x_{\rm sd}(\tau,q)+i\tau$ lies on the steepest-descent contour and satisfies $\Im F_1(\lambda_{{\rm sd},q}(\tau);q)=0$. Since $x_{\rm sd}(\tau,q)=\mathcal O(\tau^2)$, Taylor expansion at $\lambda_*(q)$ gives \eqref{F_1_expansion_on_steepest_descent}, where $\tilde F_1$ is jointly real-analytic, even in $\tau$, and $\mathcal O(\tau^2)$. By continuity, we can choose $\delta_1$ and $\varepsilon_0$ sufficiently small such that the steepest-descent contour lies in $B(0,\delta_0)$ for all $|\tau|\leq \delta_1$ and $|q|\leq\varepsilon_0$.

We connect the endpoints of the steepest-descent contour to the dissipative curve along level sets of $F_{1r}$. By \eqref{Morse-coordinate}, \eqref{saddleF1}, and \eqref{F_1_expansion_on_steepest_descent}, the level set through both endpoints has the following equation in Morse coordinates
\[
z_1^2-z_2^2=F_1(\lambda_{{\rm sd},q}(\delta_1);q)-F_1(\lambda_*(q);q)=-\delta_1^2\left(\f12\partial_\lambda^2F_1(\lambda_*(q);q)+\tilde F_1(\delta_1;q)\right)<0,
\]
after shrinking $\delta_1$ and $\varepsilon_0$ if necessary. The upper and lower endpoints lie on the respective branches of this hyperbola. The intersections with the dissipative curve are determined by
\[
H(\tau,q,\delta_1):=\Re F_1(\lambda_{{\rm diss},\theta}(\tau);q)-F_1(\lambda_{{\rm sd},q}(\delta_1);q)=0.
\]
The function $H$ is jointly real-analytic. Since $\lambda_{{\rm diss},\theta}(-\tau)=\overline{\lambda_{{\rm diss},\theta}(\tau)}$ and $F_1(\overline\lambda;q)=\overline{F_1(\lambda;q)}$ for real $q$, the function $H(\tau,q,\delta_1)$ is even in $\tau$ for each fixed $(q,\delta_1)$. Thus it suffices to consider the intersection with the upper half of the dissipative curve. From $z_0(0)=0$, $\partial_\lambda z_0(0)=1$, and the conjugation symmetry, we obtain
\[
\Re z_q(\lambda_{{\rm diss},\theta}(\tau))=-q+\mathcal O(q^2+\tau^2),\quad\Im z_q(\lambda_{{\rm diss},\theta}(\tau))=\tau+\mathcal O(|q|\tau+\tau^3).
\]
Joint real analyticity and parity justify differentiation of these expansions, giving
\[
\partial_\tau H(\tau,q,\delta_1)=-2\tau+\mathcal O(|q|\tau+\tau^3).
\]
Thus $\partial_\tau H<0$ for sufficiently small $|q|$ and $\tau>0$.

At $q=0$, the steepest-descent expansion and the dissipative-curve parametrization give
\[
H(\tau,0,\delta_1)=-\tau^2+\delta_1^2+\mathcal O(\tau^4+\delta_1^4).
\]
Hence $H(0,0,\delta_1)>0$ and $H(2\delta_1,0,\delta_1)<0$ for sufficiently small $\delta_1$. There is a unique $\tau_0\in(0,2\delta_1)$ such that
\[
H(\tau_0,0,\delta_1)=0,\qquad\partial_\tau H(\tau_0,0,\delta_1)\neq0.
\]
With $\delta_1$ fixed, applying the real-analytic implicit function theorem yields a positive real-analytic function $\tau_{\rm diss}(q)$ satisfying $H(\tau_{\rm diss}(q),q,\delta_1)=0$ for sufficiently small $|q|$. The dependence on the fixed $\delta_1$ is suppressed in the notation. By symmetry, the lower intersection occurs at $-\tau_{\rm diss}(q)$.

Since $\tau_0\in (0,2\delta_1)$, we choose $\varepsilon_0>0$ sufficiently small that 
\[
\tau_{\min}:=\min_{|q|\leq\varepsilon_0}\tau_{\rm diss}(q)>0.
\]
At $q=0$, both intersection points and the connecting hyperbola arcs approach the origin as $\delta_1\to0$. Thus $\delta_1$ may be chosen sufficiently small that the inverse images of these arcs under $z_0$ lie in a compact subset of $B(0,\delta_0)$. By continuity, the corresponding level portions $\Gamma_{{\rm level},q}^\pm$ remain in $B(0,\delta_0)$ for $|q|\leq\varepsilon_0$, after decreasing $\varepsilon_0$ if necessary.

To estimate their lengths, write the corresponding hyperbola branches as
\[
z_2=\pm\sqrt{z_1^2-C},\qquad C=F_1(\lambda_{{\rm sd},q}(\delta_1);q)-F_1(\lambda_*(q);q)<0.
\]
Since $|dz_2/dz_1|\leq1$, the lengths of the relevant arcs in the $z$-plane are uniformly bounded. The inverse coordinate has uniformly bounded derivative on the common compact neighborhood, yielding $|\Gamma_{{\rm level},q}^\pm|\leq l_{\rm level}$.

Since $\Re F_1(\cdot;q)$ is constant on $\Gamma_{{\rm level},q}^\pm$, by \eqref{F_1_expansion_on_steepest_descent} and  \eqref{saddleF1}, we can choose $\delta_1$ and $\varepsilon_0$ sufficiently small such that
\[
\Re F_1(\lambda;q)=F_1(\lambda_*(q);q)-\delta_1^2\left(\f12\partial_\lambda^2F_1(\lambda_*(q);q)+\tilde F_1(\delta_1;q)\right)\leq-\f12\delta_1^2,\qquad \lambda\in\Gamma_{{\rm level},q}^\pm.
\]

Finally, the existence of $\tau_\delta$ follows from the fact that $|\lambda_{{\rm diss},\theta}(\tau)|$ is strictly increasing in $|\tau|$.

(iii)  The second estimate in \eqref{contour_estimates:small_q}  follows immediately from the estimate for $\Re F_1(\lambda;q)$ above. For the dissipative portions, $|\lambda_{{\rm diss},\theta}'(\tau)|\leq1+2\theta\delta$ for $|\tau|\leq\tau_\delta$. Their lengths are therefore bounded by $2(1+2\theta\delta)\tau_\delta$. Since $\Re F_1$ is even along the dissipative curve, the third estimate in \eqref{contour_estimates:small_q} follows.

For the steepest-descent contribution, parametrize $\Gamma_{{\rm sd},q}$ by $\lambda_{{\rm sd},q}(\tau)$ and use \eqref{F_1_expansion_on_steepest_descent}. The change of variables
\[
s=\tau\sqrt{\f12\partial_\lambda^2F_1(\lambda_*(q);q)+\tilde F_1(\tau;q)}
\]
is odd and real-analytic, with derivative bounded above and below by positive constants uniformly for $|\tau|\leq\delta_1$ and $|q|\leq\varepsilon_0$. It transforms the exponent into $-tp s^2$. Writing $\tau=\tau(s,q)$ for its inverse, the integral becomes
\[
e^{tpF_1(\lambda_*(q);q)}\int_{-s_1}^{s_1}e^{-tp s^2}A(s,q)\,ds,
\]
where $s_1=s(\delta_1,q)>0$ and
\[
A(s,q):=M(\lambda_{{\rm sd},q}(\tau(s,q)))\partial_\tau\lambda_{{\rm sd},q}(\tau(s,q))\partial_s\tau(s,q).
\]
By analyticity and the uniform bounds on $M$ and the coordinate changes,
\[
|\partial_s^k A(s,q)|\leq C\underline M,\qquad k=0,1,2,
\]
and
\[
|A(0,q)|=\f{|M(\lambda_*(q))|}{\sqrt{\frac{1}{2}\partial_\lambda^2F_1(\lambda_*(q);q)}}\leq C|M(\lambda_*(q))|.
\]
Expand $A(s,q)$ as $A(s,q)=A(0,q)+s\partial_sA(0,q) +\mathcal O(\underline M s^2)$. The linear term integrates to zero by symmetry. Using
\[
\int_{-\infty}^\infty e^{-tp s^2}\,ds=\sqrt{\f{\pi}{tp}},\qquad\int_{-\infty}^\infty s^2e^{-tp s^2}\,ds=\f{\sqrt\pi}{2(tp)^{\f32}},
\]
 we obtain directly
\[
\left|\int_{-s_1}^{s_1}e^{-tp s^2}A(s,q)\,ds\right|\leq C\left(\f{|M(\lambda_*(q))|}{\sqrt{tp}}+\f{\underline M}{(tp)^{\f32}}\right).
\]
This estimate holds for all $tp>0$ and requires no separate Gaussian-tail estimate. Combining it with $F_1(\lambda_*(q);q)\leq-q^2/2$ proves the first estimate in \eqref{contour_estimates:small_q}.

If $M(0)=0$, we deduce from the mean-value estimate and $\lambda_*(q)=q+\mathcal O(q^2)$ that $|M(\lambda_*(q))|\leq C\underline M|q|$. The preceding bound therefore yields
\[
\left|\int_{\Gamma_{{\rm sd},q}}e^F M\,d\lambda\right|\leq C\underline M e^{-\f12 tpq^2}\left(\f{|q|}{\sqrt{tp}}+\f{1}{(tp)^{\f32}}\right).
\]
Finally, since
\[
\f{|q|}{\sqrt{tp}}e^{-\f12 tpq^2}\leq \f{C}{tp}e^{-\f14 tpq^2},
\]
\eqref{contour_estimates:steepest_descent_lambda} follows.
\end{proof}

For noncritical $q$, it suffices to join short vertical or rectangular segments to the dissipative curve.
\begin{lemma}\label{lemma:large_q_estimates}
Let $q_{\max}>0$ satisfy $\theta\leq(8q_{\max})^{-1}$ for the fixed $\theta$ in \eqref{dissipative_curve}. There is $D>2$ such that, for all sufficiently small $\varepsilon_0\in(0,\min\{\delta/2,q_{\max}\})$, the following hold with $\tau_\delta>0$ determined by $|\lambda_{{\rm diss},\theta}(\tau_\delta)|=\delta$ and $\rho:=\varepsilon_0/D$.
\begin{enumerate}
\item[(i)] \emph{Positive $q$.} For $q\in[\varepsilon_0,q_{\max}]$, set
\[
\Gamma_1:=\{\rho+i\tau:|\tau|\leq\rho\},\qquad\Gamma_2^\sigma:=\{s+i\sigma\rho:\Re\lambda_{{\rm diss},\theta}(\rho)\leq s\leq\rho\},\qquad \sigma\in\{+,-\},
\]
and $\Gamma_{{\rm diss},>}^\sigma:=\{\lambda_{{\rm diss},\theta}(\tau):\sigma\tau\in[\rho,\tau_\delta]\}$. The contour
\[
\Gamma_>:=\Gamma_{{\rm diss},>}^-\cup\Gamma_2^-\cup\Gamma_1\cup\Gamma_2^+\cup\Gamma_{{\rm diss},>}^+
\]
lies in $\overline{B(0,\delta)}$ and meets its boundary only at $\lambda_{{\rm diss},\theta}(\pm\tau_\delta)$. On $\Gamma_2^-\cup\Gamma_1\cup\Gamma_2^+$, one has $\Re F_1(\lambda;q)\leq-\rho^2/2$.
\item[(ii)] \emph{Negative $q$.} For $q\leq-\varepsilon_0$, set
\[
\Gamma_3:=\{\Re\lambda_{{\rm diss},\theta}(\rho)+i\tau:|\tau|\leq\rho\},\qquad\Gamma_{{\rm diss},<}^\sigma:=\Gamma_{{\rm diss},>}^\sigma,\qquad \sigma\in\{+,-\}.
\]
The contour $\Gamma_<:=\Gamma_{{\rm diss},<}^-\cup\Gamma_3\cup\Gamma_{{\rm diss},<}^+$ lies in $\overline{B(0,\delta)}$ and meets its boundary only at $\lambda_{{\rm diss},\theta}(\pm\tau_\delta)$. On $\Gamma_3$, one has $\Re F_1(\lambda;q)\leq q\theta\rho^2$.
\item[(iii)] \emph{Integral estimates.} Suppose that $M$ is analytic near $\overline{B(0,\delta)}$ and $\sup_{|\lambda|\leq\delta}|M(\lambda)|\leq\underline M$. Uniformly for $t,p>0$ and $q\in[\varepsilon_0,q_{\max}]$,
\ba\label{integralgammag}
\left|\int_{\Gamma_>}e^{F(\lambda;t,p,q)}M(\lambda)\,d\lambda\right|&\leq C\underline M\left(e^{-\frac{1}{2}tp\rho^2}+\exp\Big(\max_{\tau\in[\rho,\tau_\delta]}\Re F(\lambda_{{\rm diss},\theta}(\tau);t,p,q)\Big)\right).
\ea
For $q\leq-\varepsilon_0$, uniformly in $t,p>0$,
\ba\label{integralgammal}
\left|\int_{\Gamma_<}e^{F(\lambda;t,p,q)}M(\lambda)\,d\lambda\right|&\leq C\underline M\left(e^{tpq\theta\rho^2}+\exp\Big(\max_{\tau\in[\rho,\tau_\delta]}\Re F(\lambda_{{\rm diss},\theta}(\tau);t,p,q)\Big)\right).
\ea
\end{enumerate}
\end{lemma}
\begin{proof}
Choose $D>\max\{2,4\sqrt2\,\underline F/\theta\}$, and then choose $\varepsilon_0$ small. In particular, we may assume $\theta\rho<1$ and $\sqrt2\rho<\delta$. All central portions then lie in $B(0,\delta)$, while the monotonicity of $|\lambda_{{\rm diss},\theta}(\tau)|$ in $|\tau|$ makes the dissipative portions lie in $\overline{B(0,\delta)}$, with equality only at their outer endpoints. On the central portions, $|\lambda|\leq\sqrt2\rho$ and hence $|\widetilde F(\lambda)|\leq2\sqrt2\,\underline F\rho^3$.

(i) On $\Gamma_1$, $q\geq D\rho$ gives
\[
\Re F_1(\lambda;q)\leq-2D\rho^2+\rho^2+2\sqrt2\,\underline F\rho^3\leq-\f12\rho^2.
\]
On $\Gamma_2^\sigma$, write $\lambda=s+\sigma i\rho$. For $s\geq0$, we have $s\leq\rho<q$, so $-2qs+s^2\leq0$. For $s<0$, $|s|\leq\theta\rho^2$ and
\[
-2qs+s^2\leq2\theta q_{\max}\rho^2+\theta^2\rho^4\leq\f14\rho^2+\theta^2\rho^4.
\]
In both cases, the term $-\rho^2$ from $\lambda^2$ absorbs the cubic remainder and yields $\Re F_1\leq-\rho^2/2$ for small $\varepsilon_0$.

(ii) Put $s_0:=\Re\lambda_{{\rm diss},\theta}(\rho)=-\theta\rho^2/(1+\rho^2)$. For $q\leq-\varepsilon_0$, the margin between $-2qs_0$ and the desired bound is
\[
q\theta\rho^2+2qs_0=|q|\theta\rho^2\f{1-\rho^2}{1+\rho^2}\geq\f12D\theta\rho^3.
\]
Since $\Re F_1(s_0+i\tau;q)=-2qs_0+s_0^2-\tau^2+\Re\widetilde F(s_0+i\tau)$, the chosen $D$ and sufficiently small $\varepsilon_0$ absorb $s_0^2+|\widetilde F|\leq\theta^2\rho^4+2\sqrt2\,\underline F\rho^3$ into this margin. Thus $\Re F_1\leq q\theta\rho^2$ on $\Gamma_3$.

(iii) Each central contour has length bounded independently of $q,t,p$, while $|\lambda_{{\rm diss},\theta}'(\tau)|\leq1+2\theta\delta$ for $|\tau|\leq\tau_\delta$. The reality of $F_1$ on the real axis implies that $\Re F$ is even on the dissipative curve. Multiplying the maximum of $|e^FM|$ on each portion by its length, and using (i)--(ii), proves \eqref{integralgammag} and \eqref{integralgammal}.
\end{proof}

\section{Outgoing characteristic localization estimate}\label{app:outloc}

\begin{proof}[Proof of \eqref{outloc}]
Set $E_0=|\widetilde U_0|_{L^1\cap H^2}$. By \eqref{duhamelU}--\eqref{bdcancel} and \eqref{duhameleta}--\eqref{etabdcancel},
\be\label{lfixed}
\begin{aligned}
\bp\widetilde U(x,t)\\\dot\eta(t)\ep={}&\bp R_{U,{\rm good}}(x,t)\\R_{\dot\eta,{\rm good}}(t)\ep+\int_0^t\int_{-\infty}^\infty\bp G_{\rm bf}^{\widetilde U}(x,t-s;y)\\G_{t,{\rm bf}}^\eta(t-s;y)\ep N_Q(\widetilde U(y,s))\,dy\,ds\\
&-\int_0^t\int_{-\infty}^\infty\bp\partial_y^{\rm reg}G_{\rm bf}^{\widetilde U}(x,t-s;y)\\ \partial_y^{\rm reg}G_{t,{\rm bf}}^\eta(t-s;y)\ep\big(\dot\eta(s)\widetilde U(y,s)-N_F(\widetilde U(y,s))\big)\,dy\,ds,
\end{aligned}
\ee
where, recalling \eqref{defsource},
\be\label{goodpart}
\begin{aligned}
\bp R_{U,{\rm good}}(x,t)\\R_{\dot\eta,{\rm good}}(t)\ep:={}&\int_{-\infty}^\infty\bp G^{\widetilde U}(x,t;y)\\G_t^\eta(t;y)\ep\widetilde U_0(y)\,dy+\int_0^t\bp K_{\rm hf}^{\widetilde U}(x,t-s)\\K_{t,{\rm hf}}^\eta(t-s)\ep\calN_{\rm bd}(s)\,ds\\
&+\int_0^t\int_{-\infty}^\infty\bp G_{\rm hf}^{\widetilde U}(x,t-s;y)\\G_{t,{\rm hf}}^\eta(t-s;y)\ep\calN_{\rm int}(y,s)\,dy\,ds\\
&+\int_0^t\bp\rho_{\rm bf}(t-s)A^{-1}(x)\big(\dot\eta(s)\widetilde U(x,s)-N_F(\widetilde U(x,s))\big)\\0\ep\,ds.
\end{aligned}
\ee

We first verify that the terms in $R_{U,{\rm good}}$ already satisfy \eqref{outloc}. For the two high-frequency terms, we apply \eqref{GUhf}, \eqref{Khf}, \eqref{iteration_lp_der}, and \eqref{mainests} with $p=\infty$. The last term is $\widetilde U_{I6}$ and satisfies \eqref{I6bound}. Consequently,
\be\label{goodrem}
\left|R_{U,{\rm good}}(\cdot,t)-\int_{-\infty}^\infty G^{\widetilde U}(\cdot,t;y)\widetilde U_0(y)\,dy\right|_{L^\infty}\leq CE_0^2(1+t)^{-\f34}.
\ee
For the bounded-frequency part of the initial-value term, fix $\delta>0$ and $\sigma\in\{-,+\}$, and set
\[
h_t(y):=\sqrt{1+t}\sup_{\substack{x\in\mathbb R_\sigma\\ |x-a_k^{*\sigma}t|\geq\delta t\ \text{for all }k\in\mathcal O_\sigma}}|G_{\rm bf}^{\widetilde U}(x,t;y)|.
\]
By \eqref{G1estimate} and \eqref{G2_estimate}, we have $0\leq h_t(y)\leq C$ for $t\geq1$. Fix $y\neq0$, and consider $x\in\mathbb R_\sigma$ satisfying $|x-a_k^{*\sigma}t|\geq\delta t$ for all $k\in\mathcal O_\sigma$. For the outgoing modes in \eqref{G1estimate} and the slow--slow modes in \eqref{G2_estimate}, respectively, we have, for all sufficiently large $t$,
\[
|x-y-a_k^{*\sigma}t|\geq\delta t-|y|\geq\f{\delta t}{2},\quad |x/a_k^{*\sigma}-y/a_j^{*\tau}-t|\geq\f{\delta t}{|a_k^{*\sigma}|}-\f{|y|}{|a_j^{*\tau}|}\geq\f{\delta t}{2|a_k^{*\sigma}|},
\]
where $k\in\mathcal O_\sigma$ and $j\in\mathcal I_\tau$. On the support of incoming modes of \eqref{G1estimate}, $|x-y|\leq|y|$, hence $|x-y-a_j^{*\sigma}t|\geq|a_j^{*\sigma}|t/2$ for large $t$. For fast--slow and slow--fast terms of \eqref{G2_estimate}, we respectively have $|y+a_j^{*\tau}t|\geq|a_j^{*\tau}|t/2$ and $|x-a_k^{*\sigma}t|\geq\delta t$ for large $t$. Thus the Gaussian contributions are $\mathcal O(t^{-1/2}e^{-c_\delta t})$ for fixed $y$ and approach zero as $t\to\infty$. The exponential remainders in \eqref{G1estimate} and \eqref{G2_estimate} also tend to zero after multiplication by $\sqrt{1+t}$. We conclude that $h_t(y)\to0$ as $t\to\infty$.

Since $h_t(y)|\widetilde U_0(y)|\leq C|\widetilde U_0(y)|\in L^1$, applying the dominated convergence theorem yields
\[
\sqrt{1+t}\sup_{\substack{x\in\mathbb R_\sigma\\ |x-a_k^{*\sigma}t|\geq\delta t\ \text{for all }k\in\mathcal O_\sigma}}\left|\int_{-\infty}^\infty G_{\rm bf}^{\widetilde U}(x,t;y)\widetilde U_0(y)\,dy\right|\leq\int_{-\infty}^\infty h_t(y)|\widetilde U_0(y)|\,dy\longrightarrow0.
\]
By \eqref{GUhf}, the high-frequency part of the initial-value term has $L^\infty$ norm at most $Ce^{-\bar\eta t}|\widetilde U_0|_{L^\infty}$ and therefore also satisfies \eqref{outloc}. Together with \eqref{goodrem}, this proves \eqref{outloc} for $R_{U,{\rm good}}$.

The localization estimates for the two bounded-frequency terms in \eqref{lfixed} will use \eqref{outloc} for the function appearing in their sources. Since this property is itself to be proved for $\widetilde U$, we first establish it inductively for Picard iterates and then pass to the solution by convergence in a weighted norm.

We use the part of the nonlinear iteration norm that does not contain spatial derivatives:
\[
\begin{aligned}
|(V,b)|_X:={}&\sup_{t\geq0}\big((1+t)^{\f14}|V(\cdot,t)|_{L^2}+(1+t)^{\f12}|V(\cdot,t)|_{L^\infty}+(1+t)^{\f12}|b(t)|\big)\\
&+\sup_{y\in\mathbb R_*}\int_0^\infty(1+s)^{-\f12}|V(y,s)|\,ds.
\end{aligned}
\]
By the estimates of Section~\ref{Sec:nonlinear}, $|(R_{U,{\rm good}},R_{\dot\eta,{\rm good}})|_X\leq CE_0$. Let $\mathcal T(V,b)$ denote the right-hand side of \eqref{lfixed} with $R_{U,{\rm good}}$ and $R_{\dot\eta,{\rm good}}$ held fixed and the sources $\dot\eta\widetilde U-N_F(\widetilde U)$ and $N_Q(\widetilde U)$ replaced by $bV-N_F(V)$ and $N_Q(V)$, respectively. Both sources vanish to second order. For $p=2,\infty$ we have
\[
\begin{aligned}
&|b(s)V(\cdot,s)-N_F(V(\cdot,s))|_{L^p}+|N_Q(V(\cdot,s))|_{L^p}\\
&\qquad\leq C|(V,b)|_X^2(1+s)^{-1+1/(2p)},\\
&\sup_{y\in\mathbb R_*}\int_0^\infty\big(|b(s)V(y,s)-N_F(V(y,s))|+|N_Q(V(y,s))|\big)\,ds\\
&\qquad\leq C|(V,b)|_X^2.
\end{aligned}
\]
For the second inequality, bound one factor by $C|(V,b)|_X(1+s)^{-1/2}$ and use the vertical part of the norm for the other factor. The same calculation with one factor replaced by a difference gives
\[
\begin{aligned}
&|b(s)V(\cdot,s)-d(s)W(\cdot,s)-N_F(V(\cdot,s))+N_F(W(\cdot,s))|_{L^p}\\&\quad+|N_Q(V(\cdot,s))-N_Q(W(\cdot,s))|_{L^p}\\
&\qquad\leq C\big(|(V,b)|_X+|(W,d)|_X\big)|(V-W,b-d)|_X(1+s)^{-1+1/(2p)},\qquad p=2,\infty,\\
&\sup_{y\in\mathbb R_*}\int_0^\infty\big(|b(s)V(y,s)-d(s)W(y,s)-N_F(V(y,s))+N_F(W(y,s))|\\
&\hspace{50pt}+|N_Q(V(y,s))-N_Q(W(y,s))|\big)\,ds\\
&\qquad\leq C\big(|(V,b)|_X+|(W,d)|_X\big)|(V-W,b-d)|_X.
\end{aligned}
\]
Using the preceding source bounds and \eqref{GUvectorbf}, \eqref{GUybf}, \eqref{Getatvectorbf}, \eqref{Getatybf}, and \eqref{aux2}--\eqref{aux3}, we follow the argument in Section~\ref{Sec:nonlinear} to obtain
\[
|\mathcal T(V,b)|_X\leq CE_0+C|(V,b)|_X^2,\quad|\mathcal T(V,b)-\mathcal T(W,d)|_X\leq CE_0|(V-W,b-d)|_X
\]
on a ball of radius $C_0E_0$, with $C_0$ fixed and sufficiently large. For small $E_0$, $\mathcal T$ is a contraction on this ball. Its Picard iterates, starting from zero, converge in $X$ to the actual solution, which satisfies \eqref{lfixed} and the same bound by the bound on $\zeta$ in Section~\ref{Sec:nonlinear}, including its vertical integral.

We show that every Picard iterate satisfies \eqref{outloc}. Since $R_{U,{\rm good}}$ already has this property, it remains to check the two bounded-frequency terms in the first component of $\mathcal T(V,b)$.

Suppose now that $V$ satisfies \eqref{outloc} for every $\delta>0$ and that $|(V,b)|_X\leq C_0E_0$. Take $f=bV-N_F(V)$ or $f=N_Q(V)$. Then
\[
|f(\cdot,s)|_{L^2}\leq CE_0^2(1+s)^{-\f34},\qquad|f(y,s)|\leq CE_0(1+s)^{-\f12}|V(y,s)|.
\]
First, we consider the Gaussian terms in \eqref{G1_yestimate} and \eqref{G2_yestimate} without a localized source factor $e^{-\theta|y|}$. Let $H$ be any one of these Gaussian bounds, including the cutoff $t-s>1$. We shall prove, for every $\delta>0$ and $\sigma\in\{-,+\}$,
\be\label{raygoal}
\sqrt{1+t}\sup_{\substack{x\in\mathbb R_\sigma\\ |x-a_k^{*\sigma}t|\geq\delta t\ \text{for all }k\in\mathcal O_\sigma}}\int_0^t\int_{-\infty}^0H(x,t-s;y)|f(y,s)|\,dy\,ds\longrightarrow0\qquad(t\to\infty).
\ee
The convergence in \eqref{raygoal} with $\int_{-\infty}^0$ replaced by $\int_0^\infty$ follows by the same argument. Fix $x$ satisfying
\be\label{outcond}
x\in\mathbb R_\sigma,\qquad|x-a_k^{*\sigma}t|\geq\delta t\quad\text{for all }k\in\mathcal O_\sigma,
\ee
and put $\xi=x/t$. After setting $s=tr$, we have
\[
H(x,t(1-r);y)\leq\f{C}{1+t(1-r)}\exp\left(-\f{(y-tz_\xi(r))^2}{M(1+t(1-r))}\right),
\]
where
\[
z_\xi(r)=\left\{\begin{aligned}&\xi-a_j^{*-}(1-r),&&\sigma=-,\quad1\leq j\leq n,\quad\text{in \eqref{G1_yestimate}},\\
&a_j^{*-}(\xi/a_k^{*\sigma}-1+r),&&j\in\mathcal I_-,\quad a_j^{*-}>0,\quad k\in\mathcal O_\sigma,\quad\text{slow--slow in \eqref{G2_yestimate}},\\
&-a_j^{*-}(1-r),&&j\in\mathcal I_-,\quad a_j^{*-}>0,\quad\text{fast--slow in \eqref{G2_yestimate}}.
\end{aligned}\right.
\]
The factor $e^{-|x|/M}$ in a fast--slow term is bounded by one. In particular,
\be\label{Hbounds}
|H(x,q;\cdot)|_{L^1}\leq C(1+q)^{-\f12},\qquad|H(x,q;\cdot)|_{L^2}\leq C(1+q)^{-\f34}.
\ee
By Cauchy--Schwarz and the preceding $L^2$ bounds, for $t\geq1$ and $0<r<1$,
\be\label{raymajor}
\begin{aligned}
t\sqrt{1+t}\int_{-\infty}^0H(x,t(1-r);y)|f(y,tr)|\,dy&\leq\f{CE_0^2t\sqrt{1+t}}{(1+t(1-r))^{\f34}(1+tr)^{\f34}}\\
&\leq CE_0^2r^{-\f34}(1-r)^{-\f34}.
\end{aligned}
\ee
For each outgoing input mode $\ell\in\mathcal O_-$, with $a_\ell^{*-}<0$, we have
\[
z_\xi(r)-a_\ell^{*-}r=\left\{\begin{aligned}
&\xi-a_j^{*-}+(a_j^{*-}-a_\ell^{*-})r,\\
&a_j^{*-}(\xi/a_k^{*\sigma}-1)+(a_j^{*-}-a_\ell^{*-})r,\\
&-a_j^{*-}+(a_j^{*-}-a_\ell^{*-})r.
\end{aligned}\right.
\]
The rows correspond in order to those in the definition of $z_\xi(r)$. The last two coefficients of $r$ are nonzero since $a_j^{*-}>0>a_\ell^{*-}$. If the coefficient of $r$ in the first row vanishes, then $a_j^{*-}=a_\ell^{*-}$ and the condition \eqref{outcond} gives $|\xi-a_j^{*-}|\geq\delta$. For $0<\varepsilon<\min\{1/4,\delta/2\}$, set
\[
\mathcal E_{\varepsilon,\xi}:=(0,\varepsilon)\cup(1-\varepsilon,1)\cup\bigcup_{\ell\in\mathcal O_-}\{r\in[\varepsilon,1-\varepsilon]:|z_\xi(r)-a_\ell^{*-}r|<\varepsilon\}.
\]
Each row with nonzero coefficient of $r$ contributes a set of length at most $C\varepsilon$. Only the first row can have zero coefficient, in which case its set is empty. Since there are finitely many speeds, $|\mathcal E_{\varepsilon,\xi}|\leq C\varepsilon$ uniformly in $\xi$. By \eqref{raymajor},
\[
\begin{aligned}
&t\sqrt{1+t}\int_{\mathcal E_{\varepsilon,\xi}}\int_{-\infty}^0 H(x,t(1-r);y)|f(y,tr)|\,dy\,dr\\
&\qquad\leq CE_0^2\int_{\mathcal E_{\varepsilon,\xi}}r^{-\f34}(1-r)^{-\f34}\,dr\leq CE_0^2|\mathcal E_{\varepsilon,\xi}|^{\f14}\leq CE_0^2\varepsilon^{\f14}.
\end{aligned}
\]
For $r\in(0,1)\setminus\mathcal E_{\varepsilon,\xi}$ and $|y-tz_\xi(r)|\leq\varepsilon t/2$, we have
\[
|y-a_\ell^{*-}tr|\geq t|z_\xi(r)-a_\ell^{*-}r|-|y-tz_\xi(r)|\geq\f{\varepsilon t}{2}\geq\f{\varepsilon}{2}tr\qquad(\ell\in\mathcal O_-).
\]
We apply \eqref{outloc} to $V$ at $(y,tr)$ with $\delta=\varepsilon/2$. For fixed $\varepsilon>0$, the bound $tr\geq\varepsilon t$ ensures that the source time $tr$ tends to infinity uniformly for $r\in(0,1)\setminus\mathcal E_{\varepsilon,\xi}$. Thus the pointwise bound on $f$ gives
\[
\sup_{\substack{r\in(0,1)\setminus\mathcal E_{\varepsilon,\xi}\\ y<0,\ |y-tz_\xi(r)|\leq\varepsilon t/2}}t|f(y,tr)|\longrightarrow0,
\]
uniformly for $x$ satisfying \eqref{outcond}. Using the $L^1_y$ bound in \eqref{Hbounds} and $1-r\geq\varepsilon$ for $r\in(0,1)\setminus\mathcal E_{\varepsilon,\xi}$, we have
\[
|H(x,t(1-r);\cdot)|_{L^1}\leq C(1+t(1-r))^{-\f12}\leq C_\varepsilon t^{-\f12},
\]
and therefore
\[
\begin{aligned}
&t\sqrt{1+t}\int_{(0,1)\setminus\mathcal E_{\varepsilon,\xi}}\int_{\substack{y<0\\|y-tz_\xi(r)|\leq\varepsilon t/2}}H(x,t(1-r);y)|f(y,tr)|\,dy\,dr\\
&\qquad\leq C_\varepsilon\sup_{\substack{r\in(0,1)\setminus\mathcal E_{\varepsilon,\xi}\\ y<0,\ |y-tz_\xi(r)|\leq\varepsilon t/2}}t|f(y,tr)|\longrightarrow0.
\end{aligned}
\]
For $\varepsilon\leq r\leq1-\varepsilon$, the Gaussian tail satisfies
\[
|H(x,t(1-r);\cdot)|_{L^2(\{y<0:\ |y-tz_\xi(r)|>\varepsilon t/2\})}\leq C(1+t(1-r))^{-\f34}e^{-c\varepsilon^2t}.
\]
Consequently,
\[
\begin{aligned}
&t\sqrt{1+t}\int_\varepsilon^{1-\varepsilon}\int_{\substack{y<0\\|y-tz_\xi(r)|>\varepsilon t/2}}H(x,t(1-r);y)|f(y,tr)|\,dy\,dr\\
&\qquad\leq CE_0^2e^{-c\varepsilon^2t}\int_0^1r^{-\f34}(1-r)^{-\f34}\,dr\longrightarrow0.
\end{aligned}
\]
Combining these estimates yields
\[
\limsup_{t\to\infty}\sqrt{1+t}\sup_{\substack{x\in\mathbb R_\sigma\\ |x-a_k^{*\sigma}t|\geq\delta t\ \text{for all }k\in\mathcal O_\sigma}}\int_0^t\int_{-\infty}^0H(x,t-s;y)|f(y,s)|\,dy\,ds\leq CE_0^2\varepsilon^{\f14}.
\]
Letting $\varepsilon\to0$ proves \eqref{raygoal}.

It remains to treat the terms containing $e^{-\theta|y|}$ and the exponential remainders in \eqref{G1_yestimate} and \eqref{G2_yestimate}. Among these remaining terms, the outgoing terms in \eqref{G1_yestimate} and slow--slow terms in \eqref{G2_yestimate} will be treated together with the slow--fast terms in \eqref{G2_yestimate}, since all have outgoing slow output. The remaining fast--slow terms in \eqref{G2_yestimate} will be estimated together with the exponential remainders, including the fast--fast contributions.

For the first group, decrease the low-frequency radius so that $|\Re\mu_{r+j}^\tau(\lambda)|\leq\theta/2$. We use
\[
e^{\mu_{r+k}^\sigma(\lambda)x-\mu_{r+j}^\tau(\lambda)y}\mathcal O(e^{-\theta|y|})=e^{\mu_{r+k}^\sigma(\lambda)x}\mathcal O(e^{-\frac{1}{2}\theta|y|}).
\]
Here $k\in\mathcal O_\sigma$; the outgoing terms in \eqref{G1_yestimate} have $\tau=\sigma$ and $j=k$, while the slow--slow terms in \eqref{G2_yestimate} have $j\in\mathcal I_\tau$. The slow--fast terms in \eqref{G2_yestimate} already have a $\mathcal O(e^{-|y|/M})$ factor. The contour estimates in the proof of Theorem~\ref{pointwiseintvGreen} therefore bound the convolutions of these three types by a constant times
\[
\begin{aligned}
&\int_0^t\int_{-\infty}^\infty\theta_a(x,t-s)e^{-\frac{1}{2}\theta|y|}|f(y,s)|\,dy\,ds\\
&\qquad\leq CE_0^2\int_0^t\theta_a(x,t-s)(1+s)^{-1}\,ds,\qquad a=a_k^{*\sigma},\quad k\in\mathcal O_\sigma,
\end{aligned}
\]
up to exponential remainders, which we estimate below. Since $a\neq0$, the change of variables $u=1+q$ gives
\[
\int_0^\infty\theta_a(x,q)\,dq=\int_1^\infty u^{-\f12}e^{-(x+a-au)^2/(Mu)}\,du\leq\f{\sqrt{\pi M}}{|a|}\exp\left(\f{2a(x+a)-2|a(x+a)|}{M}\right)\leq C.
\]
Choose $0<\kappa_\delta\leq\min\{1/2,\delta/(2|a|)\}$. By \eqref{outcond}, $|x-at|\geq\delta t$, so
\[
|x-a(t-s)|\geq|x-at|-|a|s\geq\f{\delta t}{2},\qquad0\leq s\leq\kappa_\delta t.
\]
Using $t-s\geq t/2$ on the first interval and the preceding time-integral bound on the second, for $t\geq1$ we obtain
\[
\begin{aligned}
\int_0^{\kappa_\delta t}\theta_a(x,t-s)(1+s)^{-1}\,ds&\leq C(1+t)^{-\f12}e^{-c_\delta t}\log(2+t),\\
\int_{\kappa_\delta t}^t\theta_a(x,t-s)(1+s)^{-1}\,ds&\leq\f{C_\delta}{1+t}\int_0^\infty\theta_a(x,q)\,dq\leq\f{C_\delta}{1+t}.
\end{aligned}
\]
Consequently,
\[
\sqrt{1+t}\int_0^t\theta_a(x,t-s)(1+s)^{-1}\,ds\leq Ce^{-c_\delta t}\log(2+t)+C_\delta(1+t)^{-\f12}\longrightarrow0,
\]
uniformly for $x$ satisfying \eqref{outcond}. This proves \eqref{outloc} for the terms with outgoing slow output.

For the fast--slow terms in \eqref{G2_yestimate}, we use, for some $c_0>0$,
\[
e^{-\theta(|x|+|y|)}(1+q)^{-\f12}e^{-(y+a_j^{*\tau}q)^2/(M(1+q))}\leq Ce^{-c_0(q+|x|+|y|)},\qquad j\in\mathcal I_\tau.
\]
Since $|x-y|\leq|x|+|y|$, these terms and the exponential remainders in \eqref{G1_yestimate} and \eqref{G2_yestimate} have the common bound $Ce^{-(q+|x-y|)/M}$ after increasing $M$. Their convolutions therefore satisfy
\[
\begin{aligned}
&\sqrt{1+t}\int_0^t\int_{-\infty}^\infty e^{-(t-s+|x-y|)/M}|f(y,s)|\,dy\,ds\\
&\qquad\leq CE_0^2\sqrt{1+t}\int_0^te^{-(t-s)/M}(1+s)^{-1}\,ds\leq CE_0^2(1+t)^{-\f12}\longrightarrow0,
\end{aligned}
\]
uniformly in $x$. This proves \eqref{outloc} for the remaining terms.

Write the Picard iterates as
\[
(V_0,b_0)=(0,0),\qquad(V_{m+1},b_{m+1})=\mathcal T(V_m,b_m).
\]
These iterates remain in the contraction ball. The property \eqref{outloc} holds for $V_0=0$ for every $\delta>0$. If it holds for $V_m$ for every $\delta>0$, then the localization of $R_{U,{\rm good}}$ and the preceding estimates for the two bounded-frequency terms imply that it also holds for $V_{m+1}$. Thus every $V_m$ satisfies \eqref{outloc} for every $\delta>0$.

The convergence of $(V_m,b_m)$ to $(\widetilde U,\dot\eta)$ in $X$ and the definition of this norm together imply that
\[
\sup_{s\geq0}\sqrt{1+s}|\widetilde U(\cdot,s)-V_m(\cdot,s)|_{L^\infty}\leq|(\widetilde U-V_m,\dot\eta-b_m)|_X\longrightarrow0\qquad(m\to\infty).
\]
Fix $\delta>0$, $\sigma\in\{-,+\}$, and $m$. For $x$ satisfying \eqref{outcond}, the triangle inequality therefore yields
\[
\sqrt{1+t}|\widetilde U(x,t)|\leq\sqrt{1+t}|V_m(x,t)|+|(\widetilde U-V_m,\dot\eta-b_m)|_X.
\]
Taking the supremum over these $x$ and then letting $t\to\infty$ with $m$ fixed, the $V_m$ term tends to zero by \eqref{outloc}. Hence
\[
\limsup_{t\to\infty}\sqrt{1+t}\sup_{\substack{x\in\mathbb R_\sigma\\ |x-a_k^{*\sigma}t|\geq\delta t\ \text{for all }k\in\mathcal O_\sigma}}|\widetilde U(x,t)|\leq|(\widetilde U-V_m,\dot\eta-b_m)|_X.
\]
Finally, letting $m\to\infty$, the right-hand side tends to zero by convergence in $X$. The nonnegative limsup is therefore zero, which proves \eqref{outloc}.
\end{proof}

\bibliographystyle{amsalpha}
\let\originalbibitem\bibitem
\ExplSyntaxOn
\RenewDocumentCommand \bibitem {o m}
  {
    \str_case:nnF {#2}
      {
        {MZ2}{\originalbibitem[MZ05]{#2}}
        {MeZ}{\originalbibitem[M{\'e}Z05]{#2}}
      }
      {\IfNoValueTF{#1}{\originalbibitem{#2}}{\originalbibitem[#1]{#2}}}
  }
\ExplSyntaxOff
\bibliography{ABYZ.bib}
\end{document}